\documentclass[11pt,a4paper]{article}
\usepackage[T1]{fontenc}
\usepackage{lmodern}
\usepackage[hmargin=23mm,top=25mm,bottom=24mm,headheight=15pt,headsep=12pt,footskip=28pt]{geometry}
\usepackage{amsmath,amssymb,amsthm,mathtools,mathrsfs}
\usepackage{array,needspace}
\usepackage[expansion=false]{microtype}
\usepackage{fancyhdr}
\usepackage{xcolor}
\definecolor{linkblue}{HTML}{174D72}
\definecolor{folio}{HTML}{434D57}
\usepackage[unicode,colorlinks=true,linkcolor=linkblue,citecolor=linkblue,
            urlcolor=linkblue,hypertexnames=false]{hyperref}
\usepackage{bookmark}
\hypersetup{pdftitle={Optimal Lattice Sampling in the Fock Space},
  pdfauthor={Shengzhao Hou and Liankuo Zhao},
  pdfsubject={Lattice sampling and Gaussian Gabor frames},
  pdfkeywords={Fock space, sampling, Gaussian Gabor frame, hexagonal lattice, condition number},
  bookmarksopen=true,bookmarksopenlevel=1,bookmarksnumbered=true,
  pdfstartview=FitH}
\AtBeginDocument{%
  \setlength{\abovedisplayskip}{7pt plus 2pt minus 3pt}
  \setlength{\belowdisplayskip}{7pt plus 2pt minus 3pt}
  \setlength{\abovedisplayshortskip}{2pt plus 1pt}
  \setlength{\belowdisplayshortskip}{5pt plus 2pt minus 2pt}}
\renewcommand{\subsectionmark}[1]{}

\makeatletter
\renewcommand{\section}{\@startsection{section}{1}{\z@}%
  {-3ex \@plus -.8ex \@minus -.3ex}{1.2ex \@plus .2ex}%
  {\normalfont\Large\bfseries}}
\renewcommand{\subsection}{\@startsection{subsection}{2}{\z@}%
  {-2.2ex \@plus -.7ex \@minus -.2ex}{.75ex \@plus .2ex}%
  {\normalfont\large\bfseries}}
\renewcommand{\@seccntformat}[1]{\csname the#1\endcsname.\enspace}
\renewcommand{\@maketitle}{%
  \begingroup
  \centering
  {\fontsize{20}{24}\selectfont\bfseries\@title\par}
  \vspace{13pt}%
  {\large\begin{tabular}[t]{c}\@author\end{tabular}\par}%
  \endgroup}
\makeatother
\renewenvironment{abstract}
  {\par\vspace{13pt}\small\begin{list}{}{%
     \setlength{\leftmargin}{1.45em}\setlength{\rightmargin}{1.45em}%
     \setlength{\topsep}{0pt}\setlength{\parsep}{0pt}}%
     \item\relax\textbf{Abstract.}\enspace\ignorespaces}
  {\end{list}\par}

\newtheorem{theorem}{Theorem}[section]
\newtheorem{lemma}[theorem]{Lemma}
\newtheorem{proposition}[theorem]{Proposition}
\newtheorem{corollary}[theorem]{Corollary}
\numberwithin{equation}{section}
\DeclareMathOperator{\spec}{spec}
\DeclareMathOperator{\Ran}{Ran}

\title{Optimal Lattice Sampling in the Fock Space}
\author{Shengzhao Hou\\[2pt]
 {\small\itshape Soochow University}
 \and
 Liankuo Zhao\\[2pt]
 {\small\itshape Shanxi Normal University}}
\date{}

\begin{document}
\maketitle
\begin{abstract}
For each $\delta>1$, we consider lattices of fundamental area
$\pi/\delta$ in the complex plane. We prove that, up to rotation,
the hexagonal lattice is the unique minimizer of the ratio of the
optimal upper and lower sampling bounds in the Fock space. This settles
the condition number conjecture of Strohmer and Beaver for Gaussian
Gabor frames on lattices. If $r$ is the hyperbolic distance from
the reduced lattice parameter to the hexagonal point, the relative
increase in the condition number is at least
$e^{-\pi\delta/\sqrt3}\min\{r^2,1\}/50$. For each fixed lattice shape
we also determine the leading term of the condition number as
$\delta\downarrow1$.
\end{abstract}

\begingroup
\small
\setlength{\leftskip}{1.45em}\setlength{\rightskip}{1.45em}
\par
\endgroup

\section{Introduction}

Let $dA$ be area measure on $\mathbb C$. The Fock space
$\mathcal F^2$ consists of all entire functions $f$ with
\[
 \|f\|^2=\frac1\pi\int_{\mathbb C}|f(z)|^2e^{-|z|^2}\,dA(z)<\infty.
\]
Let $\Lambda$ be a lattice in $\mathbb C$ of fundamental area less
than $\pi$. Since $\Lambda$ is uniformly separated and has density
greater than $1/\pi$, the density theorem
\cite[Theorem~1.1]{ref:Seip}, \cite{ref:SW} gives
\begin{equation}\label{eq:sampling}
 A_\Lambda\|f\|^2\le
 \sum_{\lambda\in\Lambda}|f(\lambda)|^2e^{-|\lambda|^2}
 \le B_\Lambda\|f\|^2,\qquad f\in\mathcal F^2,
\end{equation}
for some $0<A_\Lambda\le B_\Lambda<\infty$. We take
$A_\Lambda$ and $B_\Lambda$ to be the best constants in
\eqref{eq:sampling}.

Which lattice of a given area minimizes the condition number
$\kappa_\Lambda=B_\Lambda/A_\Lambda$? Under the Bargmann transform
this is the question that Strohmer and Beaver \cite{ref:SB} asked
for Gaussian Gabor frames. We prove the assertion of
\cite[Conjecture~III.1]{ref:FaulhuberSB} concerning all lattices
and estimate the increase in $\kappa_\Lambda$ away from the
hexagonal lattice.

Write the area as $\pi/\delta$, $\delta>1$. For $\tau=x+iy$ in
the upper half-plane $\mathbb H$, let
\[
 \Lambda_{\delta,\tau}=\sqrt{\frac{\pi}{\delta y}}\,
      (\mathbb Z+\tau\mathbb Z),\qquad
 \kappa_\delta(\tau)=\kappa_{\Lambda_{\delta,\tau}}.
\]
Replacing $f(z)$ by $f(e^{it}z)$ or $\overline{f(\bar z)}$ shows
that rotations and reflections preserve both bounds.
By lattice reduction we may therefore assume that
\[
 \tau\in\mathcal D_+=\{x+iy\in\mathbb H:0\le x\le1/2,\ |\tau|\ge1\}.
\]
The hexagonal lattice corresponds to $h=(1+i\sqrt3)/2$. Let
$r=d_{\mathbb H}(\tau,h)$ and put
\begin{equation}\label{eq:distance}
 s=\left|\frac{\tau-h}{\tau-\bar h}\right|=\tanh(r/2),\qquad
 \cosh r=\frac{x^2+y^2-x+1}{\sqrt3\,y}.
\end{equation}

\begin{theorem}\label{thm:main}
Suppose $\delta>1$ and $\tau\in\mathcal D_+$. Then
\[
 \mathcal E_\delta(\tau):=
 \frac{\kappa_\delta(\tau)}{\kappa_\delta(h)}-1
 \ \ge\ \frac{e^{-\pi\delta/\sqrt3}}{50}\min\{r^2,1\}.
\]
The inequality is strict unless $\tau=h$.
\end{theorem}

Since $\bar h=1-h$, reflection in the real axis preserves
$\Lambda_{\delta,h}$. The minimizers are therefore precisely its
rotations. For $1<\delta\le5/4$, Theorem~\ref{thm:low} gives the
larger coefficient $1/300$. We make no claim that either constant
is sharp.

When $\delta$ is an even integer, the frame bounds are the
extreme values of a scalar Gaussian sum. In this case Faulhuber
\cite{ref:FaulhuberTheta} used Montgomery's theorem
\cite{ref:Montgomery} to show that the hexagonal lattice minimizes
$B_\Lambda$. The variational principle of B\'etermin, Faulhuber
and Steinerberger \cite[Theorem~1.1]{ref:BFS} shows that it also
maximizes $A_\Lambda$. The conclusion about the condition number
is stated informally in \cite[Corollary~1.2]{ref:BFS}. The formula
for the frame bounds used in \cite[Appendix~A.1]{ref:BFS} assumes
$\delta\in2\mathbb N$.

For odd integers $\delta$, the $(m,n)$ term of the Fourier
series acquires a factor $(-1)^{mn}$. For nonintegral $\delta$,
the two generating translations do not commute. We compare the
condition numbers directly. Minimizing $B_\Lambda$ and maximizing
$A_\Lambda$ separately at every density is the stronger problem
posed in \cite[Conjecture~III.2]{ref:FaulhuberSB}.

To explain the comparison, let $T$ and $S$ be the normalized
sampling operators for $h$ and $\tau$ in the common representation
of Section~\ref{sec:sampling}. Write $a,b$ and $\alpha,\gamma$ for
their respective spectral bounds. The sign of
$\mathcal E_\delta(\tau)$ is the sign of $a\gamma-b\alpha$.
For states $\varphi_a,\varphi_b$ at the spectral endpoints of $T$,
\[
 a\gamma-b\alpha\ge a\varphi_b(S-T)-b\varphi_a(S-T).
\]
Let $\mathcal R$ denote averaging over the six rotations of the
hexagonal lattice. We can choose both states invariant under these
rotations. The right side then depends only on $\mathcal R(S)$.
Proposition~\ref{prop:variance} also takes account of
$S-\mathcal R(S)$ through its second moment in the state
$(b\varphi_a+a\varphi_b)/(a+b)$.

For $\delta\ge5/4$ and $y\le7/6$, Theorem~\ref{thm:boundary}
reduces the estimate to one at the square lattice. Let $H$ be the
sum of the Weyl operators corresponding to the shortest vectors of
the hexagonal lattice. Its fourth moment gives a lower bound for
the coefficient of the first shell. For $5/4\le\delta\le7/4$ we
also estimate a mixed moment of the shells of norms one and three.
For $y\ge7/6$ it suffices to retain one line in the Weyl expansion.
These estimates are combined in Section~\ref{sec:intermediate}.

For each fixed $\tau$ the lower sampling bound tends to zero as
$\delta$ decreases to $1$. Proposition~\ref{prop:critical} identifies
the limit of $(\delta-1)\kappa_\delta(\tau)$ with the
maximum of the periodic function $P_\tau$ defined in
Section~\ref{sec:sampling}. To compare lattices close to $h$ we need
a more precise estimate at the hexagonal lattice. Put
$\varepsilon=\delta-1$ and $a_0=\varepsilon/\delta^2$.
For $0<\varepsilon\le1/4$ the lower spectral bound of the Toeplitz
operator $G_0$ on $\mathcal F_\varepsilon$ is comparable to $a_0$.
By Theorem~\ref{thm:lower}, the Rayleigh quotient of the reproducing
kernel at zero differs from this bound by less than $500a_0^7$.

On the annulus of Proposition~\ref{prop:annulus}, the
inequality $s\ge28a_0^3$ allows us to absorb the error in a term
of order $a_0s^2$. Closer to $h$ we perturb the lower endpoint
state using translates of the quadratic monomial. The holomorphic
factorization of Proposition~\ref{prop:factorization} and the
sixfold symmetry give the sum of three squared norms in
\eqref{eq:three-squares}. Poisson summation gives the estimate
on the exterior region of Theorem~\ref{thm:exterior}.

We write $[x]_+=\max(x,0)$ and use terminating decimals for exact
rational numbers. Appendix~\ref{app:elementary} gives the elementary
exponential estimates and defines $P_n$ and $E_n$.

\section{The sampling operator on Fock space}
\label{sec:sampling}

We represent the sampling operators for all lattices of a given area
on a second Fock space. As the lattice varies, only the coefficients
of the translations change. At the hexagonal lattice the operator
is a Toeplitz operator with a periodic symbol.

\subsection{Translations and lattices}
For $t>0$ let $\mathcal F_t$ denote the Fock space of entire functions
$f$ for which
\[
 \|f\|_t^2=\frac1{\pi t}\int_{\mathbb C}|f(z)|^2e^{-|z|^2/t}\,dA(z)<\infty.
\]
We take the inner product to be linear in the second variable.
The normalized reproducing kernel at $\lambda$ and the unitary
translation by $\lambda$ are given by
\[
 k_\lambda^{(t)}(z)=e^{z\bar\lambda/t-|\lambda|^2/(2t)},\qquad
 D_\lambda^{(t)}f(z)=k_\lambda^{(t)}(z)f(z-\lambda).
\]
A direct calculation gives
\begin{equation}\label{eq:weyl}
 D_\lambda^{(t)}D_\mu^{(t)}
 =e^{-i\operatorname{Im}(\lambda\bar\mu)/t}D_{\lambda+\mu}^{(t)},
 \qquad (D_\lambda^{(t)})^*=D_{-\lambda}^{(t)}.
\end{equation}
On $\mathcal F_1=\mathcal F^2$ the sampling operator
$\mathsf S_\Lambda$ is defined by
\[
 \langle f,\mathsf S_\Lambda f\rangle
 =\sum_{\lambda\in\Lambda}|f(\lambda)|^2e^{-|\lambda|^2}.
\]
Its spectral bounds are $A_\Lambda$ and $B_\Lambda$. We normalize
the unitary Bargmann transform \cite{ref:Bargmann} by
\[
 \mathcal B f(z)=2^{1/4}\int_{\mathbb R}
    f(t)e^{-\pi t^2+2\sqrt\pi tz-z^2/2}\,dt .
\]
For $g(t)=2^{1/4}e^{-\pi t^2}$, completing the square gives
\[
 \mathcal B\big(e^{2\pi i\xi\,\cdot}g(\cdot-x)\big)
   =e^{\pi i x\xi}k_{\sqrt\pi(x-i\xi)}^{(1)} .
\]
The phase factor drops out of \eqref{eq:sampling}. Thus $A_\Lambda$
and $B_\Lambda$ are the optimal Gabor frame bounds for $g$ on the
inverse image of $\Lambda$ under $(x,\xi)\mapsto\sqrt\pi(x-i\xi)$.
This inverse image has covolume $1/\delta$.

Let $L$ be the hexagonal lattice of area $\pi$ given by
\[
 y_h=\frac{\sqrt3}{2},\qquad d=\sqrt{\frac\pi{y_h}},\qquad
 L=d(\mathbb Z+h\mathbb Z),\qquad
 k_n=d(n_1+n_2h),\quad n\in\mathbb Z^2.
\]
Write $[n,m]=n_1m_2-n_2m_1$ and
$\chi(n)=(-1)^{n_1+n_2+n_1n_2}$, so that
$\operatorname{Im}(k_n\bar k_m)=-\pi[n,m]$.
For $|u|<1$ put
\begin{equation}\label{eq:shape}
 A_u z=\frac{z-u\bar z}{\sqrt{1-|u|^2}},\qquad
 Q_u(k)=|A_uk|^2,\qquad
 \tau(u)=\frac{h-\bar h u}{1-u}.
\end{equation}
The real-linear map $A_u$ has determinant one. The rotation carrying
$A_ud$ to the positive real axis sends $A_uL$ onto the lattice
with basis $d_\tau,d_\tau\tau$, where $\tau=\tau(u)$ and
$d_\tau=\sqrt{\pi/\operatorname{Im}\tau}$. Thus
\[
 Q_u(k_n)=\frac{\pi|n_1+n_2\tau(u)|^2}
                         {\operatorname{Im}\tau(u)}.
\]
Since $u\mapsto\tau(u)$ maps the unit disk onto $\mathbb H$,
every lattice of area $\pi/\delta$ is a rotation of
$\delta^{-1/2}A_u L$ for some $u$.

\subsection{A periodic symbol}
Let $\vartheta_1$ be the odd theta function given by
\[
 \vartheta_1(w\mid\tau)=-i\sum_{j\in\mathbb Z}(-1)^j
    e^{\pi i(j+1/2)^2\tau+2\pi i(j+1/2)w}.
\]
Put
\begin{equation}\label{eq:sigma}
 \sigma(z)=\frac{d e^{z^2/2}\vartheta_1(z/d\mid h)}
                         {\vartheta_1'(0\mid h)},\qquad
 P_h(z)=|\sigma(z)|^2e^{-|z|^2},\qquad M_h=\max P_h.
\end{equation}
The zeros of $\sigma$ are simple and form the lattice $L$.
Moreover, $\sigma'(0)=1$ and
\begin{equation}\label{eq:periodicity}
 \sigma(z+\lambda)=\chi(\lambda)
       e^{\bar\lambda z+|\lambda|^2/2}\sigma(z),\qquad\lambda\in L.
\end{equation}
Here and below $\chi(k_n)=\chi(n)$. It follows that $P_h$ is
$L$-periodic and $|\sigma(z)|^2\le M_he^{|z|^2}$.
The Fourier expansion of $P_h$ is
\begin{equation}\label{eq:profile-fourier}
 P_h(z)=p_h\sum_{k\in L}\chi(k)e^{-|k|^2/2}
                       e^{z\bar k-\bar z k},\qquad
 p_h=\frac{d^2}{\sqrt{2y_h}|\vartheta_1'(0\mid h)|^2}>0.
\end{equation}
The same formulas hold for $\tau=x+iy\in\mathbb H$ with
$h,y_h,d,L$ replaced by $\tau,y,d_\tau,L_\tau$, respectively, where
$L_\tau=d_\tau(\mathbb Z+\tau\mathbb Z)$. We denote the corresponding
functions and mean value by $\sigma_\tau,P_\tau$ and $p_\tau$.

We verify the formulas for general $\tau$. The theta series
acquires the factors
$-1$ and $-e^{-\pi i\tau-2\pi iw}$ under translation by $1$ and
$\tau$, respectively. Its logarithmic derivative therefore has
integral $2\pi i$ around any period parallelogram whose boundary
contains no zero. By the argument principle there is exactly one
zero, counted with multiplicity, in each such parallelogram.
Oddness gives a zero at the origin. The translation formulas now
give both the zero set of $\sigma_\tau$ and \eqref{eq:periodicity}.

For $k=d_\tau(m+n\tau)$ and $z=d_\tau(u+\tau v)$ the character
$e^{z\bar k-\bar z k}$ is $e^{2\pi i(mv-nu)}$. To compute the
corresponding Fourier coefficient of $P_\tau$, integrate first
in $u$ over $[0,1]$. Only the pairs of indices $j,j+n$ remain.
The substitution $t=v+j+(1+n)/2$ then gives
\[
 \frac{d_\tau^2\chi(m,n)e^{-\pi yn^2/2}}
      {|\vartheta_1'(0\mid\tau)|^2}
 \int_{\mathbb R}e^{-2\pi yt^2-2\pi i(m+nx)t}\,dt
 =p_\tau\chi(m,n)e^{-|k|^2/2}.
\]
Termwise integration is justified by normal convergence on the
period parallelogram. The resulting Fourier series and all its
derivatives converge absolutely and uniformly.

For the hexagonal lattice we have in addition
$\sigma(\zeta z)=\zeta\sigma(z)$, where $\zeta=e^{i\pi/3}$.
Indeed, $\chi$ is $1$ on $2L$ and $-1$ on $L\setminus2L$, so
$\chi(\zeta\lambda)=\chi(\lambda)$. By \eqref{eq:periodicity}
the quotient $\sigma(\zeta z)/\sigma(z)$ extends to a doubly periodic
entire function. It is therefore constant, and its value at $0$ is $\zeta$.

For $P\in L^\infty(\mathbb C)$ let $\operatorname{Toep}_t(P)$
be the Toeplitz operator on $\mathcal F_t$ with symbol $P$. Thus
\[
 \langle f,\operatorname{Toep}_t(P)f\rangle_t
 =\frac1{\pi t}\int_{\mathbb C}P(z)|f(z)|^2e^{-|z|^2/t}\,dA(z).
\]
For a polynomial $f$, apply the reproducing formula to
$w\mapsto e^{w\bar k}f(w)$ at $z-tk$. Since polynomials are dense
and both operators are bounded, we obtain
\begin{equation}\label{eq:toeplitz}
 \operatorname{Toep}_t(e^{z\bar k-\bar z k})
 =e^{-t|k|^2/2}D_{tk}^{(t)}
\end{equation}
for each $k\in\mathbb C$.

\subsection{A representation of the sampling operator}

Fix $\delta>1$ and put
\[
 \varepsilon=\delta-1,\qquad \omega=\frac\varepsilon\delta,
 \qquad a_0=\frac\varepsilon{\delta^2},\qquad
 W_n=\chi(n)D_{\varepsilon k_n}^{(\varepsilon)}.
\]
On $\mathcal F_\varepsilon$ define
\[
 G_u=p_h\sum_{n\in\mathbb Z^2}
             e^{-\delta Q_u(k_n)/2}W_n.
\]
The series and its derivatives in $\Re u$ and $\Im u$ converge in
operator norm uniformly on compact subsets of the disk.
By \eqref{eq:profile-fourier} and \eqref{eq:toeplitz},
\[
 G_0=\operatorname{Toep}_\varepsilon(P_h).
\]
We also write $G_{\delta,\tau}=G_u$ when $u=(\tau-h)/(\tau-\bar h)$,
and $W_k=W_n$ when $k=k_n\in L$.

\begin{proposition}
\label{prop:representation}
For $\delta>1$ and $|u|<1$ the operator $G_u$ is strictly positive and
\begin{equation}\label{eq:spectrum}
 \spec\mathsf S_{\Lambda_{\delta,\tau(u)}}
 =\frac\delta{p_h}\spec G_u,
 \qquad \kappa_\delta(\tau(u))=\kappa(G_u).
\end{equation}
The unital $C^*$-algebra generated by the $W_n$ has a faithful
tracial state $\tau_0$ with
\[
 \tau_0(W_n)=\mathbf1_{n=0}.
\]
\end{proposition}
\begin{proof}
It follows from \eqref{eq:weyl} and the definition
of $\chi$ that
\[
 W_nW_m=e^{i\pi\delta[n,m]}W_{n+m}.
\]
The translations $V_n=D_{\sqrt\delta A_uk_n}^{(1)}$ satisfy the same
relations. In our normalization the Janssen representation for the
Gaussian \cite{ref:Janssen}, \cite[Proposition~2.11]{ref:GjertsenLuef}
reads
\begin{equation}\label{eq:janssen}
 \mathsf S_{\delta^{-1/2}A_uL}
 =\delta\sum_{n\in\mathbb Z^2}
       e^{-\delta Q_u(k_n)/2}V_n.
\end{equation}
To check the factor $\delta$, put $\Lambda=\delta^{-1/2}A_uL$.
Since $\Lambda$ has covolume $\pi/\delta$, the character
$e^{z\bar k-\bar z k}$ is trivial on $\Lambda$ precisely when
$k\in\delta\Lambda$. For a polynomial $f$, Poisson summation gives
\[
 \sum_{\lambda\in\Lambda}|f(\lambda)|^2e^{-|\lambda|^2}
 =\frac{\delta}{\pi}\sum_{k\in\delta\Lambda}
 \int_{\mathbb C}|f(z)|^2e^{-|z|^2}e^{z\bar k-\bar z k}\,dA(z).
\]
By \eqref{eq:toeplitz} the right side is the quadratic
form of the series in \eqref{eq:janssen}, which converges
absolutely in operator norm. Hence the sampling map on polynomials
extends to a bounded map on $\mathcal F^2$. Continuity of point
evaluations identifies each coordinate of the extension and proves
\eqref{eq:janssen}.

Let $\mathcal A_\delta$ be the universal unital $C^*$-algebra
generated by unitaries $U_n$ satisfying the above Weyl relations.
The gauge action $\gamma_\xi(U_n)=e^{in\cdot\xi}U_n$ of $\mathbb T^2$
has average $\tau_0(\,\cdot\,)I$. On finite sums $\tau_0$ is the
coefficient of $U_0$, so it is a trace since $[n,-n]=0$.
It is also faithful. Indeed, if $X\ge0$ and $\tau_0(X)=0$, then
for every state $\psi$ the continuous nonnegative function
$\xi\mapsto\psi(\gamma_\xi(X))$ has integral zero. In particular
$\psi(X)=0$ for every $\psi$, whence $X=0$.

Conjugation by $D_z^{(t)}$ multiplies $D_\lambda^{(t)}$ by
$e^{-2i\operatorname{Im}(z\bar\lambda)/t}$. In either representation
$U_n\mapsto W_n$ or $U_n\mapsto V_n$ the two generating translations
have linearly independent directions. Varying $z$ therefore implements
the entire gauge action. The kernel of either representation is gauge
invariant. If it contained a nonzero positive element, it would contain
its average, a nonzero scalar multiple of the identity. Thus both
representations are faithful. Now \eqref{eq:spectrum}
follows from \eqref{eq:janssen} and the unitary invariance of
$\mathcal F^2$ under rotations. In particular, \eqref{eq:sampling}
implies that $G_u$ is strictly positive.

Each $W_n$ commutes with $D_\lambda^{(\varepsilon)}$
for $\lambda\in L$, since $\operatorname{Im}(\lambda\bar k_n)\in\pi\mathbb Z$.
The same is true of $G_u$ and its derivatives.

For a fixed lattice we shall also use a Toeplitz representation.
Take $\tau=\tau(u)$ and represent $U_n$ by
$\chi(n)D_{\varepsilon d_\tau(n_1+n_2\tau)}^{(\varepsilon)}$.
The same argument proves faithfulness. By \eqref{eq:profile-fourier}
and \eqref{eq:toeplitz}, $G_u$ now corresponds to
$(p_h/p_\tau)\operatorname{Toep}_\varepsilon(P_\tau)$.
\end{proof}

The six rotations of $L$ induce automorphisms fixing $G_0$.
We denote their average by $\mathcal R$. For $n\ne0$,
$\tau_0(W_n^*G_0)=p_he^{-\delta|k_n|^2/2}>0$, so $G_0$ is not
a scalar and its spectral bounds are distinct.

\subsection{A holomorphic factorization}

We next factor $G_u$ by means of a holomorphic family of operators.
For $w\in\mathbb C$ and $|u|<1$ define
$J(w),\mathcal K_u:\mathcal F_\varepsilon\to\mathcal F_\omega$ by
\[
 J(w)f(z)=\sigma(z+w/\delta)f(z-\omega w),\qquad
 \mathcal K_u=\mathbb E J(\sqrt{\delta u}\,Z),\quad Z\sim N(0,1).
\]
Let $M_\sigma:\mathcal F_\varepsilon\to\mathcal F_\omega$ denote
multiplication by $\sigma$. Then $M_\sigma^*M_\sigma=\delta G_0$.
The formula for a Fock translation gives
\[
 J(w)=e^{|w|^2/(2\delta)}
       D_{-w/\delta}^{(\omega)}M_\sigma D_w^{(\varepsilon)}.
\]
In particular,
\begin{equation}\label{eq:J-norm}
 \delta^{-1}J(w)^*J(w)=e^{|w|^2/\delta}
   \operatorname{Toep}_\varepsilon(P_h(\,\cdot+w)),\qquad
 \|J(w)\|^2=\delta\|G_0\|e^{|w|^2/\delta}.
\end{equation}
For fixed $f$ and $z$, $J(w)f(z)$ is entire in $w$.
Since the reproducing kernels span a dense subspace, the local
bound in \eqref{eq:J-norm} and Cauchy's formula imply that $J$ is
entire in operator norm. Integration gives
$\|\mathcal K_u\|\le\sqrt{\delta\|G_0\|}/\sqrt{1-|u|}$.
Local domination gives holomorphy in $\sqrt u$, and the symmetry
of $Z$ makes the integral even in $\sqrt u$. Hence $\mathcal K_u$
is holomorphic in $u$.

\begin{proposition}\label{prop:factorization}
For $\delta>1$ and $|u|<1$ we have
\begin{equation}\label{eq:factorization}
 G_u=\frac{\sqrt{1-|u|^2}}{\delta}\mathcal K_u^*\mathcal K_u.
\end{equation}
If $\mathcal K_u=\sum_{j\ge0}u^j\mathcal C_j$, then
\[
 \mathcal C_0=M_\sigma,\qquad
 \mathcal C_1f=\frac{\sigma''f}{2\delta}-\omega\sigma'f'
                         +\frac{\delta \omega^2}{2}\sigma f''.
\]
\end{proposition}
\begin{proof}
Polarization and \eqref{eq:profile-fourier} give
\begin{equation}\label{eq:polarization}
 \delta^{-1}J(w)^*J(v)
 =p_h\sum_{k\in L}e^{-\delta|k|^2/2}
       e^{\bar wv/\delta+v\bar k-\bar wk}W_k .
\end{equation}
Indeed, both sides are entire in $(\bar w,v)$ and agree for $w=v$
by \eqref{eq:J-norm} and \eqref{eq:toeplitz}.
Let $Z,Z'$ be independent standard real Gaussian variables. Set
$w=\sqrt{\delta u}\,Z$, $v=\sqrt{\delta u}\,Z'$ and $s=|u|$.
The expectation of the last exponential in \eqref{eq:polarization} is
\[
 \frac1{\sqrt{1-s^2}}
 \exp\!\left[\frac{\delta}{2(1-s^2)}
     (u\bar k^2+\bar uk^2-2s^2|k|^2)\right].
\]
For termwise integration we also need the expectation of the
absolute value. With $c=\Re(\sqrt{\delta u}\,\bar k)$ this is
\[
 \mathbb E e^{sZZ'+c(Z'-Z)}
 =(1-s^2)^{-1/2}e^{c^2/(1+s)},
\]
by the change of variables $(Z'\pm Z)/\sqrt2$. Since $c^2\le\delta s|k|^2$,
the expected norms of the summands are bounded by the summable sequence
$(1-s^2)^{-1/2}p_he^{-\delta(1-s)|k|^2/[2(1+s)]}$.
Thus we may take expectations in \eqref{eq:polarization}.
Using \eqref{eq:shape} and the independence of $Z,Z'$ gives
\eqref{eq:factorization}.

Put $J_m=\partial_w^mJ(0)$. The even moments of $Z$ give
$\mathcal C_j=\delta^jJ_{2j}/(2^jj!)$. In particular,
$\mathcal C_0=M_\sigma$ and $\mathcal C_1=(\delta/2)J_2$, which
gives the asserted formula by differentiation.
\end{proof}

We record two identities for the coefficients. Write
$\mathcal U_tf(z)=f(e^{-i\pi/3}z)$ on $\mathcal F_t$. The rotation formula
for $\sigma$ gives
$\mathcal U_\omega J(w)\mathcal U_\varepsilon^*=e^{-i\pi/3}J(e^{i\pi/3}w)$, so
\begin{equation}\label{eq:covariance}
 \mathcal U_\omega\mathcal C_j\mathcal U_\varepsilon^*=e^{i(2j-1)\pi/3}\mathcal C_j.
\end{equation}
Next, multiply the coefficient of $\bar w^2v^2$ in
\eqref{eq:polarization} by $\delta^2$. With $x_k=\delta|k|^2/2$
we obtain
\begin{equation}\label{eq:first-coefficient}
 \frac{\mathcal C_1^*\mathcal C_1}{\delta}
 =\frac{G_0}{2}+p_h\sum_{k\in L\setminus\{0\}}
    x_k(x_k-2)e^{-x_k}W_k.
\end{equation}

\subsection{The Weyl expansion and the spectral bounds}

We now normalize $G_u$ to have trace one. For $\tau=x+iy$ put
\[
 Q_\tau(m,n)=\frac{(m+nx)^2}{y}+yn^2,\qquad
 T_{\delta,\tau}=\sum_{k\in\mathbb Z^2}
 e^{-\pi\delta Q_\tau(k)/2}W_k.
\]
Thus $G_u=p_hT_{\delta,\tau(u)}$ and $\tau_0(G_u)=p_h$. By
Proposition~\ref{prop:representation} the spectral bounds
$a_\tau,b_\tau$ of $T_{\delta,\tau}$ are $A_\Lambda/\delta$ and
$B_\Lambda/\delta$, respectively, for $\Lambda=\Lambda_{\delta,\tau}$.
In particular, $\kappa(T_{\delta,\tau})=\kappa_\delta(\tau)$.

Put $N(m,n)=m^2+mn+n^2$, $\beta=\pi\delta/\sqrt3$ and
$q=e^{-\beta}$. Then $T_{\delta,h}=\sum q^{N(k)}W_k$.
For $u=-e^{-i\theta}\tanh(r/2)$, \eqref{eq:shape} gives
$Q_u(k)=|k|^2\{\cosh r+\cos(\theta+2\arg k)\sinh r\}$ for $k\ne0$.
On an orbit of six vectors with $N(m,n)=N$, we may absorb the
initial angle into $\theta$. The three pairs of opposite vectors
then have weights $e^{-\lambda_j}$, where
\begin{equation}\label{eq:orbit}
 \lambda_j=\beta N\{\cosh r+\sinh r\cos(\theta+2\pi j/3)\},
 \qquad j=0,1,2.
\end{equation}

\begin{lemma}
\label{lem:counts}
Let $r_N=\#\{(m,n)\in\mathbb Z^2:N(m,n)=N\}$. Then $r_N\le2N$
for $N\ge7$. For $1\le N\le11$ the only nonzero counts are
$r_1=r_3=r_4=r_9=6$ and $r_7=12$.
\end{lemma}
\begin{proof}
The congruence $N\equiv(m-n)^2\pmod3$ excludes $2,5,8,11$.
If $N$ is even then both $m$ and $n$ are even, which excludes
$6,10$. The identity $4N=(2m+n)^2+3n^2$ gives the five counts
and the bound $r_N\le8\sqrt{N/3}+2\le2N$ for $N\ge9$.
\end{proof}

We index the shells by the values of $N(k)$. Thus the first three
nonempty shells beyond the origin have norms $1,3,4$. Write
$H_N=\sum_{N(k)=N}W_k$ and $H=H_1$. The preceding lemma gives
\begin{equation}\label{eq:expansion}
 T_{\delta,h}=I+qH+q^3H_3+q^4H_4+E_{\ge7},\qquad
 \|E_{\ge7}\|\le R(q):=\frac{2q^7(7-6q)}{(1-q)^2}.
\end{equation}
\begin{lemma}\label{lem:tail}
For $0<q\le q_0:=1631/10000$, one has $R(q)<18q^7$ and
\begin{equation}\label{eq:tail}
 T_{\delta,h}=I+qH+E_\delta,\qquad \|E_\delta\|<7q^3.
\end{equation}
For $q\le.13$ the bound improves to $R(q)<17q^7$.
\end{lemma}
\begin{proof}
The function $R(q)/q^7=2\sum_{j\ge0}(j+7)q^j$ is increasing.
Evaluation at $q_0$ and $.13$ gives the two bounds for $R$.
Now \eqref{eq:tail} follows from $6+6q_0+18q_0^4<7$.
\end{proof}

To estimate the spectral bounds we use states invariant under
the symmetries of $L$. The operator $\mathcal U_\varepsilon$ implements
rotation through $\pi/3$.
For reflection, let $(\mathfrak c f)(z)=\overline{f(-h\bar z)}$.
This antiunitary involution induces the linear $*$-antiautomorphism
$\iota(X)=\mathfrak c X^*\mathfrak c$, which takes
$D_\lambda^{(\varepsilon)}$ to $D_{h\bar\lambda}^{(\varepsilon)}$
and $W_{m,n}$ to $W_{n,m}$. Since
$\mathfrak c \mathcal U_\varepsilon\mathfrak c=\mathcal U_\varepsilon^*$, the average
over the twelve symmetries is
$\mathcal A=(\mathrm{id}+\iota)\mathcal R/2$.
Each symmetry preserves order and Jordan products and fixes every $H_N$.

\begin{lemma}\label{lem:states}
Let $a<b$ be the endpoints of $T=T_{\delta,h}$.
There are states $\varphi_j$ on $\mathcal B(\mathcal F_\varepsilon)$,
invariant under all twelve symmetries, such that
$\varphi_j(TX)=\varphi_j(XT)=j\varphi_j(X)$ for $j=a,b$.
They are also endpoint states for $G_0=p_hT$.
The functional $\mathcal L=(a\varphi_b-b\varphi_a)/(a+b)$
has norm at most one.
For $q\le q_0$ one also has, with $h_j=\varphi_j(H)$,
\begin{equation}\label{eq:concentration}
 \varphi_j((H-h_jI)^2)<49q^4,\qquad
 \mathcal L(H)\ge\frac{b-a}{q(a+b)}-7q^2 .
\end{equation}
\end{lemma}
\begin{proof}
By the Hahn--Banach theorem, evaluation at $j$ on $C^*(I,T)$
extends to a functional of norm one on $\mathcal B(\mathcal F_\varepsilon)$.
Since it takes the value one at $I$, the extension is a state
\cite[II.6.3.1]{ref:Blackadar}.
Compose this state with $\mathcal A$ to obtain $\varphi_j$.
Since the symmetries fix $T$, we have $\varphi_j((T-jI)^2)=0$.
The Cauchy--Schwarz inequality gives the endpoint identities, and
the triangle inequality gives the norm bound for $\mathcal L$.

Finally, $T=I+qH+E_\delta$ from \eqref{eq:tail} gives
$q^2\varphi_j((H-h_jI)^2)=\varphi_j(E_\delta^2)-\varphi_j(E_\delta)^2
\le\|E_\delta\|^2$, since $T-jI$ vanishes in the state seminorm.
Also
\[
 q\{a\varphi_b(H)-b\varphi_a(H)\}
 =b-a+b\varphi_a(E_\delta)-a\varphi_b(E_\delta)
 \ge b-a-7q^3(a+b),
\]
which is \eqref{eq:concentration}.
\end{proof}

\subsection{Rational densities and change of density}

The Weyl relations define $\mathcal A_\delta$ for every real
$\delta$. The averaging argument in Proposition~\ref{prop:representation}
gives a faithful trace for each $\delta$. When several parameters
occur, we write $W_{\delta,k}$ for the generators.

\begin{lemma}
\label{lem:families}
Let $\delta=p/q$ in lowest terms. Put $\zeta=e^{2\pi ip/q}$,
$U=s\operatorname{diag}(1,\zeta,\ldots,\zeta^{q-1})$,
$Ve_j=t e_{j+1\bmod q}$ and
\[
 W_{m,n}=e^{-\pi i\delta mn}U^mV^n,
 \qquad s,t\in\mathbb T.
\]
These representations form a faithful family on $\mathcal A_\delta$.
In particular, an operator identity or inequality that holds in every
such representation holds in $\mathcal A_\delta$.
\end{lemma}
\begin{proof}
The matrices satisfy the Weyl relations. Averaging the normalized
matrix trace over $(s,t)\in\mathbb T^2$ gives zero on every $W_{m,n}$
except $W_{0,0}$. The average is therefore the faithful trace
$\tau_0$ of Proposition~\ref{prop:representation}. This proves the
assertion, including the case $q=1$.
\end{proof}

We may pass from one density to another by a Gaussian multiplier.

\begin{lemma}\label{lem:multiplier}
Let $Q$ be a positive definite quadratic form of determinant one.
For every real $t$ there is a state $\psi_t$ on $\mathcal A_t$ with
$\psi_t(W_{t,k})=e^{-\pi|t|Q(k)/2}$. For $\alpha,\delta\in\mathbb R$
the assignment
\[
 W_{\alpha,k}\longmapsto
 e^{-\pi|\alpha-\delta|Q(k)/2}W_{\delta,k}
\]
extends to a unital completely positive map from $\mathcal A_\alpha$
into $\mathcal A_\delta$. In particular, every state $\psi$ on
$\mathcal A_\alpha$ gives a state on $\mathcal A_\delta$ taking the
value $e^{-\pi|\delta-\alpha|Q(k)/2}\psi(W_{\alpha,k})$ at $W_{\delta,k}$.
\end{lemma}
\begin{proof}
Write $Q(k)=|Bk|^2$ with $B\in SL_2(\mathbb R)$ and identify
$\mathbb R^2$ with $\mathbb C$ by $(x,y)\mapsto x+iy$. For $t>0$,
$W_{t,k}\mapsto D_{\sqrt{\pi t}Bk}^{(1)}$ has the required cocycle
by \eqref{eq:weyl}, and its expectation in the
constant function $1$ is $e^{-\pi tQ(k)/2}$. For $t<0$, replace
$t$ by $|t|$ and $Bk$ by $\overline{Bk}$, reversing the phase.
For $t=0$ take the character with constant value $1$ on the generators.

The map $W_{\alpha,k}\mapsto W_{\delta,k}\otimes W_{\alpha-\delta,k}$
respects the Weyl relations. It therefore extends to a unital
$*$-homomorphism into
$\mathcal A_\delta\otimes_{\min}\mathcal A_{\alpha-\delta}$.
Composition with the slice map $\mathrm{id}\otimes\psi_{\alpha-\delta}$
gives the required completely positive map
\cite[II.9.7.1]{ref:Blackadar}. Indeed, in the representation
defining $\psi_{\alpha-\delta}$ the slice is compression to the
tensor product with the unit vector $1$. Interchange $\alpha$ and
$\delta$ and compose with $\psi$ to obtain the assertion about states.
\end{proof}

\begin{corollary}
\label{cor:monotonicity}
For $Q$ as above let $a_{\delta,Q},b_{\delta,Q}$ be the spectral
bounds of $T_{\delta,Q}=\sum_ke^{-\pi\delta Q(k)/2}W_{\delta,k}$.
If $1<\alpha\le\delta$, then
\[
 a_{\delta,Q}\ge a_{\alpha,Q},\qquad
 b_{\delta,Q}\le b_{\alpha,Q}.
\]
\end{corollary}
\begin{proof}
The map in Lemma~\ref{lem:multiplier} takes
$T_{\alpha,Q}$ to $T_{\delta,Q}$ by norm convergence of the series.
Apply it to $a_{\alpha,Q}I\le T_{\alpha,Q}\le b_{\alpha,Q}I$.
\end{proof}

\section{Endpoint states and lattice sums}
\label{sec:comparison}

Let $T$ and $S$ be strictly positive bounded operators with spectral
bounds $a<b$ and $\alpha\le\gamma$, respectively. We compare
their condition numbers using the endpoint states of $T$.
As in Lemma~\ref{lem:states}, let $\mathcal R$ denote the average
over a finite group of rotations fixing $T$, and let $\varphi_a$
and $\varphi_b$ be invariant states at $a$ and $b$. Put
\[
 k=b/a,\quad k'=\gamma/\alpha,\quad
 \mathcal E=k'/k-1,\quad
 U=\varphi_b(S)/k,\quad
 \mathcal L=\frac{a\varphi_b-b\varphi_a}{a+b}.
\]

\subsection{Comparison of the spectral bounds}
Since $\varphi_b(S)\le\gamma$, for every $L\ge\alpha$ we have
\begin{equation}\label{eq:trial}
 \mathcal E=\frac{\gamma}{k\alpha}-1\ge\frac{U-L}{L}.
\end{equation}
We shall take $L$ to be a Rayleigh quotient of $S$ or a quotient
$\varphi_a(F^*SF)/\varphi_a(F^*F)$ with $\varphi_a(F^*F)>0$.

To estimate the contribution of the terms that vanish under
rotational averaging, put
\[
 \theta=\frac b{a+b},\qquad
 \varphi_*=\theta\varphi_a+(1-\theta)\varphi_b,\qquad
 m_0=\varphi_*(T)=\frac{2ab}{a+b},\quad
 m=\varphi_*(S),\quad\lambda=m_0/m .
\]
The weights satisfy $\theta a=(1-\theta)b$. Write $D=S-T$,
$D_0=\mathcal R(D)$ and $D_c=D-D_0$.

\begin{proposition}\label{prop:variance}
Put
\begin{equation}\label{eq:variance}
 J=\mathcal L(D_0)+\frac{\lambda}{b-a}\varphi_*(D_c^2),\qquad
 \Delta=\frac{a\gamma-b\alpha}{a+b}=\theta\alpha\mathcal E .
\end{equation}
Then
\[
 \mathcal L(D_0)\le\Delta,\qquad
 J\le\Delta+\frac{a+b}{2m(b-a)}\Delta^2 .
\]
In particular, $J>0$ implies $\mathcal E>0$.
\end{proposition}
\begin{proof}
Write $P=\mathcal R(S)$, $L=\mathcal L(D_0)$ and
$A=1/(4\theta(1-\theta))$. Since $\mathcal L(T)=0$ and
$\alpha I\le P\le\gamma I$, we have $L=\mathcal L(P)\le\Delta$.
Invariance gives
\[
 2\theta\varphi_a(P)=m-L,\qquad
 2(1-\theta)\varphi_b(P)=m+L .
\]
Since $S=P+D_c$ and $\mathcal R(PD_c)=\mathcal R(D_cP)=0$,
the Cauchy--Schwarz inequality in each endpoint state gives
\[
 \begin{aligned}
 \varphi_*(S^2)
 &=\varphi_*(P^2)+\varphi_*(D_c^2)\\
 &\ge\frac{(m-L)^2}{4\theta}+\frac{(m+L)^2}{4(1-\theta)}
        +\varphi_*(D_c^2)\\
 &=A(m^2+L^2)+\frac{(b-a)m}{m_0}J .
 \end{aligned}
\]
For the reverse estimate put $n=\theta\alpha+(1-\theta)\gamma$.
Applying $\varphi_*$ to $(S-\alpha I)(\gamma I-S)\ge0$ and
completing the square, we obtain
\[
 \begin{aligned}
 \varphi_*(S^2)&\le(\alpha+\gamma)m-\alpha\gamma\\
 &=A\{m^2+\Delta^2-(m-n)^2\}
             +\frac{(b-a)m}{m_0}\Delta .
 \end{aligned}
\]
Comparing the two estimates and using $Am_0=(a+b)/2$ gives the
second inequality with $\Delta^2-L^2-(m-n)^2$ in place of $\Delta^2$.
Finally, $\gamma\ge\alpha$ and $\alpha\le m$ imply
$\Delta\ge-m(b-a)/(a+b)$. Hence the upper bound for $J$ is
nonpositive whenever $\Delta\le0$.
\end{proof}

We now take $T=T_{\delta,h}$ and $S=T_{\delta,\tau}$.
To estimate $J$ in \eqref{eq:variance}, we need bounds on the
moments of $H_3$ and on the contribution of the shells of norms
one and three to $\varphi_*(D_c^2)$.

\subsection{The centered part of the Weyl expansion}
On each orbit $O$ of six vectors, write $X_1,X_2,X_3$ for the
three sums $W_k+W_{-k}$ over opposite pairs. Let $w_i$ be the
coefficient of $X_i$ in $S$ and $\bar w$ the mean of the three
coefficients. Put
\[
 D_O=\sum_{i=1}^3(w_i-\bar w)X_i,\qquad
 \widehat D_{\ge n}=\sum_{O:N(O)\ge n}D_O,\qquad
 \|X\|_\varphi^2=\varphi(X^*X).
\]
Since $\mathcal R(T)=T$ and the shells of norms one and three
are single orbits,
\[
 D_c=S-\mathcal R(S)=D_1+D_3+\widehat D_{\ge4}.
\]
Here $D_1,D_3$ correspond to these two orbits.

Write $W_O=\sum_i(w_i-\bar w)^2$. Averaging over cyclic permutations
gives
\begin{equation}\label{eq:orbit-variance}
 \mathcal R(D_O^2)=W_O
 \left\{\frac12\sum_iX_i^2-\frac16\Big(\sum_iX_i\Big)^2\right\}
 \le6W_O I.
\end{equation}
Indeed, the average coefficient of $X_iX_j$ is $W_O/3$ for $i=j$
and $-W_O/6$ otherwise, and $\|X_i\|\le2$.

For the first shell we have
\begin{equation}\label{eq:square}
 H^2=6I+2\cos(\pi\delta)(H+H_3)+H_4 .
\end{equation}
Opposite pairs of unit vectors contribute $6I$ to $H^2$,
and equal pairs contribute $H_4$. The remaining pairs make
angles of $\pi/3$ or $2\pi/3$. Each vector of norm three or one
is the sum of exactly one such unordered pair. The two orders
give conjugate phases $e^{\pm i\pi\delta}$.

The fourth moment of $H$ with respect to the trace gives a lower
bound for $\mathcal L(H)$.

\begin{lemma}\label{lem:trace-width}
For $q\le q_0$ we have
\[
 \mathcal L(H)\ge\sqrt{\frac7{1+7q^2}}-14q^2 .
\]
\end{lemma}
\begin{proof}
Put $d=-\cos(\pi\delta)$. Orthogonality of the Weyl operators
with respect to the trace and \eqref{eq:square} give
\[
 \tau_0(H^2)=6,\qquad \tau_0(H^3)=-12d,\qquad
 \tau_0(H^4)=42+48d^2 .
\]
Thus the state $\psi(X)=\tau_0((H+dI)X(H+dI))/(6+d^2)$ satisfies
\[
 \psi(H)=0,\qquad \psi(H^2)=\frac{42+30d^2}{6+d^2}\ge7 .
\]
Let $u=(a+b-2)/(2q)$ and $v=(b-a)/(2q)$. By \eqref{eq:tail},
$\|H-uI\|\le v+7q^2$. Applying $\psi$ to $(H-uI)^2$ gives
$v+7q^2\ge\sqrt{7+u^2}$. Since $v>0$ and $1+qu=(a+b)/2>0$,
we may increase the denominator to $1+q|u|$ before using this bound
for $v$. Thus \eqref{eq:concentration} gives
\[
 \mathcal L(H)\ge\frac{v}{1+qu}-7q^2
 \ge\frac{\sqrt{7+u^2}}{1+q|u|}-14q^2
 \ge\sqrt{\frac7{1+7q^2}}-14q^2 ,
\]
where the last step is the Cauchy--Schwarz inequality.
\end{proof}

\subsection{Bounds for a triangular sum}

The following bounds apply to $H$ and to the analogous sum over
a triangular sublattice.

\begin{lemma}
\label{lem:triangle}
Let $U,V$ be unitaries with $UV=e^{2\pi i\alpha}VU$ and put
$Z=e^{i\pi\alpha}UV^*$,
$J=U+U^*+V+V^*+Z+Z^*$. Then
\[
 -3\sec\!\left(\frac\pi3\operatorname{dist}(\alpha,2\mathbb Z)\right)I
 \le J\le
 3\sec\!\left(\frac\pi3\operatorname{dist}(\alpha,2\mathbb Z+1)\right)I.
\]
For $U=W_u$ and $V=W_v$ in $\mathcal A_\delta$ we have
$\alpha=\delta\det(u,v)$ and $Z=W_{u-v}$.
\end{lemma}
\begin{proof}
Let $2j$ be an even integer nearest to $\alpha$ and set
$\lambda=\pi(\alpha-2j)/3$. Put
\[
 P=I+e^{-i\lambda}U+e^{i\lambda}V,\qquad
 Q=I+e^{i\lambda}U+e^{-i\lambda}V.
\]
Since $V^*U=e^{i\pi\alpha}Z$ and $UV^*=e^{-i\pi\alpha}Z$,
expansion gives
\[
 \frac12(P^*P+QQ^*)=3I+\cos\lambda\,J.
\]
The lower bound follows since $|\lambda|\le\pi/3$. Replacing
$(U,V,\alpha)$ by $(-U,-V,\alpha+1)$ replaces $Z$ by $-Z$ and
$J$ by $-J$. The lower bound for $-J$ is the desired upper bound.
The last assertion follows from the Weyl relations.
\end{proof}

For $H_3$ and $H_4$ we may take the pairs of vectors
$((1,1),(-1,2))$ and $((2,0),(0,2))$, respectively.
The corresponding parameters are $3\delta$ and $4\delta$.

\subsection{The shells of norms one and three}

We next relate $H$ and $H_3$.
Put $v_1=(1,0)$, $v_2=(0,1)$, $v_3=(1,-1)$,
$X_i=W_{v_i}+W_{-v_i}$ and $H=X_1+X_2+X_3$.
In this subsection $d=-\cos(\pi\delta)$ and $g=\sqrt{3-3d^2}$.

\begin{lemma}\label{lem:odd-square}
For either sign $\sigma=\pm1$,
\begin{equation}\label{eq:odd-square}
 (g-\sigma d)\sigma H_3\ge H^2+(3d-\sigma g)H-12I .
\end{equation}
\end{lemma}
\begin{proof}
Let $B(v)=(W_v-W_{-v})/i$ and
$(Z_1,Z_2,Z_3)=(B(v_1),-B(v_2),-B(v_3))$.
Rotation takes $Z_j$ to $-Z_{j+1}$, with indices taken modulo
three. The Weyl relations give
\[
 \sum_j Z_j^2=6I-H_4,\qquad
 \sum_j Z_j Z_{j+1}=e^{i\pi\delta}H_3-e^{-i\pi\delta}H .
\]
For either nontrivial cube root of unity $\zeta$ set
$P=Z_1+\zeta Z_2+\bar\zeta Z_3$. Expanding and using
\eqref{eq:square}, we get
\[
 P^*P=12I-H^2-3dH-dH_3-2\Im(\zeta)\sin(\pi\delta)(H+H_3).
\]
Choose $\zeta$ so that $-2\Im(\zeta)\sin(\pi\delta)=\sigma g$.
The assertion follows from $P^*P\ge0$.
\end{proof}

To compute the mixed term in $(D_1+D_3)^2$, pair $X_i$ with the sum
$Y_i=W_{u_i}+W_{-u_i}$ in the perpendicular direction, where
$u_1=(-1,2)$, $u_2=(2,-1)$ and $u_3=(1,1)$. Thus $\sum_iY_i=H_3$.
We write $A\circ B=(AB+BA)/2$ and use the average $\mathcal A$
of Lemma~\ref{lem:states}.

\begin{lemma}\label{lem:projection}
Let $s,t\in\mathbb R^3$ satisfy $\sum_i s_i=\sum_i t_i=0$. Put
\[
 D_1=\sum_i s_iX_i,\quad D_3=\sum_i t_iY_i,\quad
 W=\sum_i s_i^2>0,\quad
 \mathcal C=\sum_i s_it_i,\quad \nu=-\mathcal C/(3W).
\]
With $c=2d^2-1$ put
\[
 M_\nu=H^2/3+d(H+H_3)-\nu(6cH_4-H\circ H_3).
\]
Then
\begin{equation}\label{eq:projection}
 \mathcal A((D_1+D_3)^2)=WM_\nu+\mathcal A(D_3^2)\ge WM_\nu .
\end{equation}
\end{lemma}
\begin{proof}
Since $\sum_i X_i^2=6I+H_4$, equations \eqref{eq:orbit-variance}
and \eqref{eq:square} give
\[
 \mathcal A(D_1^2)=W\{(6I+H_4)/2-H^2/6\}
                 =W\{H^2/3+d(H+H_3)\}.
\]
The symmetries of $L$ induce all six permutations of the pairs
$(X_i,Y_i)$. Under these permutations the average of $s_it_j$ is
$\mathcal C/3$ for $i=j$ and $-\mathcal C/6$ for $i\ne j$. Thus
\[
 \mathcal A(D_1\circ D_3)=
 \mathcal C\left(\frac12\sum_i X_i\circ Y_i-\frac16 H\circ H_3\right).
\]
Here $\sum_iX_i\circ Y_i=2cH_4$ by the Weyl relations, since
$|\det(v_i,u_i)|=2$ and the pairs $\{\pm(v_i+u_i)\}$,
$\{\pm(v_i-u_i)\}$ cover the shell of norm four twice. Adding the three
terms of the square gives \eqref{eq:projection}.
\end{proof}

\section{Variation of the lattice}\label{sec:variation}

The sum of the Gaussian weights on the first shell need not
have a local minimum at $h$. We therefore compare its change
with the variance of these weights. Theorem~\ref{thm:boundary}
reduces this comparison to an estimate at the square lattice $i$.
We take $\beta>0$ and write $q=e^{-\beta}$. In the application
$\beta=\pi\delta/\sqrt3$.

\subsection{Variation of the angle}

Let $\tau=x+iy\in\mathcal D_+$, and write $C=\cosh r$, $S=\sinh r$,
where $r$ is given by \eqref{eq:distance}. We call the part
of $\mathcal D_+$ with $y\le7/6$ the core. The three pairs in the first
shell have normalized squared lengths
\[
 \ell_1=\frac{\sqrt3}{2y},\qquad
 \ell_2=\frac{\sqrt3(x^2+y^2)}{2y},\qquad
 \ell_3=\frac{\sqrt3((1-x)^2+y^2)}{2y}.
\]
In particular,
\[
 \ell_1\le\ell_2\le\ell_3,\qquad
 \ell_1+\ell_2-\ell_3=\frac{\sqrt3 x}{y}\ge0.
\]
By \eqref{eq:orbit}, $\ell_j=C+S\alpha_j$, where
$\alpha_1\le\alpha_2\le\alpha_3$ are the values of
$\cos(\theta+2\pi j/3)$ arranged in increasing order. At $h$
the map $z\mapsto i\sqrt3\,z$ takes the first shell onto the
shell of norm three, while $z\mapsto 2z$ takes it onto the shell
of norm four. Thus the corresponding normalized
squared lengths are $3(C-S\alpha_j)$ and $4(C+S\alpha_j)$,
respectively.

\begin{lemma}\label{lem:angle}
Let $R_*=\log\sqrt3$. For fixed $r>0$ the maximum of $\alpha_3$
on $\mathcal D_+$ is $\min\{1,\tfrac12\coth r\}$. If $r\le R_*$,
the maximum is attained on the unit circle at
\begin{equation}\label{eq:arc}
 x_r=\frac{3-e^{2r}}{3+e^{2r}},\qquad
 y_r=\frac{2\sqrt3 e^r}{3+e^{2r}}.
\end{equation}
If $r\ge R_*$, it is attained on the imaginary axis at
\begin{equation}\label{eq:rectangle}
 x_r=0,\qquad y_r=\frac{\sqrt3 C+\sqrt{3C^2-4}}2.
\end{equation}
If $\tau$ belongs to the core, then $r<7/12$ and $y_r\le7/6$.
\end{lemma}

\begin{proof}
Since $\sum_j\alpha_j=0$, we have $C-2S\alpha_3=\ell_1+\ell_2-\ell_3\ge0$.
The bound $C/(2S)$ equals $1$ at $r=R_*$. Substitution of
\eqref{eq:arc} and \eqref{eq:rectangle}
gives, respectively,
\[
 (\ell_1,\ell_2,\ell_3)=(Z,Z,e^r),\qquad Z=(e^r+3e^{-r})/4,
\]
and
\[
 (\ell_1,\ell_2,\ell_3)
 =\frac{\sqrt3}{2}(y_r^{-1},y_r,y_r+y_r^{-1}).
\]
The first triple gives $\alpha_3=1$ and the second gives
$\alpha_3=C/(2S)$.

By \eqref{eq:distance}, $C$ decreases with $x$ and
increases with $y$ on $\mathcal D_+$, since
$y^2-(x^2-x+1)\ge x(1-2x)\ge0$. On the core we may therefore
increase $y$ to $7/6$ and then decrease $x$ to zero. This gives
$C\le85/(42\sqrt3)$ and
\[
 e^r\le\frac{85+\sqrt{1933}}{42\sqrt3}
 <\frac{89}{50}<P_4(7/12),
\]
where we used $\sqrt{1933}<44$ and $\sqrt3>433/250$.
On the arc $y_r\le1$. On the imaginary axis $y_r\ge1$ and
$y_r+y_r^{-1}=\sqrt3 C\le85/42$, so $y_r\le7/6$.
\end{proof}

\begin{lemma}\label{lem:angular-sum}
Suppose $f\in C^3([-1,1])$ and $f'''\le0$. Then $\sum_j f(\alpha_j)$
is nonincreasing in $t=\cos(3\theta)$, strictly so if $f'''<0$.
Its minimum over all angles occurs at $(-1/2,-1/2,1)$. At a fixed
positive distance from $h$ in the core, the minimum occurs at
\eqref{eq:arc} or \eqref{eq:rectangle}
according as $r\le R_*$ or $r\ge R_*$. To compare a given triple
with those for larger $t$, it suffices to assume $f'''\le0$ on
$[\alpha_1,1]$ for the initial triple.
\end{lemma}

\begin{proof}
The $\alpha_j$ are the roots of $p_t(u)=u^3-3u/4-t/4$.
For $-1<t<1$ they are distinct, and
\[
 \frac d{dt}\sum_j f(\alpha_j)
 =\frac14\sum_j\frac{f'(\alpha_j)}{p_t'(\alpha_j)}
 =\frac14 f'[\alpha_1,\alpha_2,\alpha_3]\le0.
\]
The last inequality follows from the concavity of $f'$, since the
second divided difference compares two successive secant slopes.
Both extreme roots increase with $t$, since $p_t'$ is positive
at each of them. Thus no root falls below the initial value of
$\alpha_1$, and the minimum occurs when $\alpha_3$ is largest.
The assertions follow by continuity at $t=\pm1$ and
Lemma~\ref{lem:angle}.
\end{proof}

For $z=\beta S$ and $a=e^{-\beta(C-1)}$, put
\[
 w_j=qa e^{-z\alpha_j},\qquad z_j=q^3a^3e^{3z\alpha_j},\qquad
 P_1=\sum_jw_j,\quad P_3=\sum_jz_j,\quad P_4=\sum_jw_j^4.
\]
Here $P_1,P_3,P_4$ denote shell sums. We use the unnormalized
variance $W=\sum_j(w_j-P_1/3)^2$.
Writing $\bar v=\frac13\sum_j e^{-z\alpha_j}$, we have
\begin{equation}\label{eq:angular-variance}
 \frac{W}{q^2a^2}=\sum_j(e^{-z\alpha_j}-\bar v)^2
 =\frac23\sum_j(e^{-2z\alpha_j}-e^{z\alpha_j}).
\end{equation}
The last equality follows from $\alpha_i+\alpha_j=-\alpha_k$
for distinct indices.

\begin{lemma}\label{lem:angular-variance}
For fixed $\beta,r>0$, $P_1$ and $W$ decrease strictly with
$t=\cos(3\theta)$, and $P_3$ increases strictly.
\end{lemma}
\begin{proof}
By \eqref{eq:angular-variance} we need only apply
Lemma~\ref{lem:angular-sum} to
\[
 e^{-zu},\qquad e^{-2zu}-e^{zu},\qquad -e^{3zu}.
\]
All three functions have negative third derivative.
\end{proof}

Taking $t=1$ and $t=-1$ gives the sharp bounds
\begin{equation}\label{eq:angular-estimate}
 \frac23(e^{z/2}-e^{-z})^2\le\frac{W}{q^2a^2}
                 \le\frac23(e^z-e^{-z/2})^2.
\end{equation}
For $z>0$, equality on either side determines the triple up to order.

\subsection{Rectangles and the covariance of two shells}

We first compare rectangular lattices in the core with the
square lattice. In the next lemma $a=\sqrt3\beta/2$.

\begin{lemma}\label{lem:rectangles}
For $a>15/8$ and $1<y\le7/6$, let
\[
 p=e^{-a/y},\quad w=e^{-ay},\quad z=pw,\quad S=p+w.
\]
On the imaginary axis we have
\[
 \begin{aligned}
 P_1&=S+z,& P_3&=z(1+p^3+w^3),\\
 P_4&=p^4+w^4+z^4,& W&=p^2+w^2+z^2-P_1^2/3.
 \end{aligned}
\]
Then $P_1',W'>0$, $P_3'<0$ and $P_4'<P_1'/3$, where the
derivatives are taken with respect to $y$. In particular,
$CP_1-BP_3-DP_4+KW$ increases strictly if $C>D/3$ and $B,D,K\ge0$.
\end{lemma}
\begin{proof}
Put $d=y-y^{-1}$, $b=2\log y$ and $t=ad-b$. Then $d\ge b$,
so $t\ge(a-1)d>0$. Differentiation gives
\[
 S'=(a/y^2)p(1-e^{-t})>0,\qquad
 \kappa=-\frac{z'}{S'}=\frac{ywd}{1-e^{-t}}
 <e^{-a}\left(\frac{13}{42}+\frac1{a-1}\right)<\frac{61}{273}<\frac14.
\]
Here we used $(1-e^{-t})^{-1}\le1+t^{-1}$, $yw\le e^{-a}$ and
$P_7(15/8)>13/2$. It follows that $P_1'=S'(1-\kappa)>0$ and
\[
 W'=\tfrac23 S'\{(2S-z)+\kappa(3+S-2z)\}>0.
\]
Since $a/y>45/28>3/2$ and $e^{3/2}>1+3/2+9/8+9/16>4$, both $p$ and $w$
are less than $1/4$. Also $1-e^{-t}<ad$ gives
$\kappa/z>ye^{a/y}/a>2$. Consequently
\[
 P_3'/S'=-\kappa(1+S^3-6zS)+3z(S^2-z)
 <-2z(13/16)+3z/4=-7z/8<0.
\]
Finally, $(1-e^{-u})/u$ decreases for $u>0$, so
\[
 \frac{(p^4+w^4)'}{S'}\le4e^{-3a/y}\frac{4ad-b}{ad-b}
 \le4e^{-18a/7}\frac{4a-1}{a-1}<\frac{208}{7}e^{-135/28}.
\]
Since $(z^4)'<0$ and $e^{135/28}>120>6084/53$, this gives
\[
 \frac{P_4'}{P_1'}<
 \frac{(208/7)e^{-135/28}}{1-61/273}<\frac13 .
\]
\end{proof}

For a given orbit $O$ of norm $N$ write $W_N$ for the variance
$W_O$ in \eqref{eq:orbit-variance}. In particular, $W_1=W$.
For the shells of norms one and three let $\mathcal C$ and $\nu$ be as in
Lemma~\ref{lem:projection}, with
$s_j=w_j-P_1/3$ and $t_j=z_j-P_3/3$.

\begin{lemma}\label{lem:covariance}
For any orbit of norm $N\ge3$, if $\beta\ge13/6$ and $0<r\le7/12$, then
\[
 \sqrt{W_N/W}\le\mathscr R_N(\beta,r):=
 e^{-(N-1)\beta C}\frac{e^{N\beta S}-e^{-N\beta S/2}}
                              {e^{\beta S/2}-e^{-\beta S}},
 \qquad C=\cosh r,\quad S=\sinh r.
\]
The bound decreases with $\beta$ and increases with $r$.
Moreover, $0<\nu<1/18$ if $\beta\ge2.266$ and $\tau\ne h$
belongs to the core.
\end{lemma}
\begin{proof}
The upper bound in \eqref{eq:angular-estimate} at $N\beta$ and
the lower bound at $\beta$ give the estimate for $\sqrt{W_N/W}$.
For $x=e^{-3\beta S/2}$ and $P=\sum_{j=0}^{N-1}x^j$ the upper
bound becomes
\[
 \mathscr R_N=e^{-\beta((N-1)C-(N-1/2)S)}P.
\]
It decreases with $\beta$ since $\tanh r<7/12$. Pairing $j$
with $N-j$ gives
\[
 (1+x)xP'-(N-1)xP=\sum_{j=1}^{N-1}(2j-N)x^j\le0.
\]
Since $3\beta S/4>r$, we obtain
$xP'/P\le(N-1)x/(1+x)<(N-1)(1-\tanh r)/2$. Hence
\[
 \frac{\partial_r\log\mathscr R_N}{\beta C}
 =N-\tfrac12-(N-1)\tanh r-\tfrac32 xP'/P
 >\tfrac12+\tfrac{N-1}4(1-\tanh r)>0 .
\]

The triples $(w_j)$ and $(z_j)$ are oppositely ordered and
neither is constant. Thus $\mathcal C<0$, and Cauchy--Schwarz gives
$3\nu\le\sqrt{W_3/W}$. Suppose $\beta\ge2.266$ and $\tau$ lies
in the core.
Put $p=e^{-\sqrt3\beta/2}<1/7$, since $\sqrt3\beta/2>1.96$
and $P_6(1.96)>7$. For $r\le R_*$ we have
\[
 \mathscr R_3(\beta,r)\le\mathscr R_3(\beta,R_*)
 =p(1+p+p^2)<\frac p{1-p}<\frac16 .
\]
For $r\ge R_*$ the angular minimum of $W$ occurs on the imaginary
axis. By Lemma~\ref{lem:rectangles}, $W$ is therefore
at least its value $2(p-p^2)^2/3$ at the square. Also,
$\alpha_j\le C/(2S)$ implies $3(C-S\alpha_j)\ge3C/2\ge\sqrt3$.
Thus $0<z_j\le p^2$, whence $W_3\le2p^4/3$ by maximizing the
variance on the cube $[0,p^2]^3$ at a vertex. This gives
$\sqrt{W_3/W}\le p/(1-p)<1/6$ once again.
\end{proof}

\subsection{The arc from the hexagon to the square}

On the arc \eqref{eq:arc} write $u=e^r$ and
$Z=(u+3/u)/4$. We shall use the four functions
\[
 \begin{aligned}
 G_\beta(r)&=\frac{P_1-3q}{q}=e^{-\beta(u-1)}+2e^{\beta(1-Z)}-3,\\
 D_\beta(r)&=\sqrt{\frac{3W}{2q^2}}=e^{\beta(1-Z)}-e^{-\beta(u-1)},\\
 H_\beta(r)&=\frac{P_3-3q^3}{q}=e^{-\beta(3/u-1)}
       +2e^{-\beta((9u+3/u)/4-1)}-3e^{-2\beta},\\
 T_\beta(r)&=\frac{P_4-3q^4}{q}=e^{-\beta(4u-1)}
       +2e^{-\beta(4Z-1)}-3e^{-3\beta}.
 \end{aligned}
\]
We first vary $\beta$ while keeping $r$ fixed.

\begin{lemma}\label{lem:density}
For $0<r\le R_*$ and $\beta\ge2$,
\[
 \partial_\beta G_\beta>0,\qquad\partial_\beta D_\beta>0,
 \qquad\partial_\beta H_\beta<0,\qquad\partial_\beta T_\beta<0 .
\]
\end{lemma}
\begin{proof}
Put $a=u-1$ and $k=(3-u)/(4u)$, so that $1-Z=ka$. Since
\[
 2ke^{2a(1+k)}>2k\{1+2a(1+k)\}
 =1+\frac{3a(3-u^2)}{4u^2}\ge1,
\]
we have $\partial_\beta G_\beta>0$. Also
$\partial_\beta D_\beta=kae^{\beta ka}+ae^{-\beta a}>0$.

To treat $H_\beta$ and $T_\beta$ together, let $(N,p)=(3,1)$ or
$(4,2)$ and take the corresponding triple
\[
 (a_i)=(3/u,(9u+3/u)/4,(9u+3/u)/4)
 \quad\text{or}\quad (4u,4Z,4Z).
\]
In either case the derivative is $-e^{-(N-1)\beta}F(\beta)$, where
\[
 F(\beta)=\sum_i(a_i-1)e^{\beta(N-a_i)}-3(N-1).
\]
Each $a_i$ exceeds $1$, so $F$ is convex. Also $F(1/(N-1))\le0$
by $(1-t)e^t\le1$ with $t=(N-a_i)/(N-1)$. By convexity it
suffices to show that $F(2)>0$.

With the above choice of $p$, the numbers $x_i=(N/a_i)^p$ satisfy
\[
 \sum_i x_i-3=
 \begin{cases}
 3(u-1)^3/(3u^2+1),&N=3,\\
 3(u^2-1)^2(3-u^2)/[u^2(u^2+3)^2],&N=4
 \end{cases}
 \quad\ge0 .
\]
Put $a=Nx^{-1/p}$ and $f(x)=(a-1)e^{2(N-a)}$. We claim that
\[
 f(x)>f(1)+f'(1)(x-1)
\]
for $x\ne1$ in the range of the $x_i$. Indeed, with $y=2(a-1)$
the sign of $f''$ is that of $y^2-(p+1)y+p-3$. For $N=4$ we
have $a\ge2\sqrt3$, so $f$ is strictly convex. For $N=3$ it is
strictly convex up to $x=1$ and changes convexity at most once
on $[1,\sqrt3]$, from convex to concave. Thus we need only check
the tangent inequality at the right endpoint, where
\[
 f(\sqrt3)=(\sqrt3-1)e^{2(3-\sqrt3)}
 >.732 P_5(2.53)>2+9(\sqrt3-1).
\]
Since $f(1)=N-1$ and $f'(1)>0$, summing the tangent inequalities
gives $F(2)>0$.
\end{proof}

On the arc we shall use primes for differentiation with respect to $r$.

\begin{lemma}\label{lem:radial}
If $\beta\ge13/6$, then $H_\beta'''(r)>0$ for $0\le r\le R_*$.
In particular, $H_\beta$ increases strictly on this interval.
\end{lemma}
\begin{proof}
Let $\lambda=3\beta$, $a=u^{-1}$, $Z_+=(3u+u^{-1})/4$ and
$V_+=(3u-u^{-1})/4$. Then
\[
 e^{2\beta}H_\beta=A+2L-3,\qquad
 A=e^{\lambda(1-a)},\quad L=e^{\lambda(1-Z_+)} .
\]
Since $Y=\lambda a\ge13/(2\sqrt3)>15/4$, differentiation gives
\[
 A'''=Y(Y^2-3Y+1)A>Y^3A/4,\qquad
 L'''=\lambda V_+(3\lambda Z_+-1-\lambda^2V_+^2)L
 >-\lambda^3V_+^3L.
\]
It suffices to prove
\[
 8(V_+/a)^3e^{-\lambda(Z_+-a)}\le1 .
\]
The left side equals $1$ at $u=1$. Its logarithmic derivative
with respect to $u$ is negative, since
\[
 \frac{18u}{3u^2-1}\le\frac9u\le\frac92(1+u^{-2})
             <\frac{3\lambda}{4}(1+u^{-2}).
\]
The last assertion follows from $H_\beta'(0)=0$ and
$H_\beta''(0)=3e^{-2\beta}\lambda(\lambda-2)/2>0$.
\end{proof}

We now reduce the comparison of shell sums and variance to a
single estimate at the square lattice. In the following theorem
$C$ denotes the coefficient of the first shell.

\begin{theorem}\label{thm:boundary}
Suppose $13/6\le\beta_0\le4$, $\beta\ge\beta_0$ and
$C,B,D,K\ge0$, with $C+B+K>0$. Let
\[
 \mathcal J=C\frac{P_1-3q}{q}-B\frac{P_3-3q^3}{q}
             -D\frac{P_4-3q^4}{q}+K\frac W{q^2}.
\]
If $D>0$, assume $C>D/3$ and
\begin{equation}\label{eq:angular-condition}
 64D w_{\max}^3<C,\qquad w_{\max}=\max_i w_i .
\end{equation}
The coefficients are fixed, and \eqref{eq:angular-condition} is required
only at the shape where $\mathcal J$ is to be estimated.
Write
\[
 F_\beta=CG_\beta-BH_\beta-DT_\beta+\tfrac23K D_\beta^2,
 \qquad m_*=F_{\beta_0}(R_*).
\]
Then $F_{\beta_0}(r)/r^2$ decreases strictly on $(0,R_*]$ and
\[
 \mathcal J\ge m_*\,r^2/R_*^2\quad(0<r\le R_*),\qquad
 \mathcal J\ge m_*\quad(r\ge R_*\text{ in the core}).
\]
Consequently, if $m_*>0$, then at every point of the core other
than $h$ satisfying the above hypotheses,
\begin{equation}\label{eq:boundary}
 \mathcal J>\frac{144m_*}{49}r^2 .
\end{equation}
\end{theorem}

\begin{proof}
Fix $r$ and put $w(u)=e^{-\beta(\cosh r+u\sinh r)}$. For
$u\ge\alpha_1$ we have $w(u)\le w_{\max}$, so
\[
 \frac{d^3}{du^3}\{Cw(u)-Dw(u)^4\}
 =-(\beta\sinh r)^3w(u)\{C-64Dw(u)^3\}\le0.
\]
By Lemmas~\ref{lem:angular-sum} and
\ref{lem:angular-variance}, increasing $\cos(3\theta)$
can only decrease $\mathcal J$. Thus $\mathcal J\ge F_\beta(r)$
if $r\le R_*$. For $r\ge R_*$ in the core, the same argument
bounds $\mathcal J$ below by its value at \eqref{eq:rectangle}.
On the imaginary axis $\mathcal J$ increases with $y$ by
Lemma~\ref{lem:rectangles}, with $a=\sqrt3\beta/2>15/8$.
The increase is strict even when $C=D=0$, since $P_3'<0<W'$
and $B+K>0$. Hence $\mathcal J\ge F_\beta(R_*)$ for $r\ge R_*$
in the core.
Lemma~\ref{lem:density} permits us to replace $\beta$
by $\beta_0$ in both lower bounds.

It remains to show that $F_{\beta_0}(r)/r^2$ decreases strictly.
For this purpose write $\beta=\beta_0$ and put
\[
 V=(3/u-u)/4,\qquad A=e^{-\beta(u-1)},\qquad L=e^{\beta(1-Z)},
 \qquad u=e^r,\quad Z=(u+3/u)/4.
\]
With $Y=\beta u$, $Q=YA$, $p=\beta VL$, set
\[
 h(t)=t^2-3t+1,\qquad b(t)=3tZ-t^2V^2-1,\qquad X=2p b(\beta).
\]
Differentiation gives
\[
 D_\beta''=-\beta(Z-\beta V^2)L-(Y-1)Q<0,\qquad
 -G_\beta'''=Qh(Y)+X .
\]
Indeed $V^2=Z^2-3/4$ and $\sqrt3/2\le Z\le1$ give
$Z-\beta V^2\ge1-\beta/4\ge0$ and
$b(\beta)\ge3\beta-\beta^2/4-1\ge4$ by monotonicity in $Z$.

We claim that $-G_\beta'''\ge Q+3X/10$. This is clear for $Y\ge3$,
when $h(Y)\ge1$. Otherwise $1\le u\le18/13$, and
$u-u^{-1}\ge2\log u$ gives
\[
 \frac pQ=\frac{3/u^2-1}{4}
       \exp\!\left(\frac{3\beta}4(u-u^{-1})\right)
 \ge\frac{3u-u^3}4\ge\frac{1647}{4394}>\frac13 .
\]
Thus $X>8Q/3$, and the claim follows from $h(Y)\ge h(13/6)>-5/6$.

For the shell of norm four we obtain
\[
 -T_\beta'''=4e^{-3Y}Qh(4Y)+8p e^{-3\beta Z}b(4\beta)
 <Q/3+X/10\le -G_\beta'''/3 .
\]
Indeed, for $Y\ge2$,
$(e^{-3Y}h(4Y))'=e^{-3Y}(-48Y^2+68Y-15)<0$.
Also $b(4\beta)=4b(\beta)+3-12\beta^2V^2\le5b(\beta)$ and
$\beta Z>15/8$. The two numerical bounds needed here are
\[
 e^{13/2}>20^2(1+1/2+1/8)>12h(26/3),\qquad e^{45/8}>2^8>200 .
\]
They follow from $e^3>20$ and $\log2<.7$.

It follows from Lemma~\ref{lem:radial} and the condition
on $C,D$ that $f=CG_\beta-BH_\beta-DT_\beta$ satisfies $f'''\le0$,
strictly if $C+B>0$. Since $f(0)=f'(0)=D_\beta(0)=0$, we have
\[
 \frac{f(r)}{r^2}=\int_0^1(1-t)f''(tr)\,dt,\qquad
 \frac{D_\beta(r)}r=\int_0^1 D_\beta'(tr)\,dt .
\]
The first integral is nonincreasing, strictly so if $C+B>0$.
The second is positive for $r>0$ since $D_\beta=L-A>0$, and
decreases strictly since $D_\beta''<0$. As $C+B+K>0$, it follows
that $F_\beta(r)/r^2$ decreases strictly. Evaluating at $R_*$
gives the stated lower bounds. Finally, $r,R_*<7/12$ on the core,
which gives \eqref{eq:boundary}.
\end{proof}

At the square lattice we shall use two tangent lines to
$\beta\mapsto G_\beta(R_*)$.

\begin{corollary}\label{cor:square}
At $r=R_*$ we have $2D_\beta^2/3>.903$ for $\beta\ge2.266$.
For each $b$ in the first column and all $\beta\ge b$ we have
\begin{equation}\label{eq:square-values}
 \begin{array}{c|ccc}
 b&G_\beta>&H_\beta<&T_\beta<\\\hline
 2.266&-.1003+.223(\beta-b)&.16&.0042\\
 3.17& .155+.30(\beta-b)&.094&.0006
 \end{array}
\end{equation}
\end{corollary}
\begin{proof}
Put $Q=e^{-b}$, $L=e^{(1-\sqrt3/2)b}$ and $U=QL^2$. At $R_*$
we have
\[
 \begin{aligned}
 G_b&=U+2L-3,& H_b&=U+2Q^4L^5-3Q^2,\\
 T_b&=Q^3(U^4+2L^4-3),& D_b&=L-U.
 \end{aligned}
\]
Lemma~\ref{lem:dyadic} gives
\[
 \begin{array}{c|cc|c}
 b&Q&L&\text{values of } k \text{ for } Q,L\\\hline
 2.266&(.10372,.10374)&(1.3547,1.3548)&-3,0\\
 3.17 &(.04200,.04202)&(1.5290,1.5293)&-5,1
 \end{array}
\]
The function $\beta\mapsto G_\beta(R_*)$ is convex, with derivative
$(2-\sqrt3)L-(\sqrt3-1)U$ at $b$. Substituting the bounds for
$Q,L$ in the tangent line gives the first estimate in
\eqref{eq:square-values}. For the others use Lemma~\ref{lem:density}.
\end{proof}

\subsection{The remaining orbits}

Let $\mu_O$ be the mean of the three Gaussian weights on an orbit
$O$ of norm $N$. Its contribution to the rotation average of
$T_{\delta,\tau}-T_{\delta,h}$ is
$(\mu_O-e^{-N\beta})\sum_{k\in O}W_k$, whose norm is at most
$6|\mu_O-e^{-N\beta}|$. We first determine the sign of this
difference for $N\beta\ge3$.

\begin{lemma}\label{lem:increments}
If $0<r\le7/12$ and $\lambda=N\beta\ge3$, then $\mu_O>e^{-\lambda}$.
\end{lemma}
\begin{proof}
Lemma~\ref{lem:angular-sum} gives
$3e^\lambda\mu_O-3\ge G_\lambda(r)$, where we use the formula
for $G_\lambda$ also for $r>R_*$. Since $G_\lambda(r)$ is convex
in $\lambda$ and $G_0(r)=0$, it suffices to prove $G_3(r)>0$.

For $\sqrt3\le u=e^r\le9/5$, both $u$ and $Z=(u+3/u)/4$
increase with $r$. Hence
\[
 G_3(r)\ge G_3(\log(9/5))=e^{-12/5}+2e^{2/5}-3
 >1/12+2(37/25)-3>0 .
\]
Here we used $E_8(12/5)<12$ and $E_8(7/12)<9/5$.
If $0<r\le R_*$, apply Theorem~\ref{thm:boundary}
with $\beta_0=3$, $C=1$ and $B=D=K=0$ to obtain
$G_3(r)\ge G_3(R_*)r^2/R_*^2>0$.
\end{proof}

We estimate the mean and the centered part of the remaining
orbits using the count in Lemma~\ref{lem:counts}.

\begin{lemma}\label{lem:means}
Let $R=7/12$, $\beta\ge b\ge13/6$ and $0<r\le R$. Put
\[
 x_b=e^{-5b/9},\qquad
 T(x)=12x^7+6x^9+\frac{2x^{12}(12-11x)}{(1-x)^2}.
\]
For any rotation-invariant state $\varphi$ we have
\[
 \begin{aligned}
 D_{\ge7}:=\sum_{O:N(O)\ge7}6|\mu_O-e^{-N(O)\beta}|
 &<\mathscr D(b)qr^2,& \mathscr D(b)&=\frac{e^bT(x_b)}{3R^2},\\
 \|\widehat D_{\ge7}\|_\varphi
 &\le\Psi(b)\sqrt W,&
 \Psi(b)&=\frac{e^{13b/15}T(x_b)}{\sqrt6(1-e^{-9b/10})}.
 \end{aligned}
\]
\end{lemma}
\begin{proof}
By Lemma~\ref{lem:counts}, $\sum_{N\ge7}r_Nx^N\le T(x)$ for
$0<x<1$. There are $r_N/6$ orbits of
norm $N$. Also $89/50<e^R<9/5$ by $P_4(R)$ and $E_4(R)$.

For an orbit of norm $N\ge7$, put $\lambda=N\beta>15$,
$t=\lambda\sinh r$ and $v=e^{-t/2}$. The maximum of $\mu_O$ over
all angles occurs at the triple $(-1,1/2,1/2)$. Since
$e^{-\lambda}\ge e^{-\lambda\cosh r}$, Lemmas~\ref{lem:increments}
and~\ref{lem:angular-sum} give
\[
 \begin{aligned}
 0<3(\mu_O-e^{-\lambda})
 &\le e^{-\lambda e^{-r}}(1-3v^2+2v^3)\\
 &=e^{-\lambda e^{-r}}(1-v)^2(1+2v)
 \le e^{-\lambda e^{-r}}\min\{1,3t^2/4\}.
 \end{aligned}
\]
For $1/6\le r\le R$ the function $e^{-\lambda e^{-r}}/r^2$
increases, since $\lambda r e^{-r}>15(5/36)>2$.
For $0<r\le1/6$ use $\sinh r/r\le\cosh(1/6)<61/60$ and
$e^{-r}>5/6$. In this case
\[
 \frac{3R^2}{4}\left(\frac{61}{60}\right)^2
 \lambda^2e^{-5\lambda/18}
 \le\frac{3R^2}{4}\left(\frac{61}{60}\right)^2 15^2e^{-25/6}
 <60e^{-25/6}<1.
\]
In both cases $3(\mu_O-e^{-\lambda})/r^2<e^{-5\lambda/9}/R^2$.
Since $e^{-5\lambda/9}/q=e^{-(5N/9-1)\beta}\le e^b x_b^N$,
summing proves the first estimate.

For the second, write $C=\cosh R$ and $S=\sinh R$. Then $S>3/5$
and $C-S/2=(e^R+3e^{-R})/4<13/15$. By \eqref{eq:orbit-variance}
and Lemma~\ref{lem:covariance},
\[
 \frac{\|D_O\|_\varphi}{\sqrt{6W}}
 \le\sqrt{\frac{W_N}{W}}\le\mathscr R_N(b,R)
 <\frac{e^{13b/15}}{1-e^{-9b/10}}x_b^N .
\]
Summing over the $r_N/6$ orbits of each norm and applying the
triangle inequality gives the second estimate.
\end{proof}

\section{Endpoint states at rational densities}
\label{sec:rational}

For $\delta=5/4$, $4/3$ and $3/2$, we construct states with
prescribed values on $H$, $H_3$ and $H_4$. A symmetry of the Weyl
relations gives the corresponding states at the reflected densities.
In the following lemma a superscript indicates the parameter in
the Weyl relations.

\begin{lemma}\label{lem:reflection}
Let $F(m,n)=(n,m)$ and $\chi(m,n)=(-1)^{m+n+mn}$. The map
\[
 \mathcal A_{1-\alpha}\longrightarrow\mathcal A_\alpha,\qquad
 W^{1-\alpha}_k\longmapsto\chi(k)W^\alpha_{Fk}
\]
is a $*$-isomorphism taking $H_j^{1-\alpha}$ to $(-1)^jH_j^\alpha$.
Interchanging the two coordinates without the factor $\chi(k)$
identifies $\mathcal A_{-\alpha}$ with $\mathcal A_\alpha$
and preserves $H_j$. Thus a shift of the parameter by one changes
$H_j$ to $(-1)^jH_j$, and a shift by two leaves the relations unchanged.
\end{lemma}
\begin{proof}
The map respects products and adjoints, since
\[
 \chi(k)\chi(l)=(-1)^{\det(k,l)}\chi(k+l),\qquad
 \det(Fk,Fl)=-\det(k,l),\qquad \chi(-k)=\chi(k).
\]
The same formula with $\alpha$ replaced by $1-\alpha$ gives the inverse.
The assertion about $H_j$ follows from $N(Fk)=N(k)$ and
$\chi(k)=(-1)^{N(k)}$. Omitting $\chi$ reverses the sign of the
parameter by the determinant identity. Composing the two maps gives the assertion
about shifts.
\end{proof}

For the rest of this section put $X=\sqrt6+\sqrt2$,
$Y=\sqrt6-\sqrt2$ and $Z=2\sqrt2$.

\begin{lemma}\label{lem:quarter}
At $\delta=5/4$ we have
\[
 H^4-12H^2+8\sqrt2H=H_{16}-6I,
\]
and
\[
 \spec H\subset[-X,0]\cup[Y,Z],\qquad
 \min\spec H=-X,\qquad \max\spec H=Z.
\]
Moreover, if $D=ZI-H$, then
\[
 0\le H_3+ZI\le5D,\qquad H_4-2I\le7D.
\]
\end{lemma}
\begin{proof}
We compute the polynomial in Chambers's formula for the triangular
lattice (see \cite[arXiv version, Proposition~3.2]{ref:HKRChambers}).
Fix a representation from Lemma~\ref{lem:families}. The normalized
matrix trace $\tau$ vanishes on $W_k$ for $k\notin4\mathbb Z^2$.
For $k\in4\mathbb Z^2$ we identify $W_k$ with its scalar value.
A path of at most four unit steps from the origin can reach a
nonzero point of $4\mathbb Z^2$ only if it takes four steps in
the same direction. Thus \eqref{eq:square} and orthogonality give
\[
 \tau(H)=0,\quad \tau(H^2)=6,\quad
 \tau(H^3)=-6\sqrt2,\quad \tau(H^4)=66+H_{16}.
\]
Here the constant term of $H^4$ is $36+6(2+2+1)$, and the
vectors of norm $16$ are four times those of norm one.
Newton's identities give $\det(uI-H)=P(u)+6-H_{16}$, where
\[
 P(t)=t^4-12t^2+8\sqrt2t=t(t+X)(t-Y)(t-Z).
\]
By the Cayley--Hamilton theorem, $P(H)=H_{16}-6I$ in every such
representation. The family is faithful and $\|H_{16}\|\le6$.
Thus $P(H)\le0$, which gives the spectral inclusion.
In the representation with
$U^4=V^4=I$ we have $W_{4m,4n}=(U^4)^m(V^4)^n=I$, since
$16\delta=20$. Thus $H_{16}=6I$ and the characteristic polynomial
of $H$ is $P$. In particular, $-X$ and $Z$ belong to $\spec H$.

The matrix $M=\left(\begin{smallmatrix}1&-1\\1&2\end{smallmatrix}\right)$
satisfies $\det M=3$ and $N(Mk)=3N(k)$. Hence $W_k\mapsto W_{Mk}$
defines a $*$-homomorphism of $\mathcal A_{15/4}$ into
$\mathcal A_{5/4}$ taking $H$ to $H_3$. Since
$15/4\equiv1-5/4\pmod 2$, Lemma~\ref{lem:reflection}
and the upper bound for $H$ give $H_3\ge-ZI$.

With $d=1/\sqrt2$ and $g=\sqrt{3/2}$, apply \eqref{eq:odd-square}
with $\sigma=-1$ and then \eqref{eq:square} to obtain
\[
 \begin{aligned}
 H_3+ZI&\le\{(2Z+3d+g)D-D^2\}/(g+d)\le5D,\\
 H_4-2I&=-D(H+ZI+\sqrt2I)+\sqrt2(H_3+ZI)\\
       &\le(X-Z+4\sqrt2)D\le7D.
 \end{aligned}
\]
\end{proof}

The following trial states will be used in
Section~\ref{sec:intermediate}. Each row gives the values of a
single state on the three shell sums. The two choices of sign
in the last row give two states.

\begin{proposition}\label{prop:trials}
For the indicated values of $\delta$ there are states on
$\mathcal A_\delta$ with the following moments.
\begin{equation}\label{eq:trials}
 \begin{array}{c|rrr}
 \delta&H&H_3&H_4\\ \hline
 5/4&-X&-Y&2\\
 5/4& Z&-Z&2\\
 4/3&3&-3&3\\
 3/2&\pm2\sqrt3&\mp2\sqrt3&6
 \end{array}
\end{equation}
On passing from $\delta$ to $\delta'$ by
Lemma~\ref{lem:multiplier} with $Q=Q_h$, the columns of moments
are multiplied by $w,w^3,w^4$, respectively, where
$w=e^{-\pi|\delta-\delta'|/\sqrt3}$.
\end{proposition}
\begin{proof}
At $5/4$ take $U^4=V^4=I$. Since $U^2,V^2$ are commuting
involutions,
\[
 H_4=2I-2(I-U^2)(I-V^2)\le2I .
\]
For the vector state $\psi$ of a unit eigenvector of $H$ with
eigenvalue $-X$, use \eqref{eq:odd-square} with $\sigma=1$ and
\eqref{eq:square} to obtain
\[
 0\ge\psi(H_4)-2=\sqrt2\{\psi(H_3)+Y\}\ge0 .
\]
For the eigenvalue $Z$, the corresponding vector state $\psi_Z$
satisfies $\psi_Z(H_3)=-Z$ by Lemma~\ref{lem:quarter}, and
$\psi_Z(H_4)=2$ by \eqref{eq:square}.

At $4/3$ take $s=t=1$ in Lemma~\ref{lem:families} and
write $\zeta=e^{2\pi i/3}$. Then
\[
 H=\begin{pmatrix}2&-\zeta&-\zeta\\
 -\bar\zeta&-1&2\\-\bar\zeta&2&-1\end{pmatrix},
 \qquad H\begin{pmatrix}-2\zeta\\1\\1\end{pmatrix}
     =3\begin{pmatrix}-2\zeta\\1\\1\end{pmatrix}.
\]
As $W_{2k}=W_{-k}$, we have $H_4=H$ and hence $H_3=6I-H^2$.
Normalizing this eigenvector gives the state in the third row.

At $3/2$ take $U^2=V^2=I$. The Weyl relations give $H_4=6I$
and $H_3=-H$. Thus $H^2=12I$ by \eqref{eq:square}, and both
signs occur since $\operatorname{Tr} H=0$.
Finally, $Q_h(k)=2N(k)/\sqrt3$, so the multiplier in
Lemma~\ref{lem:multiplier} is $w^{N(k)}$ on $W_k$.
\end{proof}

\section{The Toeplitz operator for the hexagonal lattice}
\label{sec:hexagonal}

We return to the normalization of Section~\ref{sec:sampling}. Put
$G=G_0=\operatorname{Toep}_\varepsilon(P_h)$,
$\omega=\varepsilon/\delta$ and $a_0=\varepsilon/\delta^2$.
Throughout this section and the next two, $a$ and $b$ denote the
spectral endpoints of $G$. The factor $p_h$ in $G_u$ remains fixed
as the lattice varies.

At the upper endpoint we estimate $\varphi_b(G_u)$ by expanding
$\mathcal K_u$ in powers of $u$. At the lower endpoint the choice
of trial functions comes from the zeros of $P_h$. Near each
$\lambda\in L$ we have $P_h(\lambda+z)\sim |z|^2$. For the normalized
kernel at $\lambda$, the density $|k_\lambda^{(\varepsilon)}(z)|^2
e^{-|z|^2/\varepsilon}$ is exactly $e^{-|z-\lambda|^2/\varepsilon}$. We shall compare $a$ with the
common Rayleigh quotient of these kernels by estimating $G$ on
their closed span and on its orthogonal complement.

\subsection{The periodic symbol and the Taylor coefficients}

Retain $L,d,h,\sigma,P_h,p_h$ from
\eqref{eq:sigma}--\eqref{eq:profile-fourier}.
In this subsection write $P=P_h$, $y_0=\sqrt3/2$,
$N(m,n)=m^2+mn+n^2$, $\chi(m,n)=(-1)^{m+n+mn}$ and
$q=q_h=e^{-\pi/\sqrt3}$. We have $18/5<d^2<11/3$ by
$157/50<\pi<22/7$ and $12/7<\sqrt3<26/15$.

\begin{lemma}
\label{lem:mean}
If $\sigma(z)=\sum c_jz^j$, then
\[
 .26<p_h<.2652,\qquad .16303<q<.16304,\qquad
 \frac1{50}<-c_7<\frac{1027}{50000}.
\]
In particular, $|7\sqrt{720}\,c_7|<193/50$.
\end{lemma}
\begin{proof}
Put $\ell=\pi/\sqrt3$, $q_L=.16303$, $q_U=.16304$.
Since $.26563<3\log2-\ell<.26567$, Lemma~\ref{lem:dyadic}
gives $q_L<q<q_U$. Write
\[
 A=3\ell/2,\quad Q=q^3,\quad
 v_j=(-1)^{j+j(j+1)/2}(2j+1)Q^{j(j+1)/2},\quad D=\sum_{j\ge0}v_j .
\]
Pairing the terms indexed by $j$ and $-j-1$ in the theta series
in \eqref{eq:sigma} gives
\[
 e^{-z^2/2}\frac{\sigma(z)}z
 =\frac1D\sum_{j\ge0}v_j
 \frac{\sin((2j+1)\sqrt A\, z)}{(2j+1)\sqrt A\,z},
 \qquad p_h=\frac{e^{A/2}}{4A\,3^{1/4}D^2}.
\]
The coefficient of $z^6$ on the left is $c_7-1/48$.
Consequently $-c_7=A^3S/(7!D)-1/48$, where
$S=\sum_{j\ge0}(2j+1)^6v_j$.
Since $.0043331<Q<.004334$, the ratios of successive absolute
values in both series are at most $(7/5)^7 Q^3<10^{-6}$ for $j\ge2$.
The terms with $j=2$ are negative, so
\[
 \begin{aligned}
 1.012998&<1+3Q-.000001<D<1+3Q<1.01301,\\
 10.46&<1+2187Q-.007<S<1+2187Q<10.48 .
 \end{aligned}
\]
We have $2.72067<A<2.72072$ and $1.31607<3^{1/4}<1.317$.
The seventh-degree estimate in Lemma~\ref{lem:dyadic} with $k=2$
gives $3.897<e^{A/2}<3.8976$. Substitution and $\sqrt{720}<26.84$
give the stated bounds.
\end{proof}

\begin{proposition}
Let $M=M_h=\max P$. Write $\sigma(z)=z+\sum_{j\ge7,\,j\equiv1\ (6)}c_jz^j$.
Then $M<31/80$, $M/p_h>1.46$, and for $0<t<1$,
\begin{equation}\label{eq:sigma-norm}
 S_t:=\sum_{j\ge7}|c_j|^2j!t^j
 =\|\sigma\|_{\mathcal F_t}^2-t\le\frac{M}{1-t}-t.
\end{equation}
In particular $S_{4/5}<91/80$ and $S_{15/16}<5.3$.
\end{proposition}
\begin{proof}
Let $x$ and $y$ be the characters corresponding to $d$ and $dh$
in \eqref{eq:profile-fourier}, and let $U=1+x+y$. The contribution
of $N=0,1,3,4$ to $P/p_h$ is
\[
 1-q(|U|^2-3)-2q^3\operatorname{Re}\frac{1+x^3+y^3}{xy}
     +q^4(|1+x^2+y^2|^2-3).
\]
Since $x+y+xy=xy\bar U$, the real part equals
$3-3|U|^2+\operatorname{Re}(U^3/(xy))\ge3-6|U|^2$.
Also $|1+x^2+y^2|=|U^2-2xy\bar U|\le5|U|$.
Thus the sum is at most
\[
 1+3q-6q^3-3q^4-q(1-12q^2-25q^3)|U|^2.
\]
Since $q<1/6$, the coefficient of $|U|^2$ is negative.
At $z=d(1+h)/3$ we have $U=0$, so the partial sum attains this
bound. A uniform estimate for the remaining terms gives
\[
 \left|\frac M{p_h}-(1+3q-6q^3-3q^4)\right|
 <2\sum_{N\ge7}N6^{-N}=\frac1{16200}<\frac1{15000}.
\]
With $q_L=16303/100000$ and $q_U=16304/100000$ as in the proof of
Lemma~\ref{lem:mean}, we have
\[
 M<\frac{663}{2500}
   \left(1+3q_U-6q_L^3-3q_L^4+\frac1{15000}\right)<\frac{31}{80}.
\]
On the other hand,
\[
 \frac M{p_h}>1+3q_L-6q_U^3-3q_U^4-\frac1{15000}>1.46.
\]
Integrating $|\sigma(z)|^2\le Me^{|z|^2}$ against the Gaussian
measure of variance $t$ and using orthogonality gives
\eqref{eq:sigma-norm}.
\end{proof}

\smallskip\noindent
Let $P_0=-(\log\sigma)''$. By \eqref{eq:periodicity}
this function is elliptic, with $P_0(z)=z^{-2}+O(z^4)$ at zero.
The elliptic function $P_0''-6P_0^2$ is therefore entire and vanishes
at the origin. It follows that $P_0''=6P_0^2$. Expanding
$\log\sigma(z\pm t)$ at $t=0$ for $z\notin L$ gives
\[
 [t^4]\sigma(z+t)\sigma(z-t)
 =\sigma(z)^2(6P_0^2-P_0'')/12=0.
\]
The coefficient of $z^{10}$ in this identity gives
$858c_{13}+21c_7^2=0$, since the only pairs of degrees are
$(1,13),(7,7),(13,1)$. Thus $|c_{13}|<1/90000$.

\subsection{Reproducing kernels and the heat operator}

\begin{lemma}\label{lem:heat}
Let $\mathcal H_T=e^{(T/2)\partial_z^2}$. For odd $j$ and
$0<V\le t$, $|T|\le t$, we have
\[
 \frac{\|\mathcal H_Tz^j\|_V^2}V
 \le \frac{\|\mathcal H_tz^j\|_t^2}t
 =(2j-1)!!\,t^{j-1}\le 2^jj!\,t^{j-1}.
\]
In particular $\sum_j c_j\mathcal H_Tz^j$ converges absolutely
in $\mathcal F_V$ for $t\le1/3$.
\end{lemma}
\begin{proof}
Since $j$ is odd, every monomial in $\mathcal H_Tz^j$ has positive
degree. The left side is thus a polynomial in $V$ and $|T|$ with
nonnegative coefficients. For a real Gaussian $X$ of variance $t$
and mean zero,
\[
 \|\mathcal H_te^{az}\|_t^2=e^{t(a+\bar a)^2/2}
     =\mathbb E |e^{aX}|^2 .
\]
Comparing coefficients of $a^j\bar a^j$ gives the equality.
Absolute convergence follows from Cauchy--Schwarz and
\eqref{eq:sigma-norm} with $t=15/16$, since $2/3<15/16$.
\end{proof}

\begin{proposition}\label{prop:kernels}
Let $\tau=x+iy\in\mathbb H$ and $P_\tau$ be as in
Section~\ref{sec:sampling}. For $\delta=1+\varepsilon>1$
write $\mathrm T_\varepsilon=\operatorname{Toep}_\varepsilon$ and
$\omega=\varepsilon/\delta$. Then
$\spec\mathrm T_\varepsilon(P_\tau)=p_\tau\spec T_{\delta,\tau}$.
If $k_z$ is the normalized kernel at $z$ and
$F_z(w)=e^{-|z|^2/2-\bar zw}\sigma_\tau(z+w)$, then
\[
 \delta\langle k_z,\mathrm T_\varepsilon(P_\tau)k_z\rangle
 =\|F_z\|_{\mathcal F_\omega}^2
 =\sum_{j\ge0}j!\omega^j|[w^j]F_z|^2>P_\tau(z).
\]
At $z=0$ the expectation divided by $a_0=\omega/\delta$ increases
with $\varepsilon$. For the hexagonal lattice, $M/\delta<b\le M$.
\end{proposition}
\begin{proof}
The spectral identity is Proposition~\ref{prop:representation}.
Translation by $z$ in the Toeplitz integral gives the norm formula.
The constant term is $P_\tau(z)$, and $F_z$ is nonconstant since
it has isolated zeros. At $z=0$ the series starts with $\omega$,
so its quotient by $\omega$ increases with $\varepsilon$. To bound $b$, take $z$ at a maximum of $P_h$
and use $G\le MI$.
\end{proof}

For every $|u|<1$, put $\tau=\tau(u)$, $v=1+2\varepsilon$, and
\[
 R_\varepsilon(u)=\frac{p_h}{p_\tau}
   \langle k_0,\mathrm T_\varepsilon(P_\tau)k_0\rangle
 =p_h\sum_{k\in L}\chi(k)e^{-vQ_u(k)/2}.
\]
The equality follows from \eqref{eq:profile-fourier} and the
Gaussian integral. By Proposition~\ref{prop:kernels},
$R_\varepsilon(u)\ge\inf\spec G_u$.

\begin{proposition}\label{prop:gaussian}
For $0<\varepsilon\le1/4$ and $s=|u|\le1/4$ put
\[
 w=\frac{1-s^2}{1-\omega^2s^2},\qquad V=\omega w,\qquad
 T=\frac{(1-\omega^2)u}{1-\omega^2s^2}.
\]
Then
\begin{equation}\label{eq:gaussian}
 R_\varepsilon(u)=a_0w^{3/2}\frac{\|\mathcal H_T\sigma\|_V^2}{V}.
\end{equation}
\end{proposition}
\begin{proof}
Write $u=se^{i\phi}$. First suppose $s<\omega$. Let $X,Y$ be
independent centered real Gaussians with respective variances
$r_+/2,r_-/2$, where
\[
 r_\pm=V\pm|T|=\frac{\omega\pm s}{1\pm\omega s}.
\]
For $Z=e^{i\phi/2}(X+iY)$ we have
$\mathbb E|e^{aZ}|^2=e^{V|a|^2+\Re(Ta^2)}
=\|\mathcal H_Te^{az}\|_V^2$. Comparing coefficients of
$a^j\bar a^k$ gives the norm identity for polynomials.
By Lemma~\ref{lem:heat} the Taylor polynomials of $\sigma$ evaluated
at $Z$ are Cauchy in $L^2$. Their pointwise limit is $\sigma(Z)$,
so $\mathbb E|\sigma(Z)|^2=\|\mathcal H_T\sigma\|_V^2$.

Multiplying the Gaussian measure by $e^{|Z|^2}$ gives mass
$\delta/\sqrt w$ and replaces $r_\pm$ by $r_\pm/(1-r_\pm)$
after normalization. For $e^{-i\phi/2}k=\xi+i\eta$ we obtain
\[
 \frac{\sqrt w}\delta\mathbb E
   e^{|Z|^2-|k|^2/2+Z\bar k-\bar Zk}
 =\exp\!\left(-\frac{1+r_-}{1-r_-}\frac{\xi^2}2
              -\frac{1+r_+}{1-r_+}\frac{\eta^2}2\right)
 =e^{-vQ_u(k)/2}.
\]
Apply \eqref{eq:profile-fourier} to $|\sigma(Z)|^2=e^{|Z|^2}P_h(Z)$.
This gives $R_\varepsilon(u)=\sqrt w\|\mathcal H_T\sigma\|_V^2/\delta$.
For fixed $\phi$ both sides are real analytic in $s$ on a neighborhood
of $[0,1/4]$. Indeed, the Weyl sum converges normally there. In the
squared norm we continue $T$ and $\bar T$ separately, keeping the
phases $e^{\pm i\phi}$ fixed. Both continuations and $V$ have
modulus less than $1/3$ near the interval. Taking absolute values
of the monomial coefficients bounds the $(j,k)$ term by $b_jb_k$,
where $b_j=|c_j|\|\mathcal H_{1/3}z^j\|_{1/3}$. Lemma~\ref{lem:heat}
gives $\sum_jb_j<\infty$. Thus the identity extends to $s\le1/4$,
proving \eqref{eq:gaussian}.
\end{proof}

\subsection{The quadratic and cubic terms at the upper endpoint}

For $1<\delta\le5/4$ fix an invariant upper endpoint state $\varphi_b$.
Choose vectors $v_j$ with Gram matrix
$\langle v_j,v_k\rangle=\varphi_b(\mathcal C_j^*\mathcal C_k)/(\delta b)$.
Then $\|v_0\|=1$. For $j\ge1$, \eqref{eq:J-norm} and Cauchy's estimate
on $|w|=\sqrt{2j\delta}$ give
\begin{equation}\label{eq:cauchy}
 \|\mathcal C_j\|\le\sqrt{\delta b}
       \frac{(2j)!}{j!}\left(\frac e{4j}\right)^j
       \le\sqrt{2\delta b}\le\sqrt{2\delta M}.
\end{equation}
For the second inequality apply the trapezoidal rule to the concave
function $\log x$ to get
$\log((2j)!/j!)\le\int_j^{2j}\log x\,dx+\tfrac12\log 2$.
It follows that $\|v_j\|\le\sqrt2$ for all $j$.

By \eqref{eq:covariance}, $v_j$ and $v_k$ are orthogonal
unless $j\equiv k\pmod3$. Let
$\chi_3=2|\langle v_0,v_3\rangle|$ and $\chi_1=\|v_1\|^2$.
For $s=|u|\le1/5$ we have
\begin{equation}\label{eq:upper}
 \frac{\varphi_b(G_u)}{b\sqrt{1-s^2}}
 =\sum_{l=0}^2\left\|\sum_{j\equiv l\ (3)}u^jv_j\right\|^2
 \ge1-\chi_3s^3-\tfrac{13}4s^6+s^2(\sqrt{\chi_1}-.013)_+^2.
\end{equation}
For $l=0$ we expand about $v_0$ and discard the squared norm of
the remainder. For $l=1$ we use the reverse triangle inequality,
and we discard the term with $l=2$. The two error bounds follow from
$2\sqrt2/(1-s^3)<13/4$ and $\sqrt2s^3/(1-s^3)<.013$.

A joint estimate for $\chi_1$ and $\chi_3$ allows us to eliminate
the contribution of the first shell from both coefficients.

\begin{lemma}\label{lem:response}
If $0<\varepsilon\le1/4$ and $0<s=|u|\le1/5$, then
\begin{equation}\label{eq:response}
 \frac{\varphi_b(G_u)}{b\sqrt{1-s^2}}
 >1+s^2\left(2\varepsilon-\tfrac1{50}-\tfrac32s-\tfrac{13}4s^4\right).
\end{equation}
\end{lemma}
\begin{proof}
Let $t=\varepsilon$. We first prove that for $0\le\eta\le5/24$,
\begin{equation}\label{eq:response-aux}
 \chi_1-\eta \chi_3>\tfrac{25}{12} t-.015-\tfrac32\eta .
\end{equation}
Write $\ell=\pi/\sqrt3$, $x=\ell\delta$, $q=e^{-x}$,
$B=b/p_h$, $z=\varphi_b(H_3)$ and $v=\varphi_b(H_4)$.
By Proposition~\ref{prop:kernels}, $\delta B>M/p_h>1.46$.
Also $B$ is nonincreasing in $\delta$ by Corollary~\ref{cor:monotonicity}.
At $\delta=5/4$ the second row of \eqref{eq:trials} with
$Q=e^{-5\ell/4}\in(.1035,.1036)$ gives the uniform bound
\[
 B\ge b_{5/4,Q_h}\ge1+2\sqrt2 Q(1-Q^2)+2Q^4-17Q^7>1.288 .
\]
Put
\[
 g=x(x-2),\quad U=\eta x^3/3,\quad A=4x(2x-1),\quad D=3x(5x-2).
\]
Consider the coefficient of degree six in the second variable
of \eqref{eq:polarization} at $w=0$. Since $\mathcal C_3=\delta^3J_6/48$,
\[
 \delta^{-1}\mathcal C_0^*\mathcal C_3
 =\frac{p_h\delta^3}{48}\sum_{k\in L}q^{N(k)}\bar k^6 W_k,
 \qquad N(k)=|k/d|^2.
\]
Taking the endpoint state and using $d^2=2\ell$ gives
\[
 B\eta \chi_3=U\left|\sum_{k\in L\setminus\{0\}}q^{N(k)}
                  (\bar k/d)^6\varphi_b(W_k)\right|.
\]
On the shells of norms $1,3,4$, the values of $(\bar k/d)^6$ are $1,-27,64$, respectively.
Eliminating the first shell here and in \eqref{eq:first-coefficient}
by $B-1=\sum_{N\ge1}q^N\varphi_b(H_N)$ gives
\[
\begin{aligned}
 B(\chi_1-\tfrac12-\eta \chi_3)
 &\ge g(B-1)+Aq^3z+Dq^4v\\
 &\quad-U|B-1-28q^3z+63q^4v|-E/\delta .
\end{aligned}
\]
For $N\ge7$ we have $0<(Nx)(Nx-2)-g<N^2x^2$.
By Lemma~\ref{lem:counts}, the error from these shells, multiplied
by $\delta$, is bounded in absolute value by
\[
 2\delta\sum_{N\ge7}Nq^N\{N^2x^2+(N^3+1)U\}
 < E:=(.01+.044\eta)e^{-8t}.
\]
Indeed the ratio of each summand to its value at $t=0$ is at
most $\delta^4e^{-7\ell t}\le e^{-8t}$. At $\delta=1$ successive
ratios in the two sums are below $.25$ and $.28$, respectively.
With $q_h^7<.00000307$, $\ell^2<3.30$ and $\ell^3<5.97$, the two
coefficients are bounded above by
\[
 \frac{14(.00000307)\cdot49(3.30)}{.75}<.01,\qquad
 \frac{14(.00000307)\cdot344(5.97)}{3(.72)}<.044 .
\]

Since $1.81<x<2.27$, we have $A>28U$ and $D>63U$.
Thus the lower bound increases with $z$ and $v$ for either sign
inside the absolute value. By Lemma~\ref{lem:triangle}
at fluxes $3\delta,4\delta$, we may put $z=-Z$, $v=-V$, where
\[
 Z=3\sec(\pi/3-\pi t),\qquad V=3\sec(4\pi t/3).
\]
Now $B-1+28q^3Z-63q^4V>0$ since $B>1$, $Z\ge3$, $V\le6$ and $q<1/6$.
Let
\[
 P=g-U,\quad C=.515-\tfrac{25}{12}t+\tfrac32\eta,\quad
 A_+=A+28U,\quad D_-=D-63U.
\]
The sum $C+P$ is positive. Indeed, it decreases in $\eta$,
and at $\eta=5/24$ its value and derivative at $t=0$ exceed
$.075$ and $-.40$, respectively. Its second derivative
$2\ell^2(1-\eta x)$ exceeds $3.4$, so
$C+P>.075-.40t+1.7t^2>0$.

For $m_0=1.46$, $m_1=1.288\delta$ put
\[
 L_i=m_i(C+P)-\delta P,\qquad
 R=\delta(A_+Zq^3+D_-Vq^4)+E .
\]
Since $\delta B>\max\{m_0,m_1\}$, it suffices to prove
$\max\{L_0,L_1\}>R$. Both $L_i$ are concave in $t$. In fact
$0<P''<6.6$ and $1.68<P'<4.61$, so
\[
 L_0''<.46(6.6)-2(1.68)<0,\qquad
 L_1''<-1.288(25/6)+.288\{2(4.61)+1.25(6.6)\}<0.
\]
To see that $R$ is log-convex, write each of its first two terms as a
constant multiple of $x^2f(x)e^{-nx}\sec(ax+b')$. The corresponding pairs $(f,a^2)$ are
\[
 (8x-4+28\eta x^2/3,3),\qquad (15x-6-21\eta x^2,16/3).
\]
In both cases $f>5$ and $|f'|<f$ on $[1.81,2.27]$, as one sees
by setting $\eta=0,5/24$ in these quadratic inequalities.
The logarithmic second derivative is thus bounded below by
$a^2-2/x^2-1+\min(0,f'')/5>0$.

Since $C+P>0$, the maximum in the table is attained by $L_0$
at $t=0$ and by $L_1$ at $t=1/4$. The entries are affine in
$\eta$, so it suffices to check them at $0$ and $5/24$.
\[
\begin{array}{c|ccc|ccc}
 t &x&q<& (Z,V)\le & \max L_i> & A_+Zq^3< &D_-Vq^4<\\ \hline
 0 &(1.81378,1.81381)&.16304&(6,3)&.595+1.26\eta&.498+1.46\eta&.082-.26\eta\\
 1/4 &(2.267,2.268)&.104&(3.11,6)&.208+\eta&.113+.39\eta&.045-.17\eta
\end{array}
\]
For $x_-<x<x_+$ use
$L_i\ge m_iC+(m_i-\delta)\{x_-(x_--2)-\eta x_+^3/3\}$.
For the last column, if $Vq^4\le B_0$, use
$D_-Vq^4\le\{3x_+(5x_+-2)-21\eta x_-^3\}B_0$.
Thus $R(0)<r_0=.59+1.244\eta$ and
$R(1/4)<r_1=.20+.30\eta$. At the midpoint $t=1/8$ we have
$2.04<x<2.05$, $1.449\le m_i\le1.46$,
$C>.254+1.5\eta$ and $P>.081-2.88\eta$. In particular,
\[
 L_i(1/8)=m_i C+(m_i-9/8)P
 >1.449(.254+1.5\eta)+.324(.081)-.335(2.88)\eta .
\]
Hence
\[
 R(1/8)\le\sqrt{r_0r_1}\le r_0/4+r_1
 <.35+.62\eta<.39+1.20\eta<L_i(1/8).
\]
Using the concavity of $L_0-R$ on the first half of the interval
and of $L_1-R$ on the second proves \eqref{eq:response-aux}.

Finally $(\sqrt y-.013)_+^2\ge(24/25)y-24(.013)^2$ for $y\ge0$
by completing the square. Taking $\eta=25s/24$ in \eqref{eq:response-aux}
gives $(\sqrt{\chi_1}-.013)_+^2-s\chi_3>2\varepsilon-.02-1.5s$.
Now apply \eqref{eq:upper}.
\end{proof}

\subsection{The span of the lattice kernels}
\label{subsec:kernels}

Let $e_n=z^n/\sqrt{n!\varepsilon^n}$ in $\mathcal F_\varepsilon$.
We omit the superscript on $D_\lambda^{(\varepsilon)}$ and, after
rescaling to $\mathcal F_1$, on $D_\lambda^{(1)}$.
For finitely supported $\xi$ on $L$ define
$C_f\xi=\sum_{\lambda\in L}\xi_\lambda D_\lambda f$.
Write $C_n=C_{e_n}$, reserving $\mathcal C_j$ for the Taylor
coefficients of $\mathcal K_u$.
Let $\Gamma=C_0^*C_0$ and let $\Pi$ project orthogonally onto the
closed span of the kernels $D_\lambda e_0$, $\lambda\in L$. By the
reproducing property, $Q=I-\Pi$ projects onto the functions vanishing
on $L$.
The next lemma shows that $\Gamma$ is invertible for
$0<\varepsilon\le1/4$, so $\Pi=C_0\Gamma^{-1}C_0^*$.

We write $C_{n,t}$ for the analogous synthesis operator in
$\mathcal F_t$, using the normalized monomials and displacements
of that space.

\begin{lemma}\label{lem:synthesis}
For $0<t\le1/4$ we have
\[
 \|C_{n,t}\|\le\sqrt2\left(1+2\sqrt{(n+1)/14.5}\right).
\]
In particular $\|C_{12,t}\|<4.1$ and $\|C_{n,t}\|\le p/3$
when $p\ge13$ and $n\le p+1$. For $t=\varepsilon\le1/4$ we have
\[
 \|\Gamma-I\|<.0043,\qquad \|\Gamma^{-1}\|<1.005,\qquad
 \|C_2\|^2<1.34,\quad \|C_6\|<1.9,\quad \|C_8\|<3.
\]
For the same range of $\varepsilon$ we have $\|C_{5,\omega}\|<1.6$,
where $\omega=\varepsilon/\delta\le1/5$.
\end{lemma}
\begin{proof}
We estimate the adjoint of $C_{n,t}$. Put $m=n+1$ and translate
each disk of radius $\sqrt{mt}$ centered on $L$ to the origin by a
Fock displacement. In Parseval's formula on the disk the term of
degree $n$ contributes the fraction
\[
 \frac1{n!}\int_0^m s^ne^{-s}\,ds
 =e^{-m}\sum_{k=m}^\infty\frac{m^k}{k!}\ge\tfrac12
\]
of the squared modulus of the corresponding coefficient.
Indeed, the term at $m+j$ dominates
that at $m-1-j$ by pairing the factors $m+i$ and $m-i$,
$1\le i\le j<m$. Packing disjoint disks of radius $d/2$ shows
that the multiplicity is at most $(1+2\sqrt{mt}/d)^2$. Sum over
the disks and use $d^2/t>14.5$ to get the first estimate.

Reading off the coefficient of $z^n$ in the displaced monomial gives
the Gram entries up to a phase independent of $n$. They are
\[
 e^{-X/2}L_n(X),\qquad L_n(X)=\sum_{j=0}^n(-1)^j\binom nj X^j/j!,
 \qquad X=|\lambda|^2/t
\]
for the difference $\lambda$ of the centers
(cf.\ \cite[arXiv version, Section~3.6, p.~28]{ref:BauerFR}).
If $T=d^2/t\ge a\ge14.5$ and $n\le8$, the absolute row sum over
shells of norm $N\ge3$ is bounded by
\[
 \frac{6(3a)^n w^3}{n!\{1-(4/3)^{n+1}w\}},\qquad w=e^{-a/2}.
\]
Indeed $|L_n(X)|\le X^n/n!$ for $X\ge43.5$, since in descending
order the first absolute ratio is below two and the remaining
ratios are below one. Use the decrease of $e^{-X/2}X^n$,
$r_N\le2N$ and the geometric series.
At $a=14.5$ we have $w<1/1400$ by
$e^{a/6}>(2.718)^2(1.5165)>11.2$. The four tail bounds for
$n=0,2,6,8$ are respectively
$3\cdot10^{-9},3\cdot10^{-6},.021,.71$.
Schur's test gives the stated estimates for $\Gamma$ and $C_2$,
since $e^{-X/2}L_2(X)$ decreases for $X\ge14.5$.
Note also that $\|\Gamma^{-1}C_0^*\|^2=\|\Gamma^{-1}\|$.
Unitarity gives $\|C_8\|^2<7+.71$.

For $L_6$ we record the bounds
\[
 -184<L_6(14.5+v)<-180+600(e^{v/2}-1),\qquad v\ge0 .
\]
Indeed $-184<L_6(14.5)<-180$ and $2^j L_6^{(j)}(14.5)$,
$j=1,\ldots,6$, are positive and less than or equal to
$42,381,599,530,272,64$, respectively.
Hence $\|C_6\|^2<1+6(600/1400)+.021<1.9^2$.
Finally $d^2/\omega>18$ and the numbers
$-2^jL_5^{(j)}(18)$ are $2065.4,1918,1328,656,208,32$.
Thus $|e^{-X/2}L_5(X)|<2066/8000$ for $X\ge18$.
The tail at $a=18$ is less than $.00005$, so
$\|C_{5,\omega}\|^2<1+6(2066/8000)+.00005<1.6^2$.
\end{proof}

\begin{proposition}
\label{prop:complement}
For $G=G_{\delta,h}$ and $0<\varepsilon\le1/3$ we have
$QGQ\ge(7/4)\varepsilon\delta^{-3}Q$, where $Q$ projects onto
the functions vanishing on $L$.
\end{proposition}
\begin{proof}
On the Voronoi cell of the origin we have $|z|^2\le d^2/3<5/4$.
Extending $\sigma(z)/z$ by $1$ at zero, we get by
Cauchy--Schwarz and \eqref{eq:sigma-norm}
\[
 \left|\sigma(z)/z-1-c_7z^6\right|^2
 \le S_{4/5}\sum_{j\ge13}\frac{(5/4)^{2j-1}}{j!}
 <\frac{91}{80}\frac87\frac{(5/4)^{25}}{13!}<10^{-6},
\]
since successive ratios are below $1/8$.
Thus $|\sigma(z)/z-1|<.001+.021|z|^6$, which is less than $.02$
on $|z|\le d/2$ and $.05$ on the cell. Writing $t=|z|^2$ gives
$P_h(z)\ge(24/25)te^{-t}$ on the disk and $P_h(z)\ge(9/10)te^{-t}$
on the cell. Outside the disjoint translates of the disk, periodicity
reduces the estimate to $9/10\le t\le5/4$. Here $te^{-t}>1/3$
by checking the endpoints, so $P_h>3/10>(7/4)\varepsilon/\delta^3$.

Now take $f$ in the range of $Q$. On each disk, translation to
the origin by a Fock displacement gives a function vanishing at zero.
Thus only degrees $n\ge1$ occur. Put $A=d^2/4\in(9/10,11/12)$. On $[0,A]$ the mean of
$te^{-t}$ with respect to $t^ne^{-t/\varepsilon}\,dt$ increases
with $n$, since $te^{-t}$ is increasing there and thus has
nonnegative covariance with $t$.
Let $u=A/\varepsilon\ge27/10$ and $F_j(x)=1-e^{-x}P_j(x)$.
For $n=1$ the mean is $2\varepsilon\delta^{-3}F_2(u+A)/F_1(u)$.
Since $F_2$ increases, to prove $F_2(u+A)/F_1(u)>11/12$
it suffices to show
\[
 H(u)=e^u/12+(11/12)(1+u)-(20/49)P_2(u+9/10)>0.
\]
Indeed $e^{9/10}>P_4(9/10)>49/20$ gives $e^{27/10}>(49/20)^3>147/10$.
Thus $H(27/10)>277/2940$, $H'(27/10)>1553/5880$ and $H''>0$
thereafter. Apply Parseval's identity on circles and sum over the
disks, using $2(24/25)(11/12)>7/4$.
\end{proof}

\subsection{Matrix entries of the operator and its first variation}
\label{subsec:columns}

Fix $0<\varepsilon=\delta-1\le1/4$. To estimate the lower endpoint
we need the action of $G$ and its first variation on $e_0$ and $e_2$.
Let $u=-e^{-i\theta}s$ with $s=\tanh(r/2)$. By
\eqref{eq:factorization} and \eqref{eq:covariance}
the derivative $A=\partial_r G_u|_{r=0}$ satisfies
\[
 A=A_++A_-,\qquad A_-=A_+^*,\qquad
 A_+=-\frac{e^{i\theta}}{2\delta}\mathcal C_1^*\mathcal C_0,
 \qquad \mathcal U_\varepsilon A_\pm \mathcal U_\varepsilon^*
       =e^{\mp2\pi i/3}A_\pm .
\]
By Proposition~\ref{prop:representation}, $G_u$ commutes with
the lattice displacements. So do $A$ and its rotation components
$A_\pm$, obtained by averaging against the rotation characters.
Thus the column formulas below also apply to the synthesis
operators of Section~\ref{subsec:kernels}. We take adjoints and
form products on the original spaces before applying the invariant
extensions of Lemma~\ref{lem:states}.

For $G_{pj}=\operatorname{Toep}_\varepsilon
(c_p\bar c_j z^p\bar z^j e^{-|z|^2})$, angular integration gives
$[e_m]G_{pj}e_n=0$ unless $m=n+p-j$. Radial integration with weight
$e^{-\delta|z|^2/\varepsilon}$ gives
\begin{equation}\label{eq:entries}
 [e_m]G_{pj}e_n=c_p\overline{c_j}
 \frac{(p+n)!\varepsilon^{(p+j)/2}}
      {\delta^{p+n+1}\sqrt{n!m!}}\qquad(m=n+p-j\ge0).
\end{equation}
For $\tau=4/5$, \eqref{eq:sigma-norm} and Cauchy--Schwarz give
$\sum_p|c_p|\,|z|^p\le(\tau+S_\tau)^{1/2}e^{|z|^2/(2\tau)}$.
For each fixed order of differentiation, Cauchy's estimate on a circle
of radius $(1+|z|)^{-1}$ introduces at most a polynomial factor in
$|z|$. Since $\delta/\varepsilon>1/\tau$, we may integrate term by
term, also for matrix entries involving derivatives of $\sigma$. Norm convergence
of the columns follows from the weighted estimates below.

Put $t_{\rm match}=\varepsilon(2-\varepsilon)/(2\sqrt2\delta^3)$,
$\mu_2=\langle e_2,Ge_2\rangle$ and
$q_*=t_{\rm match}-\langle e_2,e^{-i\theta}A_+e_0\rangle$.
For $p\ge j$ let $n=p-j$ and set
\[
 \gamma_{pj}=c_p\bar c_j\frac{p!\varepsilon^{(p+j)/2}}
                       {\delta^{p+1}\sqrt{n!}},\qquad
 D_j(m)=j(j-1)-2jm\varepsilon+m(m-1)\varepsilon^2 .
\]
\begin{lemma}\label{lem:columns}
For each pair $(p,j)$ the coefficient of the indicated normalized
monomial is $\gamma_{pj}$ times the multiplier in its row.
\[
\begin{array}{c|c|c}
 \text{column}&\text{degree}&\text{multiplier}\\\hline
 Ge_0&n&1\\
 Ge_2&n+2&(p+1)(p+2)/(\delta^2\sqrt{2(n+1)(n+2)})\\
 e^{-i\theta}A_+e_0&n+2&-D_j(n+2)/(4\varepsilon\delta\sqrt{(n+1)(n+2)})\\
 e^{i\theta}A_-e_2&n&-D_p(2)/(4\sqrt2\varepsilon\delta)
\end{array}
\]
Moreover, if $\zeta_0=a_0/(4/25)$, then
\[
 0\le\mu_2-3\varepsilon/\delta^4<.0006\zeta_0^5,\qquad
 0\le q_*/t_{\rm match}<.006 .
\]
\end{lemma}
\begin{proof}
The first two rows follow from \eqref{eq:entries}.
By Proposition~\ref{prop:factorization}, the term in
$\mathcal C_1z^m$ corresponding to $c_j$ is
$c_jD_j(m)z^{m+j-2}/(2\delta)$, with value zero when $m+j<2$.
For the last two rows multiply
$\langle\mathcal C_1 e_{n+2},\mathcal C_0 e_0\rangle$ and
$\langle\mathcal C_0 e_n,\mathcal C_1e_2\rangle$, respectively,
by $-1/(2\delta)$. In each of the four rows a pair with $p<j$
would give a negative degree, since then $j-p\ge6$.

Taking $p=j$ gives
\[
 \mu_2=\sum_j|c_j|^2\frac{(j+2)!\varepsilon^j}{2\delta^{j+3}},\qquad
 \frac{q_*}{t_{\rm match}}=\sum_{j\ge7}|c_j|^2j!
 \frac{\varepsilon^{j-2}D_j(2)}{2\delta^{j-1}(2-\varepsilon)} .
\]
For $j\ge7$ the first summand divided by $\zeta_0^5$ has
logarithmic derivative $(j-5+2\varepsilon)/(\varepsilon\delta)>0$.
The second summand also increases with $\varepsilon$, since
$D_j(2)\ge j(j-2)$ and $D_j'(2)/D_j(2)\ge-4/(j-2)$,
where the prime denotes differentiation in $\varepsilon$.

At $E=1/4$, $D=1+E$, the terms with $j=7$ are below $.00051,.0055$,
respectively, since $7!|c_7|^2<2.13$ and $D_7(2)=35+1/8$ there.
By the bound on $S_{4/5}$, the two tails starting at $j=13$ are
at most
\[
 \frac{91}{80}\,4^{-13}
 \left(\frac{105}{D^3},\ \frac{13^2D}{2E^2(2-E)}\right)
 <(10^{-6},.000017),
\]
since $E/((4/5)D)=1/4$ and the quadratic weights times $4^{-j}$ decrease.
\end{proof}

\subsection{The off-diagonal terms}

For $p>j$ the formula
\begin{equation}\label{eq:density-power}
 |\gamma_{pj}|=\frac{|c_pc_j|p!}{\sqrt{(p-j)!}}\,
       a_0^{(p+1)/2}\varepsilon^{(j-1)/2}
\end{equation}
shows that for $p\ge13$ each $|\gamma_{pj}|/a_0^7$ is nondecreasing
with $\varepsilon$. We need only one estimate for these terms.

\begin{lemma}\label{lem:columns-remainder}
Write $x=a_0$ and $\rho=10^{-6}(x/.16)^7$.
For $0\le k\le3$ we have
\[
 |\gamma_{13,1}|<8.5\rho,\quad |\gamma_{13,7}|<2.25\rho,\qquad
 \sum_{p\ge19,\,j<p}p^k|\gamma_{pj}|<2.26\cdot19^k\rho .
\]
\end{lemma}
\begin{proof}
It suffices to take $\varepsilon=1/4$. The two terms with $p=13$
follow directly from $|c_{13}|<1/90000$ and $|c_7|<.02054$.
For $\tau=15/16$ put $d_j=|c_j|\sqrt{j!\tau^j}$,
$u=.16/\tau$ and $v=.25/\tau$. By \eqref{eq:sigma-norm}
and Cauchy--Schwarz,
\[
 \sum_{j<p}|\gamma_{pj}|=\frac45 d_p\sum_{j<p}d_j
       \sqrt{\binom pj u^p v^j}
 \le\frac45\sqrt{5.3\cdot6.2}\,\{u(1+v)\}^{p/2}.
\]
At $p=19$ this is less than $2.2\cdot10^{-6}$. Since only
$p\equiv1\pmod6$ occurs, successive bounds after multiplication by
$p^k$ have ratio at most $(25/19)^3\{u(1+v)\}^3<.024$.
This gives the last estimate.
\end{proof}

\section{The lower spectral endpoint}
\label{sec:lower}
\subsection{Compression to the span of the lattice kernels}

In this section $0<\varepsilon\le1/4$. Put $x=a_0=\varepsilon/\delta^2$,
$h_0=\langle e_0,Ge_0\rangle$ and $L_0=\Gamma^{-1}C_0^*$.
Recall that $\Pi=C_0L_0$ and $Q=I-\Pi$. Since the degrees in
$\sigma$ are congruent to $1$ modulo $6$, the first possible term
in $(G-h_0)e_0$ is a multiple of $e_6$. The leading contribution
to this coefficient comes from $(p,j)=(7,1)$ in Lemma~\ref{lem:columns}.
By \eqref{eq:entries} and $c_1=1$,
\[
 \gamma_{71}=\frac{7!}{\sqrt{6!}}\,c_7x^4
             =7\sqrt{720}\,c_7x^4 .
\]
Write $D=-7\sqrt{720}\,c_7$ and $u_6=Dx^4=-\gamma_{71}$.
Lemma~\ref{lem:mean} gives $3.75<7\sqrt{720}/50<D<3.86$.

We shall see that $\|QG\Pi\|=O(x^4)$ and
$Q(G-h_0)Q\ge .399xQ$. Completing the square therefore gives an
error of order $x^8/x=x^7$. To estimate this error together with
the compression to $\Ran\Pi$, we combine the first-shell entries
of $C_0^*C_6$ and $C_6^*C_6$ before taking absolute values.

\begin{theorem}\label{thm:lower}
For $0<\varepsilon\le1/4$ we have
\begin{equation}\label{eq:lower}
 0\le h_0-a<500x^7,\qquad .991x<a<1.001x .
\end{equation}
\end{theorem}
\begin{proof}
Let $T=d^2/\varepsilon>14.5$. We claim that
\begin{equation}\label{eq:gram6}
 D x^{-3}\Re(C_0^*C_6)+39 C_6^*C_6\le474I .
\end{equation}
Here $\Re$ denotes the Hermitian part. For a displacement $\lambda$
with $|\lambda|^2=Nd^2$, the entries of $C_0^*C_6$ and $C_6^*C_6$
in row $0$ and column $\lambda$ are
\[
 \langle e_0,D_\lambda e_6\rangle
 =e^{-NT/2}(-\lambda/\sqrt\varepsilon)^6/\sqrt{720},
 \qquad \langle e_6,D_\lambda e_6\rangle=e^{-NT/2}L_6(NT).
\]
By \eqref{eq:weyl}, passing to row $\mu$ and column $\mu+\lambda$
multiplies both entries by $e^{i\Im(\mu\bar\lambda)/\varepsilon}$.
On the first shell $\lambda^6=d^6$, so the six corresponding
entries on the left of \eqref{eq:gram6} have the same modulus
\[
 e^{-T/2}\left|\frac{DT^3}{x^3\sqrt{720}}+39L_6(T)\right|<72 .
\]
Indeed, write $T=14.5+v$. Since $T^3/x^3=(T+d^2)^6/d^6$ decreases
in $d^2<T$ at fixed $T$ and $d^2>29/8$,
\[
 \frac{DT^3}{x^3\sqrt{720}}
 <107300(1+v/18)^6\le107300\{1+\tfrac23(e^{v/2}-1)\}.
\]
The bounds for $L_6$ in the proof of Lemma~\ref{lem:synthesis}
now give $|DT^3/(x^3\sqrt{720})+39L_6(T)|\le100800e^{v/2}$.
The claim for the first shell follows from $e^{-14.5/2}<1/1400$.

For $N\ge3$, $T^3x^{-3}e^{-NT/2}$ decreases with $T$.
Using $d^2\ge29/8$ and $w_0=1/1400$, we bound the absolute row
sum of $x^{-3}C_0^*C_6$ over these shells by
\[
 \frac{(14.5/.16)^3}{\sqrt{720}}\,
 \frac{162w_0^3}{1-(4/3)^4w_0}<.01 .
\]
For $C_6^*C_6$ the corresponding bound is $.021$ by the proof
of Lemma~\ref{lem:synthesis}. Adding the diagonal gives
$39+6(72)+3.86(.01)+39(.021)<474$, proving \eqref{eq:gram6}.

The terms with $p=j$ in $Ge_0$ are nonnegative multiples of $e_0$ and give
$1\le h_0/x\le1+(91/80)(4/5)^{-7}(\varepsilon/\delta)^6<1.001$.
Since $G$ commutes with the lattice displacements, the first row of
Lemma~\ref{lem:columns} gives
\[
 x^{-4}(G-h_0)C_0=-DC_6+R,\qquad
 R=x^{-4}\sum_{p\ge13,\,j<p}\gamma_{pj} C_{p-j}.
\]
By Lemmas~\ref{lem:synthesis} and~\ref{lem:columns-remainder},
\[
 \frac{\|R\|}{x^3}\le
 \frac{10^{-6}}{(.16)^7}\left(4.1(8.5)+1.9(2.25)+\frac{19}3(2.26)\right)
 <20 .
\]
Thus $\|R\|<.082$ and $\|C_0^*R\|<20.1x^3$.
Since $L_0L_0^*=\Gamma^{-1}$, we have $\|L_0\|^2<1.005$.
Using $C_0L_0=\Pi$ and $L_0=L_0\Pi$, we obtain
\begin{equation}\label{eq:offdiag}
 \begin{aligned}
 \|QG\Pi\|&<(3.86\cdot1.9+.082)1.005x^4<7.46x^4,\\
 \Pi(G-h_0)\Pi&\ge-u_6L_0^*\Re(C_0^*C_6)L_0-20.3x^7\Pi .
 \end{aligned}
\end{equation}

By Proposition~\ref{prop:complement} and $\delta\le5/4$,
\[
 Q(G-h_0)Q\ge\left(\frac7{4\delta}-1.001\right)xQ
             \ge(1.4-1.001)xQ=.399xQ .
\]
For a unit vector $v=C_0\xi+y$ with $Qy=y$, complete the square
in $y$ to get
\[
 \frac{\langle v,(h_0-G)v\rangle}{x^7}
 \le D x^{-3}\Re\langle C_0\xi,C_6\xi\rangle
 +20.1\|\xi\|^2+\frac{\|-DC_6\xi+R\xi\|^2}{.399}.
\]
The inequality $(a+b)^2\le1.04a^2+26b^2$ bounds the last term by
$39\|C_6\xi\|^2+.8\|\xi\|^2$, since
$1.04(3.86)^2<39(.399)$ and $26(.082)^2<.8(.399)$.
Using \eqref{eq:gram6} and $\xi=L_0v$, we obtain
\[
 \frac{h_0-a}{x^7}
 \le(474+20.1+.8)\|L_0\|^2<494.9(1.005)<500 .
\]
The bounds for $a$ now follow from $500(.16)^6<.009$.
\end{proof}

\subsection{The first Taylor coefficient on the span of the kernels}

\begin{lemma}\label{lem:restriction}
For $0<\varepsilon\le1/4$ let $P_1=\mathcal C_1/\sqrt\delta$.
Then
\[
 \|P_1\Pi\|<.253\sqrt{a_0},\qquad \|P_1\|<.847 .
\]
\end{lemma}
\begin{proof}
For $\lambda\in L$, \eqref{eq:periodicity} gives
$J(w)D_\lambda^{(\varepsilon)}=\chi(\lambda)D_\lambda^{(\omega)}J(w)$.
Thus $\mathcal C_1 C_0$ synthesizes the translates of
$\sigma''/(2\delta)$ in $\mathcal F_\omega$ with signs $\chi(\lambda)$.

Let $\mathscr D_n$ denote the synthesis operator for the signed
translates of the normalized monomial of degree $n$ in $\mathcal F_\omega$.
The signs do not affect its norm, so $\|\mathscr D_n\|=\|C_{n,\omega}\|$.
Thus $\|\mathscr D_5\|<1.6$ and $\|\mathscr D_n\|\le\sqrt{2(n+1)}$
for $n\ge11$ by Lemma~\ref{lem:synthesis}.

In $\sigma''/(2\delta\sqrt\omega)$ the coefficient of the
normalized monomial of degree $p-2$ has modulus
\[
 l_p=|c_p|\frac{\sqrt{p!\,p(p-1)}}{2\delta}\,\omega^{(p-3)/2}.
\]
The factor multiplying $|c_p|$ increases with $\varepsilon$ for
$p\ge7$, since its logarithmic derivative is
$(p-3-2\varepsilon)/(2\varepsilon\delta)$.
It suffices to take $\varepsilon=1/4$. Then $\omega=1/5$ and
the bounds for $c_7,c_{13}$ give $l_7<.1513$ and
$\sqrt{24}\,l_{13}<.0069$. By Cauchy--Schwarz and $S_{4/5}<91/80$,
\[
 \left(\sum_{p\ge19}l_p\|\mathscr D_{p-2}\|\right)^2
 \le \frac{91}{160\delta^2}
 \frac{19\cdot18^2(5/4)^{19}\omega^{16}}{1-.001}<(.0011)^2 ,
\]
since the ratio for a step of six is at most $(25/18)^3/4^6$.
Recalling $\delta a_0=\omega$, we conclude that
\[
 \frac{\|P_1\Pi\|}{\sqrt{a_0}}
 \le\frac{\|\mathcal C_1 C_0\|\|\Gamma^{-1/2}\|}{\sqrt\omega}
 <1.005(1.6\cdot.1513+.0069+.0011)<.253 .
\]
For the second inequality, \eqref{eq:cauchy} with $j=1$ gives
$\|P_1\|\le e\sqrt M/2<(87/64)\sqrt{31/80}<.847$.
\end{proof}

\subsection{Perturbation of the endpoint state}
\label{subsec:perturbation}

Let $u=-e^{-i\theta}s$. By the rotation law in
Section~\ref{subsec:columns}, the degrees in $A_+e_0$ and $A_-e_0$
are congruent to $2$ and $4$ modulo $6$, respectively.
Consider $v_s=e_0-tse^{i\theta}e_2$ with $t$ real. Since
$\partial_sG_u|_{s=0}=2A$, the terms involving $t$ in the
coefficient of $s^2$ in the unnormalized form
$x^{-1}\langle v_s,G_uv_s\rangle$ are
\[
 \frac{\mu_2}{x}t^2-4\frac{t_{\rm match}-q_*}{x}t
 \ \longrightarrow\ 3t^2-2\sqrt2\,t\qquad(\varepsilon\downarrow0).
\]
The limit follows from the diagonal sums in the proof of
Lemma~\ref{lem:columns}. The limiting quadratic has its minimum
at $t=2/(3\sqrt2)$. We use this value at every lattice point.
In \eqref{eq:trial} take $S=G_u$ and put
\[
 X=-\frac{2e^{i\theta}}{3\sqrt2}C_2L_0,\qquad F_s=I+sX .
\]
Since $L_0C_0=I$, we have $F_sD_\lambda e_0=D_\lambda v_s$
for this choice of $t$ and every $\lambda\in L$.
Also $\|X\|^2<(2/9)(67/50)(201/200)<(5/9)^2$,
so $F_s$ is invertible for $0\le s<1$. Since rotation permutes
the centers and multiplies $e_2$ by $e^{-2\pi i/3}$, we have
$\mathcal U_\varepsilon X \mathcal U_\varepsilon^*=e^{-2\pi i/3}X$.
Thus $N_s=\varphi_a(F_s^*F_s)=1+s^2\varphi_a(X^*X)$ by rotation
invariance. The two trial values in \eqref{eq:trial} are
\begin{equation}\label{eq:perturbation}
 U=\frac ab\varphi_b(G_u),\qquad
 L_s=\frac{\varphi_a(F_s^*G_uF_s)}{N_s}.
\end{equation}

Put $E=G-aI$. We have $E\ge0$ and $\varphi_a(E)=0$.
By \eqref{eq:factorization} and \eqref{eq:covariance}, the
coefficient of $s^2$ in $L_s/\sqrt{1-s^2}$ is $-\varphi_a(H)$,
where $H$ is defined in the next lemma. Indeed, rotation
invariance leaves only $A_-X$ and $X^*A_+$ in
$\varphi_a(AX+X^*A)$. We retain the dependence of the bound
on $\varphi_a(X^*X)$ to control the remainder in the next subsection.

\begin{lemma}\label{lem:quadratic}
Let $P_1=\mathcal C_1/\sqrt\delta$ and put
\[
 H=-4\Re(X^*A_+)-X^*EX-P_1^*P_1 .
\]
Then
\begin{equation}\label{eq:quadratic}
 \varphi_a(H)>\frac{a_0}3\bigl(1+2\varphi_a(X^*X)\bigr).
\end{equation}
Moreover $\|P_1\|_{\varphi_a}<.18$.
\end{lemma}
\begin{proof}
Put
\[
 \mathcal J=e^{-i\theta}A_+C_0-\frac{EC_2}{6\sqrt2}.
\]
Using $C_0L_0=\Pi$ and $L_0=L_0\Pi$, we obtain
\begin{equation}\label{eq:cancellation}
 H+P_1^*P_1=
 \frac{4\sqrt2}{3}\Re(L_0^*C_2^*\mathcal J L_0)
 -4\Re(QA_-X).
\end{equation}
The first term on the right acts on $\Ran\Pi$. To estimate the
second, we compare $QA_-X$ with $QE\Pi=QG\Pi$.
Since $QC_0=0$, the terms with $p=j$ vanish in both expansions.
By the last row of Lemma~\ref{lem:columns}, the coefficient of
$QC_{p-j}L_0$ for $p>j$ is $D_p(2)\gamma_{pj}/(12\varepsilon\delta)$
in $QA_-X$ and $\gamma_{pj}$ in $QG\Pi$. Thus the term with
$(p,j)=(7,1)$ cancels if we put $c_*=D_7(2)/(12\varepsilon\delta)$ and
\[
 R'=QA_-X-c_*QE\Pi=QR'\Pi .
\]
 
To estimate the terms with $p\ge13$ and $j<p$ in $R'$ and
$\mathcal J$, put $n=p-j$ and consider the sum
\[
 \mathcal M=\sum_{p\ge13,\ j<p}
 \frac{p^2|\gamma_{pj}|}{\varepsilon\delta x}
 \max\{\|C_n\|,\|C_{n+2}\|\}.
\]
Since $j\ge1$, Lemma~\ref{lem:synthesis} gives
$\max\{\|C_n\|,\|C_{n+2}\|\}\le p/3$. Also
$x^7/(\varepsilon\delta x)=\varepsilon^5/\delta^{13}$ increases
up to $\varepsilon=1/4$, where $\varepsilon\delta x=1/20$.
Lemma~\ref{lem:columns-remainder} therefore gives
\[
 \mathcal M\le\frac{20}{3}(13^3\cdot10.75+19^3\cdot2.26)10^{-6}<.262 .
\]
Since $0<D_p(2)-D_7(2)<p^2$ for $p\ge13$ and $\|L_0\|^2<1.005$,
it follows that
\[
 \|R'\|\le \mathcal M a_0\|L_0\|/12<.023a_0 .
\]

We next write $\mathcal J=h_2C_2+R$, where
$h_2=t_{\rm match}-q_*-(\mu_2-a)/(6\sqrt2)$.
By Lemma~\ref{lem:columns}, the term in $R$ corresponding to $(7,1)$ is
\[
 -\frac{1+5\varepsilon+7\varepsilon^2}{\sqrt{14}\,\delta^2}
 \gamma_{71} C_8 .
\]
The fraction increases with $\varepsilon$ and is less than $.46$
at $1/4$. Also $\|C_8\|<3$ by Lemma~\ref{lem:synthesis}.
For $p\ge13$ and $j<p$ we use
$|D_j(n+2)|\le(j+(n+2)\varepsilon)^2\le p^2$,
$(p+1)(p+2)\le5p^2/4$ and $\varepsilon/\delta\le1/5$.
Together with $|\gamma_{71}|\le3.86x^4$ and $x\le.16$, this gives
\[
 \frac{\|R\|}{x}\le 3(.46)(3.86)(.16)^3+
 \frac{(1+1/12)\mathcal M}{4\sqrt{56}}<.032 .
\]
By Theorem~\ref{thm:lower} and Lemma~\ref{lem:columns},
\[
 \frac{4\sqrt2 h_2}{3x}\ge
 \frac{2(.994)(2-\varepsilon)}{3\delta}
 -\frac29(3/\delta^2-1)
 -\frac29\bigl(.0006/.16+.01\bigr)>.72 .
\]
Indeed, the sum of the first two terms has derivative
$4(1/3-.497\delta)/\delta^3<0$.

We now use the endpoint state. Put $p^2=x\varphi_a(\Pi)$ and
$y^2=\varphi_a(Q)$, taking $p,y\ge0$. Since $E$ vanishes in
the state seminorm, the Cauchy--Schwarz inequality gives
\[
 \xi:=\varphi_a(\Pi E\Pi)=\varphi_a(QEQ)
 =-\varphi_a(\Re(QE\Pi)).
\]
By Proposition~\ref{prop:complement} and \eqref{eq:offdiag},
\[
 .399xy^2\le\xi\le7.46x^4\sqrt{\varphi_a(\Pi)}\,y,\qquad
 \xi\le140x^7\varphi_a(\Pi).
\]
Here $7.46^2/.399<140$, and $y\le(7.46/.399)x^3<.077$.

The first shell of $C_2^*C_2-\Gamma$ is that of $\Re(C_0^*C_6)$
multiplied by $\kappa=\sqrt{720}(T-4)/(2T^2)<.671$, where
$T=d^2/\varepsilon$. This follows from $L_2(T)-1=T(T-4)/2$.
On the remaining nonzero shells we have
$0\le L_2(NT)-1\le (NT)^2/2$ since $NT\ge43.5$. Thus the absolute row sum of
$C_2^*C_2-\Gamma-\kappa\Re(C_0^*C_6)$ is less than
\[
 3\cdot10^{-6}+.671(.01)x^3<.00004
\]
by the proofs of Lemma~\ref{lem:synthesis} and
Theorem~\ref{thm:lower}. As $h_0\ge a$, \eqref{eq:offdiag} gives
\[
 u_6\varphi_a(L_0^*\Re(C_0^*C_6)L_0)
 \ge-\xi-20.3x^7\varphi_a(\Pi).
\]
Hence, using $u_6>3.75x^4$ and $L_0^*\Gamma L_0=\Pi$,
\[
 \varphi_a(L_0^*C_2^*C_2 L_0)
 \ge\left(1-1.005(.00004)-\frac{.671(140+20.3)x^3}{3.75}\right)
       \varphi_a(\Pi)>.88\varphi_a(\Pi).
\]

In \eqref{eq:cancellation} the term $-4\Re(QA_-X)$ contributes
$4c_*\xi-4\varphi_a(\Re R')$, with $c_*x>35/(12\cdot1.25^3)>1.49$.
By Lemma~\ref{lem:restriction},
$\|P_1\|_{\varphi_a}\le.253p+.847y<.18$.
Now $4\sqrt2\|L_0\|^2\|C_2\|/3<2.20$ and
$|\varphi_a(R')|\le.023\sqrt{x}\,py$. Since
$X^*X=(2/9)L_0^*C_2^*C_2L_0$, we obtain
\[
\begin{aligned}
 \varphi_a(H)-\tfrac x3(1+2\varphi_a(X^*X))
 &\ge \bigl((.72-4/27)(.88)-2.20(.032)-1/3\bigr)p^2\\
 &\quad +(4\cdot1.49\cdot.399-x/3)y^2\\
 &\quad -4(.023)(.4)py-(.253p+.847y)^2\\
 &\ge .035p^2+1.60y^2-.466py>0 .
\end{aligned}
\]
The last quadratic form is positive definite since
$.466^2<4(.035)(1.60)$. This proves \eqref{eq:quadratic}.
\end{proof}

\subsection{The local comparison}

The error bound $500a_0^7$ in Theorem~\ref{thm:lower} and the
gain $a_0s^2$ have the same order when $s\asymp a_0^3$. We use the
perturbation up to $s=28a_0^3$. At this radius
$500a_0^7/(a_0s^2)=500/28^2<.638$, as needed in
Proposition~\ref{prop:annulus}, while $s\le28(.16)^3<.115$
and $s^2/a_0\le28^2(.16)^5<1/12$.

\begin{proposition}
\label{prop:local}
For $0<\varepsilon\le1/4$, $0<s\le28a_0^3$ and every $\theta$,
the trial values in \eqref{eq:perturbation} satisfy
\begin{equation}\label{eq:local}
 U-L_s>\tfrac1{25}a_0s^2\sqrt{1-s^2}.
\end{equation}
\end{proposition}
\begin{proof}
Write $V_j=(-e^{-i\theta})^j\mathcal C_j/\sqrt\delta$ and
$|Y|_a^2=\varphi_a(Y^*Y)$. For $j=2,3,4$ put
\[
 W_j=\sum_{m\ge0}s^{3m}V_{j+3m}.
\]
By \eqref{eq:covariance}, $V_jX$ and $V_k$ have the same rotation
character when $k\equiv j-1\pmod3$. Distinct characters are orthogonal
for the form $\varphi_a(Y^*Z)$. Grouping terms in
\eqref{eq:factorization} by character gives
\begin{equation}\label{eq:three-squares}
 \frac{N_sL_s}{\sqrt{1-s^2}}
 =|A+s^3P|_a^2+s^2|B+sR|_a^2+s^2|V_1+s^2Z|_a^2 ,
\end{equation}
where
\[
 \begin{gathered}
 A=V_0+s^2V_1X,\qquad B=V_0X,\\
 P=W_3+s^2W_4X,\quad R=W_2+s^2W_3X,\quad Z=W_2X+sW_4 .
 \end{gathered}
\]
The definition of $H$ gives the identity
\[
 |A|_a^2+s^2(|B|_a^2+|V_1|_a^2)
 =aN_s-s^2\varphi_a(H)+s^4|V_1X|_a^2.
\]
Since $|B|_a^2\ge a\varphi_a(X^*X)$, $\|V_1X\|<1$ and
$s^2<x/12$, \eqref{eq:quadratic} gives $|A|_a^2\le a$.

To bound $P$ and $R$ together, average $\delta^{-1}J(w)^*J(w)$
over $|w|^2=5\delta$. The term of degree $2j$ in $J$ contributes
$[5^j/(2j-1)!!]^2V_j^*V_j$, with equal weights at $j=2,3$.
Hence
\[
 \tfrac{625}9(V_2^*V_2+V_3^*V_3)\le Me^5I,\qquad
 |V_2|_a^2+|V_3|_a^2<.84 ,
\]
since $e^5<150$. By \eqref{eq:cauchy} and $s<.115$,
$\|V_j\|<.881$, $\|W_j\|<.9$ and $\|W_j-V_j\|<.0014$.
Since $\|X\|<5/9$, we have $\|Z\|<.61$ and
\[
 |P|_a^2+|R|_a^2
 \le\left(\sqrt{.84}+\sqrt2(.0014+s^2/2)\right)^2
 <\bigl(.917+1.415(.0014+.115^2/2)\bigr)^2<.862 .
\]

For $0<t<c=.56$, completing a square gives
\[
 |Y+tZ|_a^2\le|Y|_a^2+t\left(\frac{|Y|_a^2}{c-t}+c|Z|_a^2\right).
\]
Apply this to the first two squares in \eqref{eq:three-squares},
with $t=s^3,s$, respectively. Since $a<.161$ and
$|B|_a^2\le M\varphi_a(X^*X)$, the total increase is at most
\[
 s^3\left(.56(.862)+\frac{.161}{.558}+
               \frac{M}{.445}\varphi_a(X^*X)\right).
\]
The first two terms in parentheses sum to less than $.772$,
and $sM/.445<.63x$. The increase in the third square, together with $s^4|V_1X|_a^2$,
is at most
\[
 s^4\{(.85\cdot5/9)^2+.61(.36+.61s^2)\}<.45s^4,
\]
by $\|V_1\|<.85$ and $|V_1|_a<.18$ from
Lemmas~\ref{lem:restriction} and~\ref{lem:quadratic}, respectively.
Thus \eqref{eq:quadratic} yields
\[
 \frac{N_sL_s}{\sqrt{1-s^2}}
 < aN_s-\tfrac13xs^2+(.772+.45s)s^3 .
\]
Since $N_s<1.005$ and $.99<aN_s/x<1.007$, \eqref{eq:response}
gives
\[
 \frac{N_s}{xs^2}\left(\frac{U}{\sqrt{1-s^2}}-a\right)
 >1.98\varepsilon-.021-1.52s .
\]
Combining the two estimates gives
\[
 \frac{N_s(U-L_s)}{xs^2\sqrt{1-s^2}}
 >.312+1.98\varepsilon-28x^2(.772+.45s+1.52x)
 >.312-1.08\varepsilon\ge.042>.04N_s .
\]
Here $x^2/\varepsilon=\varepsilon/(1+\varepsilon)^4\le.1024$
and $28(.1024)(.772+.45(.115)+1.52(.16))<3.060$.
\end{proof}

\section{The comparison at low densities}
\label{sec:low}

We now estimate the lower endpoint by the Rayleigh quotient of
the kernel at zero. On the annulus we use its heat expansion,
and on the exterior region we use its Fourier series.

\subsection{The kernel at zero on the annulus}

Here $u=se^{i\phi}$, $\omega=\varepsilon/\delta$, and $w,V,T$
are as in Proposition~\ref{prop:gaussian}.
By Theorem~\ref{thm:lower},
$0\le R_\varepsilon(0)-a<500a_0^7$ for $0<\varepsilon\le1/4$.
For $s\ge28a_0^3$ this error is less than $(500/784)a_0s^2$.

\begin{lemma}
For $0<\varepsilon\le1/4$ and $s\le1/5$,
\[
 \frac{\|\mathcal H_T\sigma\|_V^2}{V}
 \le\frac{\|\sigma\|_\omega^2}{\omega}+210c_7\operatorname{Re}(T^3)+s^2 E(\omega),
\]
where $E$ is an even power series with nonnegative coefficients and
$E(\omega)\le.013+2.4\omega^2$ for $0\le\omega\le1/5$.
\end{lemma}
\begin{proof}
Let $t=1/5$, $H_j=|c_j|\mathcal H_tz^j$, $H=\sum_{j\ge7}H_j$.
By Lemma~\ref{lem:heat}, we may put
\[
 E(\omega)=25\left(\frac{\|H\|_\omega^2}\omega+2[z](H-H_7)\right).
\]
This is a power series in $\omega^2$ with nonnegative coefficients.
If $c_jz^j$ and $c_kz^k$ both contribute to degree $n$ after
applying $\mathcal H_T$, their product in the squared norm has
total degree $(j+k)/2-n$ in $T,\bar T$. The constant terms sum to
$\|\sigma\|_V^2/V\le\|\sigma\|_\omega^2/\omega$.
There is no term of degree one since $j,k\equiv1\pmod6$.
The pairs $(1,7)$ and $(7,1)$ give $210c_7\Re(T^3)$.
Since $|T|\le s$ and $V\le\omega$, every other nonconstant term
is bounded in absolute value by
$(s/t)^2$ times its majorant at $T=t$, $V=\omega$, proving
the inequality.

Write $P=H-H_7-H_{13}$. By Lemma~\ref{lem:heat}, $S_{15/16}<5.3$
and $(j!!)^2\le j\,j!$, Cauchy--Schwarz gives
\[
 \frac{\|P\|_t^2}{t}
 \le26.5\sum_{j\ge19}(32/75)^j<(.0016)^2,\qquad
 ([z]P)^2\le26.5\sum_{j\ge19}j(16/75)^j<10^{-10},
\]
where $j=19,25,\ldots$. For $j=7,13$ use
$\|H_j\|_t^2/t=|c_j|^2(2j-1)!!\,t^{j-1}$
and $[z]H_j=|c_j|j!!\,t^{(j-1)/2}$. This gives
\[
 \begin{aligned}
 \|H\|_t/\sqrt t&<.0605+.0021+.0016=.0642,\\
 [z](H-H_7)&<.000097+.000010=.000107,\qquad [z]H<.0174 .
 \end{aligned}
\]
Thus $E(0)<25(.0174^2+.000214)<.013$ and
$E(t)<25(.0642^2+.000214)<.109$. Convexity in $\omega^2$
now gives the stated bound.
\end{proof}

\begin{proposition}
\label{prop:annulus}
Suppose $0<\varepsilon\le1/4$ and $\tau=x+iy$ is reduced.
If $x\ge1/4$ and $28a_0^3\le s\le1/5$, then
\[
 (a/b)\varphi_b(G_u)-R_\varepsilon(u)>\tfrac1{50}a_0s^2\sqrt{1-s^2}.
\]
\end{proposition}
\begin{proof}
Write $\rho=500a_0^6$, $s_-=28a_0^3$ and $\gamma=2\varepsilon-.02$.
By Theorem~\ref{thm:lower},
$R_\varepsilon(0)=\|\sigma\|_\omega^2/\delta<a+\rho a_0$
and $a/a_0>.99$. For the upper endpoint,
Lemma~\ref{lem:response} gives
\[
 \frac{\varphi_b(G_u)}{b\sqrt{1-s^2}}
 \ge1+\gamma s^2-1.5s^3-3.25s^6 .
\]

Put $F=w^{3/2}/\sqrt{1-s^2}=(1-s^2)/(1-\omega^2s^2)^{3/2}$.
Bernoulli's inequality gives
\[
 \begin{aligned}
 F&\le1-(1-1.5\omega^2)s^2,\\
 F(|T|/s)^3&=(1-s^2)\frac{(1-\omega^2)^3}{(1-\omega^2s^2)^{9/2}}
 \le (1-s^2)(1-2.5\omega^2).
 \end{aligned}
\]
Indeed, $(1-\omega^2)^3\le1-2.88\omega^2$ and
$(1-\omega^2s^2)^{9/2}\ge1-.18\omega^2$.
Let $C=(-\cos3\phi)_+$. Substituting the estimate of the preceding
lemma in \eqref{eq:gaussian} and using $-210c_7<4.32$, we get
\[
\begin{aligned}
 \frac{(a/b)\varphi_b(G_u)-R_\varepsilon(u)}
      {a_0s^2\sqrt{1-s^2}}
 &>m(\varepsilon)-L(s),\\
 m(\varepsilon)&=.99(1-1.5\omega^2+\gamma)-E(\omega),\\
 L(s)&=s\{1.5+4.32(1-s^2)(1-2.5\omega^2)C\}+3.25s^4+\rho/s^2 .
\end{aligned}
\]
Here the term $\|\sigma\|_\omega^2/\omega$ in the preceding lemma
contributes $FR_\varepsilon(0)<F(a+\rho a_0)$ to the upper bound
for $R_\varepsilon(u)/\sqrt{1-s^2}$.
We use $F\le1$ for the terms involving $E$ and $\rho$. The coefficient
$1-1.5\omega^2+\gamma-1.5s-3.25s^4$ of $a/a_0$ is positive,
so we may replace the ratio by $.99$.

To estimate $L(s)$ we use the restriction on $x$.
First, $0\le\phi\le\pi/3$ by reduction, since
\[
 |\tau-\bar h|^2\Im u=\sqrt3(1/2-x)\ge0,\qquad
 |\tau-\bar h|^2(\Re u-\Im u/\sqrt3)=|\tau|^2-1\ge0 .
\]
Put $c=\cos\phi$. By \eqref{eq:shape}, $x\ge1/4$ is equivalent to
\[
 sA(c)\le1+s^2,\qquad A(c)=2c+4\sqrt3\sqrt{1-c^2}.
\]
We claim that $1.5+4.32C\le.86A(c)$. If $C=0$, use $A(c)\ge2$.
Otherwise $1/2\le c<\sqrt3/2$. Put $t=c-1/2$. Concavity gives
$A(c)\ge7-5t$ by comparison at the endpoints. As $C=1-6t^2-4t^3$,
\[
 .86A(c)-1.5-4.32C\ge.20-4.30t+25.92t^2>0 .
\]
It follows that $L(s)-\rho/s^2\le.86(1+s^2)+3.25s^4<.90$.
Using also $C\le1$ and $3.25s<4.32(1-2.5\omega^2)$, we obtain
\[
 L(s)\le\min\{\lambda s,.90\}+\rho/s^2,\qquad
 \lambda=5.82-10.8\omega^2.
\]
The right side is convex up to $s=.90/\lambda$ and decreases
thereafter. It suffices to bound it at $.90/\lambda$ and $s_-$.
Since $\lambda^2/.90^2<42$ and $\rho/s_-^2=500/784$, this gives
\[
 L(s)\le\max\{.90+42\rho,\ 500/784+\lambda s_-\}.
\]
Both ratios
\[
 \frac{42\rho}{\varepsilon}=21000\omega^5(1-\omega)^7,\qquad
 \frac{\lambda s_-}{\varepsilon}=28\lambda\omega^2(1-\omega)^4
\]
increase for $0<\omega\le1/5$. Indeed, their logarithmic derivatives
are at least $25-35/4$ and $10-5-4.32/5$, respectively. At
$\omega=1/5$ the ratios are bounded by
\[
 21000\frac{4^7}{5^{12}}<1.41,\qquad
 28\left(5.82-\frac{10.8}{25}\right)\frac{4^4}{5^6}<2.48 .
\]
Since
$\omega^2=\varepsilon a_0\le.16\varepsilon$, we conclude that
\begin{align*}
 m(\varepsilon)-L(s)
 &\ge .9572+1.3584\varepsilon
       -\max\{.90+1.41\varepsilon,\ .638+2.48\varepsilon\}\\
 &\ge \min\{.0572-.0516\varepsilon,\ .3192-1.1216\varepsilon\}
 >.038>.02 .\qedhere
\end{align*}
\end{proof}

\subsection{Two coherent states and Poisson summation}

Throughout this subsection let $0<\varepsilon\le1/4$ and denote
the spectral endpoints of $G_0=p_hT_{\delta,h}$ by $a_G,b_G$.
For a reduced shape $\tau=x+iy$ put $Q_\tau(m,n)=|m+n\tau|^2/y$
and $v=1+2\varepsilon$. Consider the sums
\[
 D(v)=\sum_{m,n}\chi(m,n)e^{-\pi vQ_\tau(m,n)/2},\qquad
 N(v)=\sum_{m,n}(-1)^{mn}e^{-\pi vQ_\tau(m,n)/2}.
\]
These are the expectations of $\mathrm T_\varepsilon(P_\tau)/p_\tau$
in the normalized kernels at $0$ and $d_\tau(1+\tau)/2$, respectively.
In particular $D(v)=R_\varepsilon(u)/p_h$.
By Proposition~\ref{prop:kernels},
\[
 0<\inf\spec T_{\delta,\tau}\le D(v),\qquad
 \sup\spec T_{\delta,\tau}\ge N(v),\qquad
 \partial_\varepsilon(D(v)/a_0)\ge0.
\]
Indeed, the kernel formula at the origin gives
\[
 \frac{D(v)}{a_0}=\frac1{p_\tau}
 \sum_{j\ge1}j!\,\omega^{j-1}|[z^j]\sigma_\tau|^2,\qquad
 \omega=\frac{\varepsilon}{1+\varepsilon}.
\]
Put $a=\pi y/2$, $C_v=\sqrt{2y/v}$, $p=e^{-a/v}$ and $R=e^{-av}$.
Poisson summation in $m$ gives
\begin{equation}\label{eq:poisson}
 \begin{aligned}
 \frac{N(v)}{C_v}
 &=\sum_{n\equiv j\pmod{2}}R^{n^2}p^{j^2}\cos(\pi jnx),\\
 \frac{D(v)}{C_v}
 &=\sum_{\substack{n\ \mathrm{even}\\j\ \mathrm{odd}}}
 (R^{n^2}p^{j^2}-R^{j^2}p^{n^2})\cos(\pi jnx).
 \end{aligned}
\end{equation}
For $N$ the factor $(-1)^{mn}$ selects the frequencies $j/2$ for
which $j\equiv n\pmod2$. For $D$ the factor
$(-1)^n(-1)^{m(n+1)}$ selects the opposite parity. Interchanging
$n$ and $j$ in the terms with odd $n$ gives the second formula.
Both series converge absolutely.

To compare these sums with the bounds at $h$, put $\rho=.991$, $\ell=\pi/\sqrt3$, $q=e^{-\ell\delta}$
and $p_*=663/2500$.

\begin{lemma}\label{lem:low-upper}
For $0<\varepsilon\le1/4$ we have
\[
 a_G>\rho a_0,\qquad b_G<F(v):=p_*\{1+q(2.98-.4\varepsilon)\}.
\]
\end{lemma}
\begin{proof}
The first estimate follows from Theorem~\ref{thm:lower}.
For the upper bound put $d_0=\cos(\pi\varepsilon)$, $g=\sqrt3\sin(\pi\varepsilon)$,
$A=3d_0+g$ and $D_0=d_0+g$. By \eqref{eq:odd-square} with
$\sigma=-1$ and Lemma~\ref{lem:triangle} at flux $3\delta$,
\[
 H^2+AH+D_0H_3\le12I,\qquad H_3\ge-(6/D_0)I .
\]
Hence $H^2+AH\le18I$, so $H\le LI$, where
$L=(\sqrt{A^2+72}-A)/2$. This is a decreasing convex function of $A$.
Since $A$ is concave in $\varepsilon$, $L$ is convex in
$\varepsilon$. As $L(0)=3$ and $L(1/4)<2.9$, we get
$L\le3-.4\varepsilon$.

For $t\le3$ the polynomial $f(t)=t+q^2(12-t^2-At)/D_0$ is
increasing, since $1\le D_0\le2$, $A\le4$ and $q<1/6$. Thus
\[
 H+q^2H_3\le f(H)\le f(L)I=(L-6q^2/D_0)I\le(L-3q^2)I .
\]
Use $\|H_4\|\le6$ and $R(q)<18q^7$ in \eqref{eq:expansion}.
Since $.1<q<.1631$ and $6q+18q^4<1$, we get
\[
 b_G/p_h\le1+q(L-3q^2+6q^3+18q^6)
          <1+q(L-2q^2)<1+q(2.98-.4\varepsilon).
\]
The assertion follows from $p_h<p_*$.
\end{proof}

\begin{theorem}
\label{thm:exterior}
Let $0<\varepsilon\le1/4$ and let $\tau=x+iy$ be reduced.
If
\[
 x\le1/4\quad\hbox{or}\quad y\ge7/6,
\]
then $\mathcal E_\delta(\tau)>1/300$.
Every other reduced shape lies in the disk $r<\log(3/2)$,
or equivalently $s<1/5$.
\end{theorem}
\begin{proof}
First suppose that $x\le1/4$ or $y\ge7/6$. Let $\eta=1$ if
$x\le1/4$ and $\eta=0$ otherwise. We have $a\ge\pi\sqrt{15}/8$
in the first case by reduction and $a\ge7\pi/12$ in the second.
Thus $a>3/2$ and $p^{9/4}\le R\le p<3/8$. We claim that
\[
 \frac{N(v)}{C_v}\ge U_\eta(v):=1+2p^4+2.82\eta pR .
\]
In \eqref{eq:poisson} the row $n=0$ contributes at least $1+2p^4$.
Each even row contributes at least
$R^{n^2}\{1-2p^4/(1-p^{12})\}>3R^{n^2}/4$.
The four terms with $|n|=|j|=1$ give
$4pR\cos(\pi x)\ge2.82\eta pR$. The two rows $n=\pm2$
absorb the remaining odd terms, whose absolute sum is at most
\[
 4Rp\{(1-p^8)^{-2}-1\}<9Rp^9\le9p^{9/4}R^4<3R^4/2 .
\]

We next show that $U_\eta(v)/(F(v)\sqrt v)$ decreases on $[1,3/2]$.
Since $pR$ is nonincreasing,
\[
 U_\eta'(v)\le8av^{-2}e^{-4a/v}\le(16/3)e^{-4}<1/10 ,
\]
because the middle expression decreases with $a$ and increases
with $v$. As $U_\eta\ge1$, it remains to prove
$(\log(F\sqrt v))'>1/10$, or equivalently
\[
 1-.2v>q\{[(\ell+.2)v-1](2.98-.4\varepsilon)+.4v\}.
\]
Replacing $2.98$ by $3$ and using $\ell<1.814$ bounds
the right side by $q(6.45v-3)$.
This last function increases, as
$6.45>(\ell/2)(6.45v-3)$, and at $v=3/2$ is less than
$.1036(6.45\cdot1.5-3)<.70$.

Since $D(v)/a_0$ is nondecreasing and $C_v=\sqrt{2y/v}$,
we may now compare both quotients at $v=3/2$. This gives
\[
 \frac{\kappa_\delta(\tau)}{\kappa_\delta(h)}
 \ge\frac{\rho a_0N(v)}{F(v)D(v)}
 \ge\frac{\rho(4/25)}{F(3/2)}\,
        \frac{U_\eta(3/2)}{D(3/2)/C_{3/2}} .
\]
At $v=3/2$ we have $\varepsilon=1/4$ and $q<.1036$, whence
\[
 F(3/2)<.2652(1+2.88\cdot.1036)<.3444,\qquad
 \frac{301}{300}\cdot.3444<2.18\cdot.991\cdot\frac4{25}.
\]
It remains to prove $U_\eta(3/2)>2.18D(3/2)/C_{3/2}$.
Write $T=e^{-2a/3}$, so $p=T$ and $R=T^{9/4}$ at $v=3/2$.
The pairs $(|n|,|j|)=(0,1),(2,1)$ in \eqref{eq:poisson} give
\[
 \frac{D(3/2)}{C_{3/2}}\le
 2(T-T^{9/4})+4(1-\eta)T^{25/4}+3T^9.
\]
In fact the second pair has nonpositive contribution when $\eta=1$.
For the other pairs the absolute value of the difference is at most
$T^{n^2+j^2}$. By the gaps between successive squares of the same
parity, the rest of the row $n=0$ and all remaining mixed terms
contribute at most
\[
 \frac{2T^9}{1-T^8}+4T^5\{(1-T^8)^{-2}-1\}<3T^9
\]
in absolute value.

It remains to show that
\[
 1+2T^4+2.82\eta T^{13/4}
 >2.18\{2(T-T^{9/4})+4(1-\eta)T^{25/4}+3T^9\}.
\]
The difference decreases for $0<T\le.37$, since $T^{1/4}<.78$ gives
\[
 8T^3+\tfrac{39}4T^{9/4}<2.18(2-\tfrac92T^{5/4}).
\]
We have $T<.363$ if $\eta=1$ and $T<.295$ if $\eta=0$. Indeed,
$\pi\sqrt{15}/12>1.0135$ and $7\pi/18>1.221$, and we may use
$P_7$ at these last two numbers. At $.363$ and $.295$, use
$.363^{1/4}>.776$ and $.295^{1/4}>.735$.
The left side then exceeds $1.139$ and $1.015$, respectively.
The expression in braces is less than $.522$ and $.465$, respectively,
since the coefficient of $T^{9/4}$ is $-2+4(1-\eta)T^4<0$.
This proves the inequality.

For the remaining shapes, increase $y$ to $7/6$ and then
decrease $x$ to $1/4$. By the monotonicity in the proof of
Lemma~\ref{lem:angle},
\[
 \cosh^2r\le
 \frac{\{(1/4)^2-1/4+1+(7/6)^2\}^2}{3(7/6)^2}
                              <169/144=\cosh^2\log(3/2),
\]
as desired.
\end{proof}

\subsection{The low-density estimate}

We return to the notation $a,b$ for the spectral endpoints of $G_0$.

\begin{theorem}\label{thm:low}
If $1<\delta\le5/4$ and $\tau\in\mathcal D_+\setminus\{h\}$, then
\[
 \mathcal E_\delta(\tau)>\frac1{300}\min\{r^2,1\}.
\]
\end{theorem}
\begin{proof}
Theorem~\ref{thm:exterior} gives
$\mathcal E_\delta(\tau)>1/300$ if $x\le1/4$ or $y\ge7/6$.
We may thus assume $x>1/4$ and $0<s<1/5$.
In \eqref{eq:trial} take $S=G_u$ and $U=(a/b)\varphi_b(G_u)$.
By the norm estimate preceding Proposition~\ref{prop:factorization},
$\|G_u\|\le\|G_0\|\sqrt{(1+s)/(1-s)}$. Since $\|G_0\|=b$,
Theorem~\ref{thm:lower} gives
\[
 U\le a\sqrt{(1+s)/(1-s)}<1.001a_0\sqrt{3/2}<1.23a_0 .
\]
Take $L=L_s$ from \eqref{eq:perturbation} for $s\le28a_0^3$
and $L=R_\varepsilon(u)$ otherwise. In both cases
Propositions~\ref{prop:local} and~\ref{prop:annulus} give $L<U$
and hence
\[
 \mathcal E_\delta(\tau)\ge\frac{U-L}{L}>
 \frac{.02a_0s^2\sqrt{1-s^2}}{1.23a_0}>\frac{s^2}{64}.
\]
Since $r/2=\operatorname{arctanh}s\le s/(1-s^2)$, we have
$s\ge.48r$. The assertion follows from $.48^2/64=.0036>1/300$.
\end{proof}

\subsection{The limit at critical density}

For the square lattice, Borichev, Gr\"ochenig and Lyubarskii
\cite[Theorem~1.1]{ref:BGL} proved that the condition number is
comparable to $(\delta-1)^{-1}$ near critical density. We determine
the leading coefficient for each fixed shape, with the normalization
$\sigma_\tau'(0)=1$ of Section~\ref{sec:sampling}.

\begin{proposition}\label{prop:critical}
For $\tau\in\mathbb H$ let $M_\tau=\max_{\mathbb C}P_\tau$. Then
\[
 \lim_{\delta\downarrow1}(\delta-1)\kappa_\delta(\tau)=M_\tau .
\]
In particular, for $\tau\in\mathcal D_+$,
\[
 \frac{M_\tau}{M_h}-1\ge\frac1{300}\min\{r^2,1\}.
\]
\end{proposition}
\begin{proof}
Let $A_\varepsilon,B_\varepsilon$ be the spectral bounds of
$\mathrm T_\varepsilon(P_\tau)$, where $\varepsilon=\delta-1$.
By Proposition~\ref{prop:kernels},
$\kappa_\delta(\tau)=B_\varepsilon/A_\varepsilon$.
Testing on the normalized kernels at a maximum of $P_\tau$ and at
the origin gives
\[
 \frac{M_\tau}{\delta}<B_\varepsilon\le M_\tau,\qquad
 A_\varepsilon\le\langle k_0,\mathrm T_\varepsilon(P_\tau)k_0\rangle
 =\frac{\omega+O_\tau(\omega^3)}{\delta}\sim\varepsilon,
 \qquad \omega=\varepsilon/\delta .
\]
Here we used $\sigma_\tau(z)=z+O_\tau(z^3)$.

Fix $0<\eta<1$. By periodicity we can choose $R>0$ so that the
disks $B(\lambda,R)$, $\lambda\in L_\tau$, are disjoint and
$P_\tau(\lambda+w)\ge(1-\eta)|w|^2$ for $|w|<R$.
Off these disks $P_\tau$ has a positive lower bound $m_R$.

Given $f\in\mathcal F_\varepsilon$, translate each disk to the
origin and put $g=D_{-\lambda}^{(\varepsilon)}f$. Let $H(t)$ be
the circular mean of $|g|^2$ on $|w|=\sqrt{\varepsilon t}$.
By Parseval's formula $H$ is nondecreasing. Put
\[
 T=R^2/\varepsilon,\qquad
 b_T=\frac{\int_0^T t e^{-t}\,dt}{\int_0^T e^{-t}\,dt}
     =1-\frac{T}{e^T-1}.
\]
Integrating $(t-b_T)(H(t)-H(b_T))\ge0$ against $e^{-t}\,dt$ on
$[0,T]$ gives
\[
 \int_0^T tH(t)e^{-t}\,dt\ge b_T\int_0^T H(t)e^{-t}\,dt .
\]
Thus on each disk the contribution to the Toeplitz form is at least
$(1-\eta)\varepsilon b_T$ times the contribution to
$\|f\|_\varepsilon^2$. Summing over the disks and their complement gives
\[
 A_\varepsilon\ge\min\{m_R,(1-\eta)\varepsilon b_T\}.
\]
Since $b_T\to1$ as $\varepsilon\downarrow0$, we obtain
$\liminf_{\varepsilon\downarrow0}A_\varepsilon/\varepsilon\ge1-\eta$.
Letting $\eta\downarrow0$ proves $A_\varepsilon\sim\varepsilon$
and hence the first assertion. For $\tau\ne h$ the second follows by letting
$\delta\downarrow1$ in Theorem~\ref{thm:low}. At $h$ both sides vanish.
\end{proof}

The comparison of the leading coefficients above is a quantitative
form of the inequality in \cite[Conjecture~7.2, (7.1)]{ref:FGS}.
It concerns the limit of $(1-1/\delta)\kappa_\delta(\tau)$.
The additive $o(1)$ remainder proposed there is a separate assertion.

Define the optimal stability coefficient by
\[
 c(\delta)=\inf_{\tau\in\mathcal D_+\setminus\{h\}}
 \frac{\mathcal E_\delta(\tau)}{\min\{r^2,1\}} .
\]
Theorem~\ref{thm:low} gives the lower bound below. For the upper
bound take $\tau=i$ in Proposition~\ref{prop:critical} and use
$d_{\mathbb H}(i,h)=\log\sqrt3$. Thus
\[
 \frac1{300}\le\liminf_{\delta\downarrow1}c(\delta)
 \le\limsup_{\delta\downarrow1}c(\delta)
 \le\frac{M_i/M_h-1}{(\log\sqrt3)^2}<\infty .
\]

\section{The comparison for \texorpdfstring{$\delta\ge5/4$}{densities at least 5/4}}\label{sec:intermediate}

Let $a,b$ and $a_\tau,b_\tau$ be the spectral bounds of
$T=T_{\delta,h}$ and $S=T_{\delta,\tau}$, respectively. Put
\[
 \ell=\pi/\sqrt3,\quad \beta=\ell\delta,\quad q=e^{-\beta},\quad
 \beta_0=\min\{\beta,4\}.
\]

\begin{theorem}\label{thm:large}
If $\delta\ge5/4$ and $\tau\in\mathcal D_+\setminus\{h\}$, then
\[
 \mathcal E_\delta(\tau)>\frac q{50}\min\{r^2,1\}.
\]
\end{theorem}

\subsection{Reduction to the square lattice}

Suppose first that $y\le7/6$ and $r>0$. With the notation of
Sections~\ref{sec:comparison} and~\ref{sec:variation}, put
\[
 C=\mathcal L(H)/3,\quad B=[-\mathcal L(H_3)]_+/3,\quad
 p=\frac{q\lambda}{b-a},\quad K=p\,\frac{\varphi_*(D_c^2)}{W}.
\]
The three lengths in the first shell cannot all be equal since
$r>0$, so $W>0$. In \eqref{eq:balance} we evaluate
$G_{\beta_0},H_{\beta_0},T_{\beta_0},D_{\beta_0}$ at
$R_*=\log\sqrt3$, the distance from $h$ to the square lattice.

\begin{proposition}\label{prop:balance}
For all $\delta\ge5/4$ and all such $\tau$ we have
\begin{equation}\label{eq:balance}
 C>\frac67,\qquad
 m_*:=CG_{\beta_0}-BH_{\beta_0}-2T_{\beta_0}
            +\tfrac23 KD_{\beta_0}^2>\frac1{72}.
\end{equation}
\end{proposition}

We first deduce Theorem~\ref{thm:large} on the core from
Proposition~\ref{prop:balance}.
Write $\Delta_j=P_j-3q^j$ for $j=1,3,4$.
The rotational average of $S-T$ on the shell of norm $j$ is
$\Delta_jH_j/3$. Since $\Delta_3,\Delta_4>0$ by
Lemma~\ref{lem:increments}, \eqref{eq:variance} gives
\[
 \frac Jq\ge C\frac{\Delta_1}q-B\frac{\Delta_3}q
           -2\frac{\Delta_4}q+K\frac W{q^2}-\frac{D_{\ge7}}q .
\]
The two estimates of Lemma~\ref{lem:means} give
\begin{equation}\label{eq:two-tails}
 D_{\ge7}<.02qr^2,\qquad
 \|\widehat D_{\ge7}\|_{\varphi_*}<.007\sqrt W .
\end{equation}
Indeed, for $0<x\le.285$ the function $T$ in that lemma satisfies
$T(x)<12.6x^7$, since $6x^2<.49$ and $2x^5(12-11x)/(1-x)^2<.08$.
For $b_0=2.266$ we have $x_{b_0}<.285$, hence $T(x_{b_0})<.002$ and
\[
 \mathscr D(b_0)<\tfrac{48}{49}\cdot10\cdot.002<.02,\qquad
 \Psi(b_0)<\tfrac{49}{120}\tfrac{7.2}{.86}\cdot.002<.007 .
\]
Now $w_{\max}\le e^{-15\pi/28}<.186$, so
$128w_{\max}^3<6/7<C$. Keeping $K$ fixed at its value for $\tau$,
we apply Theorem~\ref{thm:boundary} with $D=2$.
Combining \eqref{eq:boundary}, \eqref{eq:balance} and
\eqref{eq:two-tails}, we obtain
\begin{equation}\label{eq:J-bound}
 \frac{J}{qr^2}>\frac{144}{49\cdot72}-.02=\frac{51}{2450}.
\end{equation}

To pass to the condition number, note that $a_\tau\le\min\{1,m\}$
by the trace and the definition of $m$. Moreover,
\[
 q=\left|\tau_0\bigl(W_{1,0}^*(T-(a+b)I/2)\bigr)\right|
 \le\|T-(a+b)I/2\|=(b-a)/2 .
\]
Since $6q+7q^3<2/3$, \eqref{eq:tail} gives $b<2$.
Put $\mathcal E=\mathcal E_\delta(\tau)$. Proposition~\ref{prop:variance}
gives $\mathcal E>0$ and
\[
 J\le\theta a_\tau\mathcal E
 \left(1+\frac{ba_\tau\mathcal E}{2m(b-a)}\right)
 \le\mathcal E\left(1+\frac{\mathcal E}{2q}\right).
\]
By Lemma~\ref{lem:angle}, $r<1$ on the core. Thus
$\mathcal E\le qr^2/50$ would give $J/(qr^2)\le101/5000<51/2450$,
contrary to \eqref{eq:J-bound}.

\subsection{When the trace estimate suffices}

We prove Proposition~\ref{prop:balance} first for $\delta\ge7/4$.
In this range $\beta_0>3.17$ and $q<.043$.
Thus $C>6/7$ by Lemma~\ref{lem:trace-width}. We claim that
\[
 B\le1.23+2(\beta_0-3.17).
\]
Indeed, for $v=\delta-7/4\in[0,1/4]$, Lemma~\ref{lem:triangle}
at $3\delta$ gives
\[
 B\le\theta\sec(\pi/12+\pi v)+(1-\theta)\sec(\pi/4-\pi v).
\]
For fixed $\theta\ge1/2$ the right side is convex in $v$.
At $v=0$ it is
at most $(\sec(\pi/12)+\sec(\pi/4))/2=\sqrt6/2<1.23$,
and at $v=1/4$ it is at most $2$. The chord gives the bound
$1.23+3.08v$, and $2(\beta_0-3.17)>3.08v$ on this interval.
For $\delta\ge2$ we have $\beta_0>3.62$ and $\|H_3\|\le6$,
so the claim follows in this case as well.

Since $K\ge0$, the second row of \eqref{eq:square-values} gives
\[
 m_*>\tfrac67(.155)-1.23(.094)-.0012
          +\bigl(\tfrac67(.30)-2(.094)\bigr)(\beta_0-3.17)>\frac1{72}.
\]
This proves \eqref{eq:balance} whenever $\delta\ge7/4$.

\subsection{Reflection and trial states}

For the rest of the proof of Proposition~\ref{prop:balance},
assume $5/4\le\delta\le7/4$. In this range we need a lower bound
for the variance term in \eqref{eq:balance}. Put
\[
 d=-\cos(\pi\delta),\qquad t=|d|\le1/\sqrt2,\qquad
 g=\sqrt{3-3t^2},\qquad \mu=1-2t^2\ge0 .
\]
We use $\mu\ge0$ in the mixed moment estimate below. Write
$x_a=-\varphi_a(H)$, $x_b=\varphi_b(H)$, $z_j=\varphi_j(H_3)$
and $\theta=b/(a+b)$. We transfer the endpoint states to
$D=\min\{\delta,3-\delta\}$, keeping $q=e^{-\ell\delta}$ fixed.
When $\delta>3/2$, the reflection in Lemma~\ref{lem:reflection}
changes the signs of $H,H_3$ and preserves $H_4$. Accordingly, put
\[
 (x_+,x_-,z_+,z_-,\alpha,\rho)=
 \begin{cases}
 (x_a,x_b,z_a,z_b,\theta,1),&d\ge0,\\
 (x_b,x_a,-z_b,-z_a,1-\theta,-1),&d<0.
 \end{cases}
\]
For $\sigma=\pm1$, write $(-\sigma x_\sigma,z_\sigma,v_\sigma)$
for the means of $(H,H_3,H_4)$ in the corresponding state at $D$.
Under this identification the image $\widetilde T$ of $T_{\delta,h}$
in $\mathcal A_D$ satisfies
\[
 (\widetilde T-I)/q=\rho(H+q^2H_3)+q^3H_4+E,\qquad \|E\|<17q^6 .
\]
The state indexed by $\sigma$ minimizes the expectation of
$\sigma\rho\,\widetilde T$. Comparing it with any state at $D$ with
means $(h_1,z,v)$ gives
\begin{equation}\label{eq:oriented}
 x_\sigma-\sigma q^2z_\sigma
 >-\sigma(h_1+q^2z)+\sigma\rho q^3(v_\sigma-v)-34q^6 .
\end{equation}
Since $g-\sigma t>0$ and the second moment dominates the
square of the first, \eqref{eq:odd-square} and \eqref{eq:square} give
\begin{equation}\label{eq:moment-functions}
 \begin{aligned}
 \sigma z_\sigma&\ge Z_\sigma(x_\sigma),&
 Z_\sigma(u)&=\frac{u^2+(g-3\sigma t)u-12}{g-\sigma t},\\
 v_\sigma&\ge V_\sigma(x_\sigma,z_\sigma),&
 V_\sigma(u,z)&=u^2-6-2\sigma tu+2tz .
 \end{aligned}
\end{equation}
In particular, the left side of \eqref{eq:oriented} is at most
$P_\sigma(x_\sigma)$, where $P_\sigma(u)=u-q^2 Z_\sigma(u)$.
Both $P_\sigma$ and $P_+-q^3 V_+(\,\cdot\,,Z_+(\,\cdot\,))$
are increasing on $[0,4]$. In fact $t\le1/\sqrt2$, $g-t>1/2$
and $q<.1036$, so $Z_\sigma'<24$ and
$\frac{d}{du}V_+(u,Z_+(u))<43$.
We use Lemma~\ref{lem:dyadic} for the exponential estimates below.

\begin{lemma}\label{lem:moments}
We have $x_->Y=8/3$, $x_+>\max\{2.85,X\}$, $z_+>z_+^0$ and
$z_-\ge z_-^0$, where
\[
 X=2.43+t+1.4t^2,\qquad z_+^0=-1.5,\qquad z_-^0=-3.48+.525t .
\]
\end{lemma}
\begin{proof}
Write $w_c=e^{-\ell|D-c|}$. Lemma~\ref{lem:triangle} at $3D$
gives $z_\pm\ge-6/(g+t)\ge z_-^0$. The last inequality follows
by concavity of $-6/(g+t)$ on $[0,1/\sqrt2]$.
Transfer the two states at $3/2$ in Proposition~\ref{prop:trials}
to $D$. Since $\|(\widetilde T-I)/q-\rho H\|<7q^2$ by
\eqref{eq:tail}, comparison at the two endpoints gives
$x_\pm\ge2\sqrt3\,e^{-\ell/4}-14q^2>2$.

To bound $x_-$ from below, choose the trial state with the largest
positive first moment
\[
 h_1=\max\{2\sqrt2\,w_{5/4},\,3w_{4/3},\,2\sqrt3\,w_{3/2}\}.
\]
Then $z\ge-h_1^3/8$ and $v\ge h_1^4/32$ by \eqref{eq:trials}.
The maximum is at least the geometric mean of the two trial
values at consecutive densities in $\{5/4,4/3,3/2\}$ bracketing
$D$. Hence
\[
 h_1\ge\min\{\sqrt{6\sqrt2\,e^{-\ell/12}},
              \sqrt{6\sqrt3\,e^{-\ell/6}}\}>2.7 .
\]
In particular $v>1.6$. In \eqref{eq:oriented} the loss from
the shells of norm at least four is at most $4.4q^3+34q^6$ if
$\rho=1$, and $12q^3+34q^6$ otherwise. Since $q<.1036$ and $q<.066$ when
$\rho=-1$, the loss is less than $.005$. Now $u-q^2u^3/8$
increases on $[0,2\sqrt3]$ and
$Z_-(Y)=Y+(16t/3-44/9)/(g+t)\ge Y-44/(9\sqrt3)>-.16$,
since $g+t\ge\sqrt3$. It follows that
\[
 P_-(x_-)>2.7-2.461q^2-.005>Y+.16q^2>P_-(Y),
\]
since $2.7-8/3>.005+2.621(.1036)^2$.
Since $P_-$ increases on $[0,Y]$, we have $x_->Y$.

For the estimate of $x_+$ we shall need
\begin{equation}\label{eq:lower-test}
 Z_+(X)>z_+^0,\qquad V_+(X,z_+^0)>-.5 .
\end{equation}
Indeed, concavity in $t^2$ gives $g\ge1.73-1.02t^2$. Hence
\[
 (g-t)(Z_+(X)-z_+^0)\ge
 .7038-2.2t+3.2174t^2-2.42t^3+.532t^4 .
\]
This polynomial is positive at $.708$ and its derivative is bounded
above by $-2.2+6.44t-5.75t^2<0$. Also
$V_+(X,z_+^0)=1.96t^4+5.804t^2-3t-.0951>-.5$.

Take the first state in \eqref{eq:trials}, transferred to $D$, and write
\[
 L=-h_1=(\sqrt6+\sqrt2)w_{5/4},\quad
 E=L-X,\quad t_0=1/\sqrt2 .
\]
We claim that $E>.017$. Differentiating in $t$ gives
$L'=L/g$ and $L''=L(g+3t)/g^3$. Both $L/g^3$ and $g+3t$
increase, so $L''$ increases and $E'$ is convex. At $c=.64$ we
have $1.33<g(c)<1.331$. Integrating $L'/L=1/g$ from $c$ to $t_0$
gives $3.64<L(c)<3.69$.
Thus $E'(c)<0$ and $E''(c)>2$. On $[c,t_0]$ we obtain
\[
 E(t)\ge E(t_0)+E'(t_0)(t-t_0)+(t-t_0)^2
 >.026-.18^2/4>.017 ,
\]
since $0<E'(t_0)<.18$. On $[0,c]$ the minimum is at an endpoint
by convexity of $E'$ and $E'(c)<0$. Finally $E(0)>.02$.

For this trial $0\le v\le2$ and
$z=-(\sqrt6-\sqrt2)w_{5/4}^3<z_+^0+1.24$.
If $x_+\le X$, apply \eqref{eq:oriented} with the increasing
function $P_+-q^3V_+(\,\cdot\,,Z_+(\,\cdot\,))$ for $\rho=1$,
and with $P_+$ for $\rho=-1$. By \eqref{eq:lower-test} this gives
\[
 L-X<(z-z_+^0)q^2+
 \begin{cases}2.5q^3&(\rho=1),\\6q^3&(\rho=-1)\end{cases}
 +34q^6 .
\]
The right side is less than $.017$ for either sign of $\rho$,
a contradiction. Thus $x_+>X$ and $z_+>z_+^0$, since $Z_+$
is increasing for $u\ge X$.

It remains to show $x_+>2.85$. By \eqref{eq:moment-functions}
and \eqref{eq:lower-test}, $v_+>-.5$. Choose the more negative
of the two trial values from $5/4$ and $3/2$. Since $w_{5/4}w_{3/2}=e^{-\ell/4}>.6354$,
\eqref{eq:oriented} gives
\[
 x_+>\sqrt{(\sqrt6+\sqrt2)2\sqrt3\,e^{-\ell/4}}
 -(1.5+2\sqrt3)q^2-6.5q^3-34q^6>2.85 .
\]
\end{proof}

\subsection{Bounds for the spectral endpoints}

\begin{lemma}\label{lem:width}
We have $x_a,x_b<3.91$, $b-a<7.25q$, $m_0>4/5$ and
$.55<\theta<5/7$. If $d\ge0$ then $\theta>.58$.
For $5/4\le\delta\le3/2$,
\begin{equation}\label{eq:affine-height}
 (1-a)/q<3.916-(\delta-5/4).
\end{equation}
\end{lemma}
\begin{proof}
Put $U=(1-a)/q$, $V=(b-1)/q$. By \eqref{eq:tail},
$|U-x_a|,|V-x_b|<7q^2$, so $U,V>2.58$.
Let $\gamma=D-5/4$. Bounding the secants in Lemma~\ref{lem:triangle}
by their chords gives
\[
 H_4\le 3\sec(4\pi \gamma/3)I\le(3+12\gamma)I,\qquad
 x_-\le3\sec(\pi(D-1)/3)<3.11+1.44\gamma .
\]
Put $u=3.91-\gamma$. Concavity gives $t\le.708-2.2\gamma$, whence
$g-3t>-.9+6\gamma$ and $g-t>1/2$. Both inequalities
\[
 u^2+(-.9+6\gamma)u-12>-.25,\qquad
 u^2-2(.708-2.2\gamma)(u+.5)>9+12\gamma
\]
follow by concavity and evaluation at $\gamma=0,1/4$. Thus
$Z_+(u)>-.5$ and $V_+(u,Z_+(u))>3+12\gamma$. The latter expression
increases with $u$ beyond this point, so \eqref{eq:moment-functions}
gives $x_+<u$. If $d\ge0$, monotonicity gives
\[
 U<P_+(u)-q^3V_+(u,Z_+(u))+17q^6<u+.006 ,
\]
which is \eqref{eq:affine-height}. In either orientation we have
\[
 U+V<7.02+.44\gamma+14e^{-2\ell(5/4+\gamma)}<7.25
\]
by convexity and the endpoint bounds $q(5/4)<.1036$, $q(3/2)<.066$.

Since $2.58<U,V<4$ and $\theta$ increases in both variables,
\[
 \tfrac12+1.29q<\theta=\frac{1+Vq}{2+(V-U)q}<\tfrac12+2q<5/7 .
\]
Here $q>1/24$ throughout the interval and $q>1/16$ when $d\ge0$,
giving the stated lower bounds for $\theta$. Finally, $m_0$ is at
least the harmonic mean of $1-4q$ and $1+2.58q$. This mean is
concave in $q$ and exceeds $4/5$ at both $0$ and $.1036$.
\end{proof}

\subsection{A mixed moment of the shells of norms one and three}

Set $\eta=\sqrt2[d]_+$, so that $\eta$ decreases from one to
zero on $[5/4,3/2]$ and vanishes on $[3/2,7/4]$.

\begin{lemma}\label{lem:spectral}
For $0\le\nu\le1/18$ the operator $M_\nu$ in \eqref{eq:projection}
satisfies
\begin{equation}\label{eq:spectral}
 \varphi_*(M_\nu)>G\mathcal L(H)+\Xi[-\mathcal L(H_3)]_++\tfrac14,
 \qquad G=.30\eta,\quad \Xi=.48 .
\end{equation}
\end{lemma}
\begin{proof}
By \eqref{eq:concentration} and Cauchy--Schwarz,
\[
 |\varphi_j(H\circ H_3)-\varphi_j(H)z_j|<42q^2<.46
 \qquad(j=a,b).
\]
On eliminating $H_4$ by \eqref{eq:square}, the coefficient of $H^2$
in $M_\nu$ is $1/3+6\mu\nu>0$. We may therefore bound the mean
of $H^2$ from below by the square of the mean of $H$.
For $0\le\xi\le\Xi$ put
\[
 F_\sigma(u,z)=u^2/3-(\sigma t+G)u+(t-\sigma\xi)z
                +\nu\{6\mu V_\sigma(u,z)-\sigma uz\}.
\]
Since $\mathcal L(H)=\alpha x_++(1-\alpha)x_-$ and
$\mathcal L(H_3)=(1-\alpha)z_--\alpha z_+$, we have
\[
 \varphi_*(M_\nu)-G\mathcal L(H)+\xi\mathcal L(H_3)
 \ge\alpha F_+(x_+,z_+)+(1-\alpha)F_-(x_-,z_-)-.46\nu.
\]
Take $\xi=\Xi$ if $\mathcal L(H_3)<0$ and zero otherwise.
Since $.28-.46/18>1/4$, it suffices to prove
\begin{equation}\label{eq:weighted}
 \alpha F_+(x_+,z_+)+(1-\alpha)F_-(x_-,z_-)>.28 .
\end{equation}
For $u-\sigma t\ge2$ and $|z|\le6$ we have
\[
 \partial_u F_\sigma=(2/3+12\mu\nu)(u-\sigma t)-\sigma t/3-G-\sigma\nu z
 \ge 4/3-.708/3-.30-1/3>0 .
\]

In the notation of Lemma~\ref{lem:moments}, we may thus
decrease $u$ in $F_-$ to $Y=8/3$. The coefficient of $z$ is then
$t+\xi+\nu(12\mu t+Y)\ge0$, so we may replace $z_-$ by any lower
bound, in particular $z_-^0$.

Decrease $u$ in $F_+$ to $U=\max\{X,2.85\}$ and write
\[
 c_z=t-\xi+\nu(12\mu t-U)
\]
for the coefficient of $z$ in $F_+(U,z)$. We use $G\le.425t$
in estimating the resulting expressions.

Suppose first that $c_z\ge0$. Take $z=z_+^0=-1.5$ and decrease $u$ to
$X$. By \eqref{eq:lower-test} and $V_-(Y,z_-^0)>0$,
\begin{align*}
 F_+(X,z_+^0)&\ge f(t)+1.5\xi+\nu R(t),\\
 F_-(Y,z_-^0)&\ge Y^2/3+.575Yt+(t+\xi+Y\nu)z_-^0 ,
\end{align*}
where $f=X(X/3-1.425t)-1.5t$ and $R=1.5X-3\mu$.
Both right sides decrease on $[0,.708]$. Indeed,
$f'\le-3.34+2.36t$, $R'<13$, and the derivative in the second
line is $.575Y-3.48+1.05t+.525(\xi+Y\nu)<0$. Evaluating the
lower bounds at $.708$ gives
\[
 F_+(X,z_+^0)>-.03+1.5\xi+5.7\nu,\qquad
 F_-(Y,z_-^0)>1.25-3.11\xi-8.3\nu .
\]
For $d\ge0$, Lemma~\ref{lem:width} gives $.58<\alpha<5/7$.
The weighted lower bound is affine in $\alpha$ and exceeds $.28$
at both endpoints. At $\alpha=.58$ its minimum
is attained at $(\xi,\nu)=(.48,1/18)$, and at $\alpha=5/7$ it is
attained at $(0,0)$.

If $d<0$, we use $G=0$ in the definition of $F_\sigma$. Since $R>0$
and $X/3-t>.57$, while $\xi+Y\nu<.63$, we obtain
\[
 \begin{aligned}
 F_+(X,z_+^0)&\ge X^2/3-tX-1.5t>.57X-1.5t>1,\\
 F_-(Y,z_-^0)&\ge Y^2/3+tY+(t+.63)z_-^0>0 .
 \end{aligned}
\]
The last inequalities follow by completing squares.
Since $\alpha=1-\theta>2/7$, this proves \eqref{eq:weighted}
whenever $c_z\ge0$.

Suppose now that $c_z<0$. Then $t<1/2$. Indeed, on
$[1/2,1/\sqrt2]$ we have $U=X$ and $c_z$ is concave in $t$.
The minimum in $\xi$ occurs at $\xi=.48$. There $c_z$ is positive
at both endpoints for $\nu=0,1/18$. The result follows since
$c_z$ is affine in $\nu$.

By Lemma~\ref{lem:triangle} at $3D$ and the chords on $[0,1/2]$,
\[
 z_+\le 6/(g-t)\le3.5+5t,\qquad
 z_-\ge-6/(g+t)\ge t-3.5 .
\]
Since $\mu\ge1/2$ and $V_-(Y,t-3.5)>3/4$, we get
\begin{align*}
 F_-(Y,t-3.5)
 &\ge Y^2/3+(t-G)Y+(t+.48)(t-3.5)+\frac{9/4+Y(t-3.5)}{18}\\
 &>Q+(.425t-G)Y,\qquad Q=.295-1.34t+t^2 .
\end{align*}
Take $z=3.5+5t$ in $F_+(U,z)$ and then decrease $U$
to $2.85$. The coefficient of $\nu$ becomes
\[
 2.76-6.45t+34.53t^2-15.6t^3-120t^4
 \ge 2.76-6.45t-3.27t^2>-1.3 .
\]
Hence $F_+(2.85,3.5+5t)>P:=.955-2.962t+5t^2$.
For $d\ge0$ this proves \eqref{eq:weighted}, since $P>Q$ and
$.58P+.42Q>.28$ by completing the square.

If $d<0$, then $G=0$, $Q+.425tY>.28$ and $P>.5$.
This completes the proof.
\end{proof}

\subsection{The remaining shells and the variance}

We finish the proof of Proposition~\ref{prop:balance} on
$5/4\le\delta\le7/4$. Now $\beta_0=\beta$.
Put $G_*=.1003\eta$, $H_*=.16$ and $V_*=.903$.
Since $\beta\ge5\ell/4>b_0=2.266$, Corollary~\ref{cor:square} gives
\begin{equation}\label{eq:arc-values}
 -G_\beta(R_*)\le G_*,\quad H_\beta(R_*)\le H_*,\quad
 T_\beta(R_*)<.0042,\quad \tfrac23 D_\beta(R_*)^2\ge V_* .
\end{equation}
Indeed, $\eta\ge1-4(\delta-5/4)$ by concavity of $-\cos(\pi\delta)$
up to $3/2$ and by nonnegativity thereafter. Thus
\[
 G_\beta(R_*)>-.1003+.223\ell(\delta-5/4)\ge-.1003\eta
\]
since $.223\ell>4(.1003)$.

\begin{lemma}\label{lem:remainders}
For $5/4\le\delta\le7/4$ and $0<r$ in the core we have
\[
 \|\widehat D_{\ge4}\|_{\varphi_*}<.043\sqrt W,\qquad p>.13 .
\]
\end{lemma}
\begin{proof}
In view of \eqref{eq:two-tails}, only the shell of norm four remains
to be estimated for the first inequality. Lattice reduction gives
\[
 \ell_1>.74,\qquad \ell_1+\ell_2\ge\sqrt3>1.73,\qquad
 \ell_3\ge1.
\]
Put $u=e^{-.74\beta}<.19$ and $v=e^{-.99\beta}<.11$. Then for
every $j>0$,
\begin{equation}\label{eq:pair}
 w_1^j+w_2^j\le u^j+v^j .
\end{equation}
Indeed, if $\ell_1\le.865$, use $\ell_2\ge1.73-\ell_1$ and
convexity on $[.74,.865]$. Otherwise both terms on the left are
at most $\sqrt{u^jv^j}$.
Since $w_1\ge w_2\ge w_3$, the same inequality holds for every
pair of distinct indices. Consequently
\[
 |w_i^4-w_j^4|\le (u+v)(u^2+v^2)|w_i-w_j|.
\]
By the identity $3W_N=\sum_{i<j}(w_i^N-w_j^N)^2$ for $N=1,4$
and \eqref{eq:orbit-variance}, together with \eqref{eq:two-tails},
\[
 \|\widehat D_{\ge4}\|_{\varphi_*}/\sqrt W
 <2.45(.30)(.19^2+.11^2)+.007=.042427<.043.
\]

We also obtain $2\Delta_4<2(.19^4+.11^4)<.003$ and
$\Delta_1\le u+v-2q<.10$. For the last bound, note that
$u+v-2q$ decreases for $\beta\ge b_0$ since
$.74e^{.26\beta}+.99e^{.01\beta}>2$.
Taking $C=1$ and $B=D=K=0$ in Theorem~\ref{thm:boundary} gives
$\Delta_1/q\ge-G_*\min\{r^2/R_*^2,1\}\ge-G_*$
by \eqref{eq:arc-values}. Moreover,
\[
 0<\Delta_3\le qH_*,\qquad \Delta_4>0.
\]
Positivity follows from Lemma~\ref{lem:increments}.
For the upper bound on $\Delta_3$ take the maximum at fixed $r$
as in the proof of Theorem~\ref{thm:boundary}. On the
arc, $H_\beta$ increases with $r$ by Lemma~\ref{lem:radial}
and decreases with $\beta$ by Lemma~\ref{lem:density}.
On the imaginary axis $P_3$ decreases with $y$ by
Lemma~\ref{lem:rectangles}.

By Lemmas~\ref{lem:moments} and~\ref{lem:width},
\[
 8/3<x_a,x_b<3.91,\quad .55<\theta<5/7 .
\]
Thus $-2.1<\bar h:=\varphi_*(H)=(1-\theta)x_b-\theta x_a<.30$.
Since $G_*q<.0105$ and $H_*q<.0166$, we have
$\bar h\Delta_1/3<.010$. Averaging over rotations gives
\[
 m-m_0\le\bar h\Delta_1/3+2\Delta_3+2\Delta_4+D_{\ge7}
 <.010+2(.0166)+.003+.0008=.047<.06m_0.
\]
Finally $b-a<7.25q$ gives $p>1/(1.06\cdot7.25)>.13$.
\end{proof}

\begin{proof}[Conclusion of the proof of Proposition~\ref{prop:balance}]
First $3C=\theta x_a+(1-\theta)x_b>8/3$ by Lemma~\ref{lem:moments}.
Let $U=D_1+D_3$, $V=\widehat D_{\ge4}$ and
$\nu=-\mathcal C/(3W)$. By Lemma~\ref{lem:covariance}, $0<\nu<1/18$.
By invariance of $\varphi_*$ and \eqref{eq:projection},
$\varphi_*(U^2)\ge W\varphi_*(M_\nu)$. Since
\[
 D_c^2=.95U^2-19V^2+.05(U+20V)^2,
\]
Lemmas~\ref{lem:spectral} and~\ref{lem:remainders} give, since
$1/4-20(.043)^2=.21302>.21$,
\[
 K\ge p\bigl(.95\varphi_*(M_\nu)-19(.043)^2\bigr)
    >.13\cdot.95(3GC+3\Xi B+.21).
\]
Put $\lambda_*=.13\cdot.95V_*=.1115205$. The coefficients in
Lemma~\ref{lem:spectral} satisfy
\[
 3\lambda_*G\ge G_*,\qquad 3\lambda_*\Xi>H_*,
\]
since $3\lambda_*(.30)>.1003$ and $3\lambda_*(.48)>.16$.
Consequently \eqref{eq:arc-values} gives
\[
 m_*\ge V_*K-G_*C-H_*B-.0084
       >.21\lambda_*-.0084=.015019305>\frac1{72}.\qedhere
\]
\end{proof}

\subsection{Lattices of large height}

\begin{proof}[Conclusion of the proof of Theorem~\ref{thm:large}]
It remains to consider $y\ge7/6$. Let $k=3\pi/7$ and
$t=e^{-k\delta}<.186$, since $15\pi/28>1.6829$ and $P_7(1.6829)>1/.186$.
Averaging $T_{\delta,\tau}$ over the circle action
$W_{m,n}\mapsto e^{in\theta}W_{m,n}$ leaves only the terms with
$n=0$. The resulting operator lies between $a_\tau I$ and $b_\tau I$.
The other circle action $W_{m,n}\mapsto e^{im\theta}W_{m,n}$
shows that the spectrum of $W_{1,0}$ is the unit circle.
Evaluating the averaged series at $\pm1$ therefore gives
$\Theta_\pm(u)=1+2\sum_{n\ge1}(\pm1)^n u^{n^2}\in[a_\tau,b_\tau]$,
where $u=e^{-\pi\delta/(2y)}\ge t$.
Now $\Theta_+-\Theta_-\ge4u$ and the alternating series gives
$\Theta_-(u)\le D(u):=1-2u+2u^4$. Since $u<1$ and $t<1/5$,
\[
 uD(t)-tD(u)=(u-t)\{1-2ut(u^2+ut+t^2)\}\ge0.
\]
Thus $\kappa_\delta(\tau)\ge1+4u/D(u)\ge K(t):=1+4t/D(t)$.

Put $\gamma=\delta-5/4$ and $\mu(v)=(v-1)/(v+1)$. Since
$\ell-k>.4673$ and
$2P_5(.4673\cdot5/4)>3.586>3.577(1+2(.186)^4)$,
\[
 \frac{\mu(\kappa_\delta(\tau))}{q}
 \ge \frac{2e^{(\ell-k)\delta}}{1+2t^4}
 >3.577+1.66\gamma+.38\gamma^2 .
\]

For $0\le \gamma\le1/4$, put $C=3.916-\gamma$ and $B=1.2905$.
Then $a>1-Cq$ by \eqref{eq:affine-height}. By
Corollary~\ref{cor:monotonicity} it suffices to bound $b$ at $5/4$.
Write $Q=e^{-5\ell/4}<.1036$. Lemma~\ref{lem:quarter} and
$5Q^2+7Q^3<1$ give
$b\le1+2\sqrt2(Q-Q^3)+2Q^4+R(Q)<B$, using $\sqrt2<1.415$.
It follows that
\[
 \frac{\mu(\kappa_\delta(h))}{q}
 <F(\gamma):=\frac{.2905/q+C}{2.2905-Cq}
 =\frac{B-1}{(B+1)q}+\frac{2B}{B+1}\frac{C}{B+1-Cq}.
\]
The function $F$ is convex in $\gamma$. Indeed, $C,q$ and $(B+1-Cq)^{-1}$ are
positive, decreasing and convex, and $1/q$ is convex.
At $\gamma=0,1/4$ we have $.1035<q<.1036$, $.0655<q<.066$,
respectively, by Lemma~\ref{lem:dyadic}. Hence
\[
 F(0)<6.7228/1.8848<3.567,\qquad F(1/4)<8.102/2.0485<3.96 .
\]
The chord gives $F(\gamma)<3.567+1.572\gamma$.

For $\gamma\ge1/4$, put $d_0=\operatorname{dist}(\delta,2\mathbb Z)$,
$L=3\sec(\pi d_0/3)$ and $U=3\sec(\pi(1-d_0)/3)$.
By convexity in $d_0$, $L+U\le9$. For $3/2\le\delta\le2$,
the chord bound improves this to $L+U\le6+4\gamma$, since
$4\sqrt3<7$ at $\delta=3/2$. Also $U\ge L$ on this interval.
For $\delta\ge2$ we have $U-L\ge-3$ and $q<1/36$.
By Lemma~\ref{lem:triangle} and \eqref{eq:tail},
\[
 \frac{\mu(\kappa_\delta(h))}{q}
 \le\frac{L+U+14q^2}{2+q(U-L)}
 <\frac{6.1+4\gamma}{1.9},
\]
where $q<1/15$ ensures $1-Lq-7q^3>0$.
In this range the difference between the lower bound for
$\mu(\kappa_\delta(\tau))/q$ and the upper bound for
$\mu(\kappa_\delta(h))/q$ exceeds
$.36-.45\gamma+.38\gamma^2>.22$.

Thus in both ranges $\mu(\kappa_\delta(\tau))-\mu(\kappa_\delta(h))>q/100$.
Integrating $v\mu'(v)\le1/2$ with respect to $dv/v$ gives
\[
 \frac q{50}<2\bigl(\mu(\kappa_\delta(\tau))-\mu(\kappa_\delta(h))\bigr)
 \le\log\frac{\kappa_\delta(\tau)}{\kappa_\delta(h)}
 \le\mathcal E_\delta(\tau).\qedhere
\]
\end{proof}

\begin{proof}[Proof of Theorem~\ref{thm:main}]
Equality holds at $h$. For $\tau\ne h$ use Theorem~\ref{thm:large}
when $\delta\ge5/4$ and Theorem~\ref{thm:low} when $1<\delta<5/4$,
observing that $e^{-\pi\delta/\sqrt3}<1/6$.
\end{proof}

\appendix
\section{Elementary estimates}\label{app:elementary}
Put $\pi_L=314159/100000$, $\pi_U=3927/1250$,
$s_L=173205/100000$ and $s_U=1732051/1000000$.
Squaring gives $s_L<\sqrt3<s_U$. Machin's formula and the
alternating series for the arctangent give
\begin{align*}
 \pi_L&<16\sum_{j=0}^{5}\frac{(-1)^j}{(2j+1)5^{2j+1}}
                  -\frac4{239}<\pi,\\
 \pi&<16\sum_{j=0}^{4}\frac{(-1)^j}{(2j+1)5^{2j+1}}
       -4\left(\frac1{239}-\frac1{3\cdot239^3}\right)<\pi_U.
\end{align*}
Consequently $181378/10^5<\ell=\pi/\sqrt3<181381/10^5$.

Write $P_n(x)=\sum_{j=0}^n x^j/j!$. For $0<x<n+2$,
the ratio of successive terms in the Taylor remainder is at most
$x/(n+2)$, with strict inequality
after the first. Hence
\[
 P_n(x)<e^x<
 E_n(x):=P_n(x)+\frac{x^{n+1}}{(n+1)!(1-x/(n+2))}.
\]
In particular $e<E_5(1)=11743/4320<87/32$ and
$E_1(x)=1+x+x^2/(2(1-x/3))$. For larger arguments we write
$e^x=2^ke^{x-k\log2}$ and estimate the second factor.

\begin{lemma}\label{lem:dyadic}
Choose an integer $k$ so that $y=x-k\log2$ satisfies $|y|\le.35$.
Then
\[
 P_5(y)\le 2^{-k}e^x\le P_5(y)+3\cdot10^{-6},\qquad
 P_7(y)\le 2^{-k}e^x\le P_7(y)+10^{-8}.
\]
One may use $.69314717<\log2<.69314719$.
\end{lemma}
\begin{proof}
Since $2=(4/3)^2(9/8)$, write $\log2=4A(1/7)+2A(1/17)$,
where $A(t)=\operatorname{arctanh}t$. For $0<t<1$,
\[
 0<A(t)-\sum_{j=0}^{m-1}\frac{t^{2j+1}}{2j+1}
 \le\frac{t^{2m+1}}{(2m+1)(1-t^2)} .
\]
Taking $m=5$ at $1/7$ and $m=3$ at $1/17$ gives the bounds for
$\log2$.
Thus $k$ may be taken to be the nearest integer to $x/\log2$.
For $y\ge0$ use the geometric bound above, and for $y<0$
use the alternating series. In either case the error is at most
$.35^{n+1}/((n+1)!(1-.35/(n+2)))$ for $n=5,7$.
\end{proof}

For instance, with $x=-2.266$ take $k=-3$.
Then $-.18656<y<-.18655$ and the first inequality gives
\[
 .10372<P_5(-.18656)/8\le e^{-2.266}
 <(P_5(-.18655)+.000003)/8<.10374 .
\]

\Needspace{9\baselineskip}
\pdfbookmark[1]{Funding and disclosures}{disclosures}
\section*{Funding Declaration}

The research of S. Hou was supported by the National Natural Science Foundation of China
(Grant No. 12371133). The research of L. Zhao was supported by the National Natural Science
Foundation of China (Grant Nos. 12271134 and 12571137).

\par\medskip
\noindent\textbf{AI Disclosure.} This work was carried out with the assistance of artificial intelligence (AI) tools. The authors take full responsibility for the mathematical results, the proofs, and the content of the article.

\begingroup
\small
\raggedright
\clearpage
\pdfbookmark[1]{References}{references}
\markright{References}

\endgroup
\Needspace{8\baselineskip}
\medskip
\begingroup
\small
\noindent\textsc{Shengzhao Hou}\\
School of Mathematical Science, Soochow University,
Suzhou 215006, Jiangsu, China\\
\href{mailto:shou@suda.edu.cn}{\texttt{shou@suda.edu.cn}}\par
\medskip
\noindent\textsc{Liankuo Zhao}\\
School of Mathematical Science, Shanxi Normal University,
Taiyuan 030031, Shanxi, China\\
\href{mailto:lkzhao@sxnu.edu.cn}{\texttt{lkzhao@sxnu.edu.cn}}\par
\endgroup
\end{document}